\documentclass[12pt]{amsart}

\usepackage{amscd, amsfonts, amsmath, amssymb, amsthm, mathrsfs, appendix, enumerate, graphicx, flexisym, epsfig, float, graphicx, hyperref, pdfpages, tikz, mathtools, comment, tikz-cd}
\usepackage{multicol}
\usepackage[all,cmtip]{xy}
\usepackage{graphicx}
\usepackage{dynkin-diagrams}
\usepackage{caption}

\makeatletter
\@namedef{subjclassname@2020}{Mathematics Subject Classification \textup{2020}}

\newsavebox{\@brx}
\newcommand{\llangle}[1][]{\savebox{\@brx}{\(\m@th{#1\langle}\)}%
  \mathopen{\copy\@brx\kern-0.5\wd\@brx\usebox{\@brx}}}
\newcommand{\rrangle}[1][]{\savebox{\@brx}{\(\m@th{#1\rangle}\)}%
  \mathclose{\copy\@brx\kern-0.5\wd\@brx\usebox{\@brx}}}

\newtheorem{theorem}[equation]{Theorem}
\newtheorem{corollary}[equation]{Corollary}
\newtheorem{lemma}[equation]{Lemma}
\newtheorem{proposition}[equation]{Proposition}

\theoremstyle{definition}
\newtheorem{definition}[equation]{Definition}
\newtheorem{example}[equation]{Example}
\newtheorem{remark}[equation]{Remark}

\numberwithin{equation}{section}

\usepackage[all,cmtip]{xy}
\usetikzlibrary{arrows.meta, decorations.markings}

\newcommand{\D}{\mathcal{D}}
\newcommand{\T}{\mathcal{T}}

\newcommand{\Mod}{\mathrm{MCG}}

\newcommand{\Aut}{\operatorname{Aut}}

\usepackage{tikz}

\usetikzlibrary{shapes,shadows,arrows,trees}
\usepackage{epstopdf}
\usepackage{inputenc}

\begin{document}

\title[Mapping class groups and Teichm\"uller spaces of digraphs]{Mapping Class Groups and Teichm\"uller Spaces of Digraphs via GLMY Homotopy}
\author{Pravin Kumar}
\email{pravin444enaj@gmail.com}
\address{Beijing Institute of Mathematical Sciences and Applications, Beijing 101408, China.}
\author{Jie Wu} 
\email{wujie@bimsa.cn} 
\address{Beijing Institute of Mathematical Sciences and Applications, Beijing 101408, China.}
\author{Shing-Tung Yau} 
\email{styau@tsinghua.edu.cn} 
\address{Beijing Institute of Mathematical Sciences and Applications, 101408, China}  
\address{Yau Mathematical Sciences Center, Tsinghua
University, Beijing 100084, China.} 

\begin{abstract}
The aim of this paper is to bring techniques of geometric topology, mapping class groups and Teichm\"uller-type spaces, into the GLMY homotopy theory of digraphs. We define the mapping class group of a locally finite digraph as the group of GLMY-homotopy classes of its self-homotopy equivalences. For a finite connected GLMY-core digraph $D$ and an integer $N\geq | V_{D}|$, we construct, in analogy with the Outer space of a free group, a space $\mathcal{T}_{N}(D)$ of marked metric digraphs with at most $N$ vertices, on which the mapping class group of $D$ acts.  The space $\mathcal{T}_{N}(D)$ is a finite union of orbifold cells, and it deformation retracts onto a finite spine.  The space $\mathcal{T}_{N}(D)$ is homotopy equivalent to the quotient of the order complex of a finite poset of marked digraphs by the symmetric group $S_{N}$. We prove that $\mathcal{T}_{N}(D)$ is simply connected for every $N\geq | V_{D}|$, and contractible for $N=| V_{D}|$ and $N=| V_{D}|+1$. A Mayer--Vietoris spectral sequence for coinvariant homology shows that $\mathcal{T}_{6}(C_{3})$, for the directed $3$-cycle $C_{3}$, has the rational homotopy type of the $2$-sphere, so $\mathcal{T}_{N}(D)$ is not contractible in general.
\end{abstract}
\maketitle
\section{Introduction}
Directed graphs are the natural model of complex networks whose interactions have a direction, such as the metabolic interaction networks of complex diseases in biology and medicine \cite{WL23}, the layered architectures of feedforward neural networks \cite{Chow3}, and the time-ordered events of temporal data \cite{CHY22}.
 The theory of Grigor'yan, Lin, Muranov and Yau, called GLMY theory, develops for digraphs a counterpart of classical algebraic topology \cite{GLMY12,MR3324763,MR3431683,MR3733797,MR3783584,MR3812462,MR3845076}. Its homology theory is \emph{path homology} \cite{GLMY12}, which is invariant under a homotopy theory of digraphs \cite{MR3324763} that extends the A-homotopy theory of undirected graphs \cite{MR2245779, MR1808443}, regarded as symmetric digraphs. Path homology satisfies analogues of 
 the Eilenberg--Steenrod axioms \cite{MR3812462} and K\"unneth formulas for the Cartesian product and the join \cite{MR3733797,MR3845076}. Covering digraphs and Cayley digraphs connect path homology with the homology of groups \cite{MR4746956}. The magnitude--path spectral sequence \cite{MR4568348,MR4746956} has magnitude homology \cite{MR3683605} on its first page and bigraded path homology \cite{HR24}, which contains path homology, on its second page.
Around this framework, discrete differential forms \cite{MR3431683}, Hodge theory \cite{MR4951371} and Morse theory \cite{MR4376093} have been developed for digraphs. For undirected graphs, curvature enters through vanishing theorems for the first path homology \cite{MR4367431,BLY26}.

Mapping class groups and Teichm\"uller-type spaces are the classical tools of geometric topology for studying a space through the group of its self-equivalences and the moduli of its geometric structures \cite{MR2850125}. In the classical homotopy theory of one-dimensional CW complexes, the analogue of Teichm\"uller space is the Outer space of the free group \cite{MR0830040,MR1950871}, and mapping class groups of locally finite graphs are defined through proper homotopy equivalences \cite{MR4861502}; both ignore orientation, which matters in GLMY theory \cite{GLMY12}.
We therefore define the mapping class group $\Mod(D)$ of a locally finite digraph $D$, consisting of the GLMY-homotopy classes of homotopy equivalences $D\to D$. The group $\Mod(D)$ records the symmetries of $D$ that GLMY homotopy theory can see. For a finite asymmetric transitive digraph $D$, that is, a finite poset, GLMY homotopy is the usual homotopy of finite spaces, and the GLMY-core of $D$ is Stong's core, obtained by deleting the reducible vertices (the beat points) one at a time \cite{MR3024764}.
For such a poset, since the only self-map of a core that is homotopic to the identity is the identity \cite[Theorem~1.3.6]{MR3024764}, $\Mod(D)\cong\Aut(\operatorname{core}(D))$ is a finite group, and every finite group occurs in this way (see the proof of Theorem~\ref{thm:real}). The mapping class group of a finite space in \cite[Theorem 1.2]{Bra20} consists of isotopy classes of homeomorphisms; it agrees with $\Mod(D)$ when $D$ has no reducible vertex, but not in general.

For a finite connected core $D$, we also define a Teichm\"uller-type space $\mathcal{T}_{N}(D)$ of marked metric digraphs homotopy equivalent to $D$, on which $\Mod(D)$ acts by changing the marking. The orbits of $\Mod(D)$ are exactly the isometry classes of metric digraphs with at most $N$ vertices, positive edge lengths and the homotopy type of $D$ (Proposition~\ref{proposition:orbits-of-the-mapping-class-group}), so $\mathcal{T}_{N}(D)$ is a parameter space for networks of a fixed homotopy type. At the end of this introduction we suggest a possible use of $\mathcal{T}_{N}(D)$ in persistent path homology. 

The construction is modelled on two classical examples. The Teichm\"uller space of a closed surface of genus at least $2$ parametrises marked hyperbolic structures; it is homeomorphic to a Euclidean space, and the mapping class group acts on it properly discontinuously \cite{MR2850125}. The Outer space of the free group $F_{n}$ parametrises marked metric graphs; it is contractible, and $\operatorname{Out}(F_{n})$ acts on it properly with finite stabilisers and on its spine cocompactly \cite{MR0830040,MR1950871} (Theorem~\ref{thm:CV}). The space $\mathcal{T}_{N}(D)$ replaces graphs by digraphs and homotopy equivalences by GLMY-homotopy equivalences: its points are marked metric digraphs with at most $N$ vertices whose edges of positive length span a subdigraph whose inclusion is a homotopy equivalence, and its faces arise by letting lengths tend to $0$ as long as this property is preserved.

Three features distinguish it from the classical cases. First, it is built from finitely many cells, since there are only finitely many digraphs with at most $N$ vertices and finitely many maps from $D$ to each of them, whereas Outer space has infinitely many simplices. The bound $N$ is needed because a homotopy type of digraphs contains digraphs with arbitrarily many vertices.

 Second, $\Mod(D)$ is finite for finite $D$, so the information lies in the topology of $\mathcal{T}_{N}(D)$ itself rather than in an infinite group acting on a contractible space. The space $\mathcal{T}_{N}(D)$ is contractible for $N=n$ and $N=n+1$, where $n$ is the number of vertices of $D$ and $D$ is a finite connected core with at least one edge, but not in general: $\mathcal{T}_{6}(C_{3})$ has the rational homology of a $2$-sphere. The reason is visible in the nerve of a cover of $\mathcal{T}_{6}(C_{3})$: two disjoint marked triangles admit three relative labellings, the three corresponding cones meet pairwise with empty triple intersection and so form a circle, and exchanging the two triangles reverses both this circle and the orientation of the nerve edge indexed by the pair. The two signs cancel, so the class survives in the coinvariants and gives the class in degree two (Proposition~\ref{proposition:piece-of-a-disjoint-pair}).
 
  Third, $\mathcal{T}_{N}(D)$ retracts onto a spine, but the argument for the spine does not transfer from Outer space, where the missing faces form a closed set, because a subset of a forest is a forest, whereas for digraphs this can fail, and the retraction instead deletes those layers of a length vector whose superlevel set is not admissible.

The paper is organised as follows.
In Section~\ref{subsection:digraphs}, we recall the necessary background on digraphs and GLMY homotopy, and in Section~\ref{sec:outer-space}, the Outer space of the free group,which is the model for our construction.
Section~\ref{subsection:cores-of-digraphs} treats GLMY-cores of digraphs, whose classification is due to Ivanov \cite{Iva23}, and shows that a retraction onto a core is canonical up to $\operatorname{Aut}_{0}$ (Corollary~\ref{corollary:canonical-isomorphism-of-cores}). 
In Section~\ref{sec:mcg}, we define the mapping class group $\Mod(D)$ of a locally finite digraph $D$, show that it is invariant under homotopy equivalence of $D$ (Proposition~\ref{homotopyinvariance}), and prove that every countable group is the mapping class group of a locally finite digraph (Theorem~\ref{thm:real}).
In Section~\ref{section:teichmuller-space}, we define the space $\mathcal{T}_{N}(D)$ of marked metric digraphs and prove that it is Hausdorff and path connected (Propositions~\ref{proposition:hausdorff} and~\ref{proposition:path-connected}), and we describe the orbits of the action of $\Mod(D)$ (Proposition~\ref{proposition:orbits-of-the-mapping-class-group}).
In Section~\ref{section:spine}, we prove that $\mathcal{T}_{N}(D)$ deformation retracts onto a finite regular $\Delta$-complex, its spine (Theorem~\ref{theorem:spine-deformation-retraction}).
In Section~\ref{section:poset-model}, we model the space $\mathcal{T}_{N}(D)$ by an order complex of marked digraphs modulo $S_{N}$ (Corollary~\ref{corollary:homology-of-teichmuller-space}) and show that it is simply connected for every $N\ge n$ (Proposition~\ref{proposition:simply-connected}) and contractible for $N=n$ and $N=n+1$ (Theorems~\ref{thm:t-n-contractible} and~\ref{thm:t-n+1-contractible}).
In section~\ref{subsection:mayer-vietoris-spectral-sequence-for-coinvariant-homology}, we prove a Mayer--Vietoris spectral sequence for the coinvariant homology of a finite group acting on a finite simplicial complex with a cover by subcomplexes that the group permutes (Theorem~\ref{theorem:mvss-main}).
In Section~\ref{section:spectral-sequence-for-teichmuller-space}, we derive a spectral sequence converging to the rational homology of $\mathcal{T}_{N}(D)$ (Theorem~\ref{theorem:spectral-sequence-of-teichmuller-space}) and use it to show that $H_{*}(\mathcal{T}_{6}(C_{3});\mathbb{Q})\cong H_{*}(S^{2};\mathbb{Q})$ (Theorem~\ref{theorem:homology-of-t6-c3}), so that $\mathcal{T}_{6}(C_{3})$ is neither acyclic nor contractible.
\medskip

\noindent \textbf{Potential application to network analysis.} The automorphism group is used as a measure of the structural redundancy of a network, and many empirical networks have large automorphism groups \cite{MR2467966}. For a finite network $D$, or a digraph with a finite GLMY-core, the group $\Mod(D)\cong\Aut(\operatorname{core}(D))/\Aut_{0}(\operatorname{core}(D))$ keeps only the symmetries of the core modulo those that are GLMY-homotopic to the identity, and it is invariant under homotopy equivalence of $D$ (Proposition~\ref{homotopyinvariance}). We anticipate that $\Mod(D)$ will open a new direction in the study of complex networks.

The space $\mathcal{T}_{N}(D)$ suggests a second application, to persistent path homology.
As $\mathcal{T}_{N}(D)$ is a parameter space for networks of a fixed homotopy type (Proposition~\ref{proposition:orbits-of-the-mapping-class-group}), one can ask how persistent invariants vary over it.
Thresholding the edge lengths of a metric digraph filters it by stages, and path homology is applied to this filtration \cite{MR377586}.
We use the endpoint convention: a stage consists of the edges of length at least the threshold together with their endpoints, so only non-empty stages occur, whereas \cite{MR377586} fixes the vertex set and uses sublevel sets of the weights.
The two conventions give different persistence.
For a directed triangle whose edges have length $2/7$, together with a pendant edges of length $1/7$, the rank of $H_{0}$ falls from two to one when the pendant edge enters if the vertex set is fixed, and it stays one with the endpoint convention.
The spine of $\mathcal{T}_{N}(D)$ consists of the metric digraphs in which every stage includes into the digraph by a homotopy equivalence (Definition~\ref{definition:spine}).
For these digraphs every transition map of the filtration is an isomorphism, by Lemma~\ref{lemma:two-out-of-three} and \cite[Theorem~3.3]{MR3324763}, so no bar of the barcode ends.
Since $\mathcal{T}_{N}(D)$ deformation retracts onto its spine (Theorem~\ref{theorem:spine-deformation-retraction}), the spine carries the topology of the parameter space, although we do not pursue persistence in this paper.

\section{Digraphs and GLMY homotopy}\label{subsection:digraphs}
In this section, we recall basic concepts of the digraph and the digraph GLMY homotopy theory that are needed for the paper. 

\begin{definition}
A\emph{\ directed graph (digraph) } $D=(V, E)$ is a pair of a non-empty set $V$ (not necessarily finite), whose elements are called the \emph{vertices}, and a subset $ E\subset \{V\times V\setminus {\text{diag}}\}$ of ordered pairs of vertices that are called (directed) \emph{edges} or \emph{arrows}. The edge $(v,w)\in E$ is also denoted by $v\rightarrow w$.
\end{definition}

In particular, a digraph has no edges $v\rightarrow v$. An edge $v\rightarrow w$ is an out-edge of $v$ and an in-edge of $w$. We write
\begin{equation*}
v\,\overrightarrow{=}w
\end{equation*}
if either $v=w$ or $v\rightarrow w$.  

A digraph $D$ is {\it connected} if its underlying undirected graph is connected. A digraph $D$ is {\it finite} if it contains a finite number of vertices.  A digraph $D$ is {\it locally finite} if every vertex has finitely many in-edges and finitely many out-edges. 
A digraph $D$ is said to be {\it acyclic} if it does not have any directed cycles.

 For a non-empty subset $S\subseteq E$, the {\it subgraph of $D$ induced by $S$} is the digraph
$$D[S]=(V(S),S),\qquad V(S)=\{u,v\in V \mid (u,v)\in S\},$$
whose edges are exactly the elements of $S$ and whose vertices are the endpoints of these edges. Note that the inclusion $\iota_S: D[S]\to D$ is a digraph map.

\begin{definition}
 A \emph{\ digraph map} from a digraph $D=\left(V_{D},E_{D}\right) $to a digraph $D'=\left( V_{D'},E_{D'}\right) $ is a map $f\colon V_{D}\rightarrow V_{D'}$ such that for any edge $v\rightarrow w$ on $D$ we have $f\left( v\right) \overrightarrow{=}f\left( w\right) $ on $D'$ (that is, either $f(v)\rightarrow f(w)$ or $f(v)=f(w)$).
\end{definition}


\begin{definition}
The {\it box product} $D\boxdot D'$ of  two digraphs $D=(V_{D},E_{D})$ and $D'=(V_{D'},E_{D'})$ is a digraph with the set of vertices $V_{D}\times V_{D'}$ and with the set of edges as follows: for $x,x^{\prime }\in V_{D}\ $and$\ \ y,y^{\prime }\in V_{D'}$, we have $(x,y)\rightarrow (x^{\prime },y^{\prime })\ $in $D\boxdot D'$ if and only if
\begin{equation*}
\text{either}\ \ x^{\prime }=x\text{ and}\ y\rightarrow y^{\prime }\text{,}\
\ \text{or}\ \ x\rightarrow x^{\prime }\ \text{and}\ \ y=y^{\prime }.
\end{equation*}
\end{definition}
Fix $n\geq 0$. Denote by $I_{n}$ any digraph whose vertex set is $ \{0,1,\dots,n\}$ and the set of edges contains exactly one of the edges $ i\rightarrow (i+1)$, $(i+1)\rightarrow i$ for any $i=0,1,\dots,n-1$, and no other edges. Such a digraph is called a {\it line digraph}. 

Denote by $\mathcal{I}_{n}$ the set of all line digraphs $\mathcal{I}_{n}$ and by $\mathcal{I}$ the union of all $I_{n}$. Clearly, there is only one digraph in $\mathcal{I}_{0}$ --- the one-point digraph. There are two digraphs in $\mathcal{I}_{1}$: the digraph $I$ with the edge $(0\rightarrow 1)$ and the digraph $I^{-}$ with the edge $\left( 1\rightarrow 0\right) $.

\begin{definition}
 Let $D, D'$ be two digraphs. Two digraph maps $f,g\colon D\rightarrow D'$ are called \emph{homotopic} if there exists a line digraph $I_{n}\in \mathcal{I}_{n}$ with $n\geq 1$ and a digraph map
$
F\colon D\boxdot I_{n}\rightarrow D'
$
such that
\begin{equation*}
F|_{D\boxdot \{0\}}=f\ \ \text{and}\ \ F|_{D\boxdot \{n\}}=g. 
\end{equation*}
In this case, we shall write $f\simeq g$. The map $F$ is called a \emph{homotopy} between $f$ and $g$.
\end{definition}

In the case $n=1$, we refer to the map $F$ as a \emph{one-step homotopy} between $f$ and $g$. Since for $I_{1}$ there are only two choices $0\rightarrow 1$ and $0\leftarrow 1$, we obtain that $f$ and $g$ are one-step homotopic, if ond only if
\begin{equation*}
\text{either }f\left( x\right) \overrightarrow{=}g\left( x\right) \ \text{%
for\ all\ }x\in V_{D}\ \text{or\ \ }g\left( x\right) \overrightarrow{=}%
f\left( x\right) \ \text{for\ all\ }x\in V_{D}.  
\end{equation*}
It follows that $f$ and $g$ are homotopic if there is a finite sequence of digraph maps $f=f_{0},f_{1},...,f_{n}=g$ from $D$ to $D'$ such that $f_{k}$ and $f_{k+1}$ are one-step homotopic. It is obvious that the relation "$\simeq $\textquotedblright\ is an equivalence relation on the set of all digraph maps from $D$ to $D'$.

\begin{definition}
Two digraphs $D$ and $D'$ are called \emph{homotopy equivalent} if there exist digraph maps
\begin{equation*}
f:D\rightarrow D',\ \ \ g:D'\rightarrow D
\end{equation*}
such that
\begin{equation*}
f\circ g\simeq \operatorname{id}_{D'},\ \ \ \ \ g\circ f\simeq \operatorname{id}_{D}.
\end{equation*}
In this case, we shall write $D\simeq D'$. Each of the maps f and g is called a homotopy equivalence, and g is said to be a homotopy inverse to f (and vice versa).
\end{definition}

The group of automorphisms of $D$ is denoted by $\operatorname{Aut}(D)$. Let $\operatorname{Aut}_{0}(D)$ be the subgroup of $\operatorname{Aut}(D)$ consisting of the automorphisms that are GLMY-homotopic to $\operatorname{id}_{D}$. It is a normal subgroup, since GLMY-homotopy is compatible with composition, i.e., if $f\simeq g\colon D\to E$ and $k\colon D'\to D$ and $h\colon E\to E'$ are digraph maps, then $h\circ f\circ k\simeq h\circ g\circ k$.
\begin{remark}[two out of three]\label{remark:two-out-of-three}
Let $f\colon D_{1}\to D_{2}$ and $g\colon D_{2}\to D_{3}$ be digraph maps. If two of $f$, $g$ and $g\circ f$ are homotopy equivalences, then so is the third. Indeed, if $f$ and $g\circ f$ are homotopy equivalences and $\bar{f}$ is a homotopy inverse of $f$, then $g\simeq g\circ f\circ\bar{f}$ is a composite of homotopy equivalences. The remaining case is clear.
\end{remark}
A \emph{fold} of a digraph $G$ onto a subdigraph $T$ is a digraph map $r\colon G\to T$ with $r|_{T}=\operatorname{id}_{T}$ such that either $r(v)=v$ or $r(v)\to v$ is an edge of $G$ for all $v\in V_G$, or $v=r(v)$ or $v\to r(v)$ is an edge of $G$ for all $v\in V_G$.

\begin{lemma}\cite[Corollary~3.7]{MR3324763}\label{lemma:folds}
If $r\colon G\to T$ is a fold, then the inclusion $\iota\colon T\to G$ is a homotopy equivalence.
\end{lemma}


\begin{definition}
A subgraph $C\subseteq D$ is a {\it GLMY-deformation retract} of $D$ if there exists a digraph map $r: D\to C$ such that $r|_C=id_C$ and $\iota\circ r\simeq id_D$, where $\iota: C\hookrightarrow D$ is the inclusion map. Consequently, $C$ is necessarily an induced subgraph of $D$, in the sense of vertex-induced: a retraction $r$ fixes both endpoints of every edge of $D$ between vertices of $C$, so this edge is mapped to itself and must belong to $C$. 
\end{definition}

\begin{definition}
     A digraph $D$ is contractible if there is a digraph map $h:D\rightarrow D$ such that the image of $h$ consists of a single vertex and $h\simeq id_{D}.$
\end{definition}
Two standard examples of contractible digraphs are:
\begin{multicols}{2}
\begin{center}
\begin{tikzpicture}[->, >=stealth, scale=0.75, transform shape]
    \node (x) at (1,-1.7) {$x$};
      \node (y) at (0,0) {$y$};
    \node (z) at (2,0){$z$};
    \draw (x) -- (y);
    \draw (y) -- (z);
    \draw (x) -- (z);
\end{tikzpicture}
\captionof*{figure}{Transitive triangle}
\end{center}
\columnbreak
\begin{center}
\begin{tikzpicture}[->, >=stealth, scale=0.75, transform shape]
    \node (x) at (0,0) {$x$};
    \node (y) at (1,1) {$y$};
    \node (w) at (1,-1) {$w$};
    \node (z) at (2,0) {$z$};
    \draw (x) -- (y);
    \draw (y) -- (z);
    \draw (x) -- (w);
    \draw (w) -- (z);
\end{tikzpicture}
\captionof*{figure}{Source-sink directed diamond}
\end{center}
\end{multicols}
\begin{remark}\label{rmk:contractible}
Let $D$ be contractible, that is, $\mathrm{id}_{D}\simeq c_{v}$ for a constant map $c_{v}$.
The images of a vertex along a chain of one-step homotopies from $\mathrm{id}_{D}$ to $c_{v}$ form a walk, so $D$ is connected and any two constant maps $D\to D$ are homotopic. Therefore, every digraph map $g\colon D\to D$ satisfies $g=g\circ\mathrm{id}_{D}\simeq g\circ c_{v}=c_{g(v)}\simeq c_{v}\simeq\mathrm{id}_{D}$.
Consequently every digraph map between contractible digraphs is a homotopy equivalence, and the inclusion of a subdigraph $H$ of a contractible digraph $D$ is a homotopy equivalence if and only if $H$ is contractible.
\end{remark}
\section{Outer space of the free group}\label{sec:outer-space}
In this section, we recall the Outer space of the free group \cite{MR0830040,MR1950871}. Throughout this section, $n\ge2$, graphs are finite and may have loops and multiple edges, and $R_{n}$ is the rose with $n$ petals, so that $\pi_{1}(R_{n})=F_{n}$.
\subsubsection*{Marked metric graphs}
A \emph{metric} on a graph $\Gamma$ assigns a positive length $\ell(e)$ to each edge $e$ of $\Gamma$.
A \emph{marked metric graph} is a triple $(\Gamma,\ell,f)$, where $\Gamma$ is a connected graph without vertices of valence one or two, $\ell$ is a metric of total length one, and $f\colon R_{n}\to\Gamma$ is a homotopy equivalence, called the \emph{marking}.
Two marked metric graphs $(\Gamma,\ell,f)$ and $(\Gamma',\ell',f')$ are \emph{equivalent} if there is an isometry $\phi\colon(\Gamma,\ell)\to(\Gamma',\ell')$ with $\phi\circ f\simeq f'$, and the \emph{Outer space} $X_{n}$ is the set of equivalence classes.
The valence condition leaves only finitely many graphs $\Gamma$ up to isomorphism, since $\Gamma$ has at most $2n-2$ vertices and at most $3n-3$ edges.

\subsubsection*{Simplices and the topology}
Let $f\colon R_{n}\to\Gamma$ be a marking and let $e_{1},\dots,e_{k}$ be the edges of $\Gamma$. The map sending $x$ in the open simplex $\Delta(\Gamma,f)=\{x\in\mathbb{R}^{k}\mid x_{1}+\dots+x_{k}=1,\ x_{i}>0\}$ to the class of $(\Gamma,\ell_{x},f)$, where $\ell_{x}(e_{i})=x_{i}$, is injective, because for $n\ge2$ every isometry of $\Gamma$ homotopic to the identity is the identity. Its image is an open simplex of $X_{n}$ of dimension at most $3n-4$, and, since the set of homotopy classes of homotopy equivalences $R_{n}\to\Gamma$ is infinite, $X_{n}$ has infinitely many simplices.
A face of an open simplex arises by letting the lengths of the edges of a forest $F\subset\Gamma$ tend to $0$, which gives the marked metric graph $(\Gamma/F,c_{F}\circ f)$, where $c_{F}\colon\Gamma\to\Gamma/F$ is the collapse. Collapsing a forest is a homotopy equivalence, whereas collapsing edges that do not form a forest would change the rank of $\pi_{1}$, so the corresponding faces are missing.

\subsubsection*{The action of $\operatorname{Out}(F_{n})$}
The group $\operatorname{Out}(F_{n})$ acts on $X_{n}$ by changing the marking: if $\phi\in\operatorname{Out}(F_{n})$ is realised by a self-homotopy equivalence $h$ of $R_{n}$, then $\phi\cdot[(\Gamma,\ell,f)]=[(\Gamma,\ell,f\circ h^{-1})]$.
The classical results are the following \cite{MR0830040,MR1950871}.
\begin{theorem}\label{thm:CV}
\begin{enumerate}
 \item[(a)] $X_{n}$ is contractible.
 \item[(b)] $\operatorname{Out}(F_{n})$ acts properly on $X_{n}$, with finite point stabilisers.
 \item[(c)] $X_{n}$ contains an $\operatorname{Out}(F_{n})$-equivariant deformation retract $K_{n}$, the \emph{spine}, a finite dimensional complex of dimension $2n-3$ on which $\operatorname{Out}(F_{n})$ acts cocompactly.
\end{enumerate}
\end{theorem}

\section{Cores of digraphs}\label{subsection:cores-of-digraphs}

In ordinary graph theory, a \emph{core} of a graph $G$ is a subgraph of $G$ which is a retract of $G$ and has no proper retract. Every finite graph has a core, which is determined uniquely, up to isomorphism. The core of a graph $G$ is always an induced subgraph of $G$, and for two graphs $G$ and $H$, there exists a graph homomorphism (an ordinary one, which sends edges to edges and never collapses an edge) $G \to H$ and $H\to G$, if and only if they have isomorphic cores. In this section we develop the analogue for digraphs, in which homomorphisms are replaced by digraph maps and retractions by GLMY deformation retractions.

\begin{definition}[GLMY-core]\label{definition:glmy-core}
A digraph $C$ is a \emph{GLMY-core} if it has no proper subgraph which is a deformation retract of $C$. A subgraph $C\subseteq D$ is a \emph{GLMY-core of $D$} if $C$ is a deformation retract of $D$ and $C$ is a GLMY-core.
\end{definition}
Every finite digraph has a GLMY-core, unique up to isomorphism, and two finite digraphs are homotopy equivalent if and only if their GLMY-cores are isomorphic (Theorem~\ref{theorem:existence-and-uniqueness-of-cores}).
This is the case $r=1$ of the minimal models of finite quasimetric spaces of Ivanov \cite[Sections~2.2--2.5 and~3.1]{Iva23}. To see the identification, give a digraph its unweighted directed shortest-path distance, with value $+\infty$ for unreachable pairs. The digraph maps are then the short maps, and two digraph maps $f,g$ are one-step homotopic if and only if $\sup_{v}d(f(v),g(v))\le1$ or $\sup_{v}d(g(v),f(v))\le1$. We give short proofs of Theorems~\ref{theorem:characterisation-of-cores} and~\ref{theorem:existence-and-uniqueness-of-cores}, so that the paper is self-contained. What is new here is the restriction $r_{2}|_{C_{1}}$ and its ambiguity up to $\operatorname{Aut}_{0}(C_{1})$ (Corollary~\ref{corollary:canonical-isomorphism-of-cores}), which is the form used in the rest of the paper.

\begin{theorem}[characterisations of GLMY-cores]\label{theorem:characterisation-of-cores}
For a finite digraph $C$ the following are equivalent.
\begin{enumerate}
\item[(i)] $C$ is a GLMY-core.
\item[(ii)] Every digraph map $h\colon C\to C$ with $h\simeq\operatorname{id}_{C}$ is an automorphism.
\item[(iii)] Every homotopy equivalence $C\to C$ is an automorphism.
\end{enumerate}
\end{theorem}
\begin{proof}

(i)$\Rightarrow$(ii).
Let $h\simeq\operatorname{id}_{C}$. Every self-map of a finite set has an idempotent power, so $e=h^{m}$ is idempotent on $V_C$ for some $m\ge1$. Let $K$ be the induced subgraph of $C$ on $e(V_C)$. Then $e$ defines a retraction $r\colon C\to K$, and $\iota\circ r=h^{m}\simeq\operatorname{id}_{C}$, so $K$ is a deformation retract of $C$. Since $C$ is a GLMY-core, $K=C$, so $e$ is surjective and therefore $e=\operatorname{id}$ on $V_C$. Hence $h$ is bijective with inverse $h^{m-1}$, which is a digraph map, so $h$ is an automorphism.

(ii)$\Rightarrow$(iii). This is obvious.

(iii)$\Rightarrow$(i).
Let $C'$ be a deformation retract of $C$ with retraction $r$ and inclusion $\iota$. Then $\iota\circ r\simeq\operatorname{id}_{C}$ is a homotopy equivalence, hence an automorphism by~(iii). Therefore,  $\iota$ is surjective on vertices, that is, $V_{C'}=V_{C}$. Since $r\circ\iota=\operatorname{id}_{C'}$, $r$ is the identity on vertices and fixes every edge, so $C'=C$.
\end{proof}
\begin{theorem}[existence, uniqueness and classification of cores]\label{theorem:existence-and-uniqueness-of-cores}
Let $D$ and $D'$ be finite digraphs.
\begin{enumerate}
\item[(a)] $D$ has a GLMY-core.
\item[(b)] Every homotopy equivalence between GLMY-cores is an isomorphism.
\item[(c)] If $C_{1}$ and $C_{2}$ are GLMY-cores of $D$ with retractions $r_{1}$ and $r_{2}$,
then $r_{2}|_{C_{1}}\colon C_{1}\to C_{2}$ is an isomorphism.
In particular the GLMY-core of $D$ is unique up to isomorphism; we denote it by
$\operatorname{core}(D)$.
\item[(d)] $D$ and $D'$ are homotopy equivalent if and only if $\operatorname{core}(D)$ and
$\operatorname{core}(D')$ are isomorphic.
\end{enumerate}
\end{theorem}
\begin{proof}
(a) Choose a deformation retract $C$ of $D$ (possibly $D$ itself) with the smallest number of vertices plus edges. A proper deformation retract of $C$ would be a deformation retract of $D$ with fewer vertices plus edges, so $C$ is a GLMY-core.

(b) Let $f$ be a homotopy equivalence of GLMY-cores with homotopy inverse $g$. By Theorem~\ref{theorem:characterisation-of-cores}(ii), $g\circ f$ and $f\circ g$ are automorphisms, and hence $f$ is an isomorphism.

(c) and (d). Let $C\subseteq D$ and $C'\subseteq D'$ be GLMY-cores with inclusions $\iota,\iota'$ and retractions $r,r'$, and let $a\colon D\to D'$ be a homotopy equivalence with homotopy inverse $b$.
Put $f=r'\circ a\circ\iota\colon C\to C'$ and $g=r\circ b\circ\iota'\colon C'\to C$. Since $\iota'\circ r'\simeq\operatorname{id}_{D'}$ and $b\circ a\simeq\operatorname{id}_{D}$,
\[
g\circ f=r\circ b\circ(\iota'\circ r')\circ a\circ\iota\simeq r\circ(b\circ a)\circ\iota
\simeq r\circ\iota=\operatorname{id}_{C},
\]
and likewise $f\circ g\simeq\operatorname{id}_{C'}$. So $f$ is a homotopy equivalence of GLMY-cores, hence an isomorphism by~(b). This proves (d). Taking $D'=D$ and $a=\operatorname{id}_{D}$ gives (c), with $f=r_{2}|_{C_{1}}$.  
\end{proof}
\begin{corollary}[canonical isomorphism between GLMY-cores]\label{corollary:canonical-isomorphism-of-cores}
Let $C_{1}$ and $C_{2}$ be GLMY-cores of a finite digraph $D$, with inclusions $\iota_{1}\colon C_{1}\to D$ and $\iota_{2}\colon C_{2}\to D$, and let $r_{2}\colon D\to C_{2}$ be a retraction. Then $\varphi=r_{2}\circ\iota_{1}\colon C_{1}\to C_{2}$ is an isomorphism with $\iota_{2}\circ\varphi\simeq\iota_{1}$. Moreover, if $\psi\colon C_{1}\to C_{2}$ is an isomorphism with $\iota_{2}\circ\psi\simeq\iota_{1}$, then $\psi=\varphi\circ\alpha$ for some $\alpha\in\operatorname{Aut}_{0}(C_{1})$.
\end{corollary}
\begin{proof}
The map $\varphi$ is an isomorphism by Theorem~\ref{theorem:existence-and-uniqueness-of-cores}(c), and $\iota_{2}\circ\varphi=(\iota_{2}\circ r_{2})\circ\iota_{1}\simeq\iota_{1}$ because $\iota_{2}\circ r_{2}\simeq\operatorname{id}_{D}$.
If $r_{2}'$ is another retraction onto $C_{2}$, then $r_{2}'=r_{2}\circ(\iota_{2}\circ r_{2}')\simeq r_{2}$, so $\varphi$ is well defined up to homotopy.
Let $\psi$ be an isomorphism with $\iota_{2}\circ\psi\simeq\iota_{1}$.
Then $\psi=r_{2}\circ\iota_{2}\circ\psi\simeq r_{2}\circ\iota_{1}=\varphi$, so $\varphi^{-1}\circ\psi\simeq\operatorname{id}_{C_{1}}$, that is, $\alpha=\varphi^{-1}\circ\psi\in\operatorname{Aut}_{0}(C_{1})$ and $\psi=\varphi\circ\alpha$.
\end{proof}
A vertex $v \in V$ is {\it reducible} if there exists $u \neq v$ such that either $(u, v) \in E$ or $(v, u) \in E$,  $N^+(v) \setminus \{u\} \subseteq N^+(u)$, and $N^-(v) \setminus \{u\} \subseteq N^-(u)$, where for $v \in V$, the out-neighborhood is $N^+(v) = \{w \in V \mid (v, w) \in E\}$ and the in-neighborhood is $N^-(v) = \{w \in V \mid (w, v) \in E\}$.
\begin{proposition}\label{acycliccore}
Let $D$ be a (finite or infinite) digraph that is an acyclic, has no reducible vertex, has no transitive triangle, no source-sink directed diamond, and no infinite directed path of the form $$x_0\to x_1\to x_2\to\cdots
\qquad\text{or}\qquad
\cdots\to x_2\to x_1\to x_0.$$ Then every digraph map $D\to D$ homotopic to $\operatorname{id}_{D}$ equals $\operatorname{id}_{D}$. Consequently $D$ is a GLMY-core and $\operatorname{Aut}_{0}(D)=\{\operatorname{id}_{D}\}$.
\end{proposition}
\begin{proof}
A homotopy $\operatorname{id}_{D}\simeq f$ is a chain of one-step homotopies, so by induction it suffices to treat a map $f$ that is one-step homotopic to $\operatorname{id}_{D}$. Reversing all arrows preserves the hypotheses, so we may assume that $f(x)=x$ or $x\to f(x)$ for every vertex $x$. Suppose, for contradiction, that $f(x)\neq x$ for some $x$.  We claim that then there is a vertex $y$ with $y\to x$, $f(y)=x$ and $y\neq f(y)$. Put $u=f(x)$, so that $x\to u$.

 First, we show that $N^{+}(x)\setminus\{u\}\subseteq N^{+}(u)$. Let $x\to w$ with $w\neq u$. Then $u\overrightarrow{=}f(w)$. If $f(w)=w$, then $u\overrightarrow{=}w$ and $u\neq w$ give $u\to w$. Suppose $f(w)\neq w$, so that $w\to f(w)$. Note that $f(w)\neq x$, since $D$ is acyclic. If $f(w)=u$, then $x\to w\to u$ and $x\to u$ form a transitive triangle. If $f(w)\neq u$, then $u\to f(w)$, and $x\to w\to f(w)$, $x\to u\to f(w)$ form a source--sink directed diamond on the four distinct vertices $x,w,u,f(w)$. Both are excluded, so $f(w)=w$ and $u\to w$.

Since $x\to u$, $N^{+}(x)\setminus\{u\}\subseteq N^{+}(u)$ and $x$ is not reducible, the inclusion $N^{-}(x)\setminus\{u\}\subseteq N^{-}(u)$ must fail. So there is a vertex $y\neq u$ with $y\to x$ and $y\not\to u$.

Now, we show that $f(y)=x$. Since $y\to x$, we have $f(y)\overrightarrow{=}u$. If $f(y)=y$, then $y\overrightarrow{=}u$ and $y\neq u$ give $y\to u$, which is false. Hence $f(y)\neq y$, and so $y\to f(y)$. If $f(y)=u$, then $y\to u$, which is false, so $f(y)\to u$. If $f(y)\neq x$, then $y\to x\to u$ and $y\to f(y)\to u$ form a source--sink directed diamond on the four distinct vertices $y,x,f(y),u$, which is excluded.
Therefore $f(y)=x$, and $y\neq x=f(y)$. This proves the claim.

Applying the claim repeatedly, starting from $x_{0}=x$, gives vertices $x_{k}$ with $x_{k+1}\to x_{k}$ and $x_k \neq f(x_k)$ for all $k$. They are distinct, since $x_{i}=x_{j}$ with $i<j$ would give a directed cycle. So $\cdots\to x_{2}\to x_{1}\to x_{0}$ is an infinite directed path, a contradiction. Hence $f=\operatorname{id}_{D}$. Consequently $D$ is a GLMY-core by Theorem~\ref{theorem:characterisation-of-cores}(ii), and $\operatorname{Aut}_{0}(D)=\{\operatorname{id}_{D}\}$.
\end{proof}

\section{Mapping class group of locally finite digraphs}\label{sec:mcg}

The Dehn--Nielsen--Baer theorem states that, for a closed orientable surface $S$ of genus $g\ge 1$, the group of homotopy classes of orientation-preserving self-homotopy equivalences of $S$ is isomorphic to the mapping class group $\operatorname{Map}(S)$, that is, the group of isotopy classes of orientation-preserving self-homeomorphisms of $S$ \cite[Chapter~8]{MR2850125}. For a connected, orientable surface $S$ without boundary and of infinite type, ordinary homotopy equivalences forget the topology at infinity. Passing to \emph{proper} maps restores the correspondence: the group of proper homotopy classes of orientation-preserving proper self-homotopy equivalences of $S$ is isomorphic to the big mapping class group $\operatorname{Map}(S)$, that is, the group of isotopy classes of orientation-preserving self-homeomorphisms of $S$.
 This suggests that the natural definition of a mapping class group uses self-homotopy equivalences rather than self-homeomorphisms.
The same holds for graphs. Let $\Gamma$ be a finite connected simple graph with $\pi_1(\Gamma)\cong F_n$. The group of ordinary homotopy classes of homotopy equivalences of $\Gamma$ is isomorphic to the outer automorphisms $\operatorname{Out}(F_n)$.  When $\Gamma$ is an infinite, locally finite, simple graph, one studies instead the group of proper homotopy classes of proper self-homotopy equivalences of $\Gamma$, which is often called the mapping class group of $\Gamma$ \cite[Definition~1.1]{MR4861502}. Properness is imposed so that no infinite part of $\Gamma$ collapses onto a finite part of $\Gamma$.

In this section,  we introduce the analogous groups for a (locally) finite digraph $D$, replacing continuous maps by
digraph maps and homotopies by GLMY-homotopies.
Define
\[
\Mod(D)=\{\,f\colon D\to D \mid f \text{ is a homotopy equivalence of digraphs}\,\}\big/\text{GLMY-homotopy},
\]
the group of homotopy classes of self-homotopy equivalences of $D$, and
\[
\Mod_{A}(D)=\{\,f\colon D\to D \mid f \text{ is a digraph automorphism}\,\}\big/\text{GLMY-homotopy}.
\]
Here $\Mod_{A}(D)$ plays the role of the group of homeomorphisms up to isotopy,
and $\Mod(D)$ that of the group of homotopy equivalences up to homotopy.
Two automorphisms are identified in $\Mod_{A}(D)$ exactly when they are homotopic, so the natural homomorphism
\[
\Mod_{A}(D)\hookrightarrow\Mod(D)
\]
is injective, and it is surjective if and only if every self-homotopy equivalence of $D$ is GLMY-homotopic to a digraph automorphism. When $D$ is a finite GLMY-core this always holds, by Theorem~\ref{theorem:characterisation-of-cores}, so the two groups coincide.

\begin{remark}
 In the our setting no properness condition is needed. If $f\colon D\to D$ is a homotopy equivalence with homotopy inverse $g$ and $g\circ f\simeq\operatorname{id}_{D}$ in $L$ one-step homotopies, then every vertex moves by at most $L$ edges of the underlying undirected graph along the homotopy, so $f^{-1}(A)$ lies within undirected distance $L$ of $g(A)$ for every set $A$ of vertices. For finite $A$ this neighbourhood is finite because $D$ is locally finite. So no infinite part of $D$ can collapse onto a finite part.
\end{remark}

\begin{proposition}[Homotopy invariance]\label{homotopyinvariance}
    Let $D$ and $D'$ be two GLMY-homotopy equivalent digraphs, then the mapping class group $\Mod(D)$ is isomorphic to $\Mod(D')$.
\end{proposition}
\begin{proof}
Let $f\colon D\to D'$ and $g\colon D'\to D$ be homotopy inverse to each other.
Composing a homotopy with fixed digraph maps gives a homotopy, so $\Phi([\phi])=[f\circ\phi\circ g]$ is a well-defined map $\Mod(D)\to\Mod(D')$, and it is a homomorphism because $g\circ f\simeq\operatorname{id}_{D}$.
The map $\Psi([\psi])=[g\circ\psi\circ f]$ is defined in the same way, and it is inverse to $\Phi$ because $g\circ f\simeq\operatorname{id}_{D}$ and $f\circ g\simeq\operatorname{id}_{D'}$.
\end{proof}
\begin{proposition}
Let $C$ be a finite GLMY-core of digraph $D$, then 
$$
\Mod(D)\cong \Mod(C)=\Mod_A(C)
$$
\end{proposition}
\begin{proof}
By Proposition~\ref{homotopyinvariance}, we have, $\Mod(D)\cong \Mod(C)$. By Theorem~\ref{theorem:characterisation-of-cores}(iii), every self-homotopy equivalence of $C$ is an automorphism. Hence $\Aut(C)\to\Mod(C)$ is surjective, so $\Mod(C)=\Mod_A(C)$. Its kernel is $\Aut_0(C)$. This completes the proof of the proposition.
\end{proof}
\begin{example}
Fix $n\ge5$ and $d=(d_{0},\dots,d_{n-1})$ with $d_{i}\in\{+1,-1\}$, where indices are read in $\mathbb{Z}_{n}$. Let $C_{n}(d)$ be the digraph with vertex set $\mathbb{Z}_{n}$ that has the edge $i\to i+1$ if $d_{i}=+1$ and the edge $i+1\to i$ if $d_{i}=-1$, for every $i$, and no other edge. A \emph{period} of $d$ is a $t\in\mathbb{Z}_{n}$ with $d_{i+t}=d_{i}$ for all $i$. The periods form the subgroup $\langle m\rangle\cong\mathbb{Z}_{n/m}$ of $\mathbb{Z}_{n}$, where $m\mid n$ is the minimal positive period of $d$, and $m=1$ if and only if $d$ is constant, that is, $C_{n}(d)$ is a directed cycle.

Put $\rho_{t}(i)=i+t$ and $\sigma_{c}(i)=c-i$. Comparing the orientation of an edge with that of its image shows that $\rho_{t}\in\Aut(C_{n}(d))$ if and only if $t$ is a period, and that $\sigma_{c}\in\Aut(C_{n}(d))$ if and only if $d_{c-1-i}=-d_{i}$ for all $i$. Thus a rotation preserves the sign $d_{i}$ of each edge, whereas a reflection reverses the order of the edges and the sign of each edge.
Call $d$ \emph{reflective} if the latter holds for some $c$.
Every automorphism of the underlying cycle is a $\rho_{t}$ or a $\sigma_{c}$, and $\sigma_{c}\rho_{t}=\sigma_{c-t}$, so the reflections in $\Aut(C_{n}(d))$ are the $\sigma_{c-t}$ with $t$ a period.
Hence
\[
\Aut(C_{n}(d))\cong\begin{cases}\mathbb{Z}_{n/m}&\text{if $d$ is not reflective},\\ D_{n/m}&\text{if $d$ is reflective},\end{cases}
\]
where $D_{k}$ is the dihedral group of order $2k$, with $D_{1}=\mathbb{Z}_{2}$ and $D_{2}=\mathbb{Z}_{2}\times\mathbb{Z}_{2}$.
If $d$ is not constant, then $C_{n}(d)$ is acyclic and, since $n\ge5$, has no reducible vertex, no transitive triangle and no source--sink diamond, so $\Mod(C_{n}(d))=\Aut(C_{n}(d))$ by Proposition~\ref{acycliccore}.
If $d$ is constant, then $C_{n}(d)$ is a directed cycle, hence a GLMY-core and $\Aut(C_{n}(d))=\Aut_0(C_{n}(d))$, so $\Mod(C_{n}(d))=1$.
\end{example}
\begin{example}
Consider the infinite digraph $D=(V,E)$ where $ V=\mathbb{Z}$  and $E=\{i\to i+1\mid i\in\mathbb{Z}\}$
\begin{center}
\begin{tikzpicture}[->, >=stealth, scale=0.75, transform shape]
    \node (l)  at (-1.8,0) {$\cdots$};
    \node (m2) at (0,0)    {$-2$};
    \node (m1) at (1.8,0)  {$-1$};
    \node (z)  at (3.6,0)  {$0$};
    \node (p1) at (5.4,0)  {$1$};
    \node (p2) at (7.2,0)  {$2$};
    \node (r)  at (9,0)    {$\cdots$};

    \draw (l)  -- (m2);
    \draw (m2) -- (m1);
    \draw (m1) -- (z);
    \draw (z)  -- (p1);
    \draw (p1) -- (p2);
    \draw (p2) -- (r);
\end{tikzpicture}
\end{center}
The digraph $D$ is simply connected but not contractible. 
It is easy to see that $\Aut(D)=\{\rho_k : k\in\mathbb Z\}\cong\mathbb Z,$ where $\rho_k(i)=i+k$ and $\Mod(D)=\{1\}$
\end{example}
\begin{example}
Consider the infinite digraph $D=(V,E)$ where $ V=\mathbb{Z}$  and  $E=\{\,2k\to 2k+1,\ \ 2k+2\to 2k+1 : k\in\mathbb Z\,\},$
i.e.,  $x\to y$ iff $x$ is even and $y=x\pm1$. Even vertices are sources and odd vertices are sinks.
\begin{center}
\begin{tikzpicture}[->, >=stealth, scale=0.75, transform shape]
    \node (l)  at (-1.8,0) {$\cdots$};
    \node (m2) at (0,0)    {$-2$};
    \node (m1) at (1.8,0)  {$-1$};
    \node (z)  at (3.6,0)  {$0$};
    \node (p1) at (5.4,0)  {$1$};
    \node (p2) at (7.2,0)  {$2$};
    \node (r)  at (9,0)    {$\cdots$};

    \draw (m2) -- (l);
    \draw (m2) -- (m1);
    \draw (z)  -- (m1);
    \draw (z)  -- (p1);
    \draw (p2) -- (p1);
    \draw (p2) -- (r);
\end{tikzpicture}
\end{center}
 Then
$
\Aut(D)=\{\rho_t \mid t\text{ is even}\}\cup\{\sigma_c \mid c\text{ is even}\}\cong D_\infty$, where $\rho_t(i)=i+t$, $\sigma_c(i)=c-i,$
and $\Aut(D)\to\Mod(D)$ is an isomorphism.
\end{example}
\begin{lemma}\label{lemma:incidence-digraph}
Let $X$ be a locally finite simple graph in which every vertex has degree at least $2$, and let $D$ be its incidence digraph, with vertex set $V_{X}\sqcup E_{X}$ and edges $u\to e$ for $u\in e$.
Then $D$ is locally finite and $\Mod(D)=\Aut(D)\cong\Aut(X)$.
\end{lemma}
\begin{proof}
Every vertex of $X$ is a source of $D$ and every edge of $X$ is a sink, so $D$ is locally finite and has no directed path of length two.
Hence $D$ is acyclic and has no infinite directed path, no transitive triangle and no source--sink diamond.
There is no reducible vertex: if $v\in V_{X}$ and $v\to e$, then $N^{+}(v)\setminus\{e\}$ contains another edge at $v$ because $\deg v\ge2$, whereas $N^{+}(e)=\emptyset$; if $e\in E_{X}$ and $a\to e$, then $N^{-}(e)\setminus\{a\}$ contains the other endpoint of $e$, whereas $N^{-}(a)=\emptyset$.
By Proposition~\ref{acycliccore}, every digraph map homotopic to $\operatorname{id}_{D}$ equals $\operatorname{id}_{D}$.
If $f$ is a homotopy equivalence with homotopy inverse $g$, then $g\circ f=\operatorname{id}_{D}=f\circ g$, so $f$ is an automorphism, and if automorphisms $\alpha,\beta$ are homotopic then $\alpha^{-1}\circ\beta\simeq\operatorname{id}_{D}$, so $\alpha=\beta$.
Thus $\Mod(D)=\Aut(D)$.
An automorphism of $D$ preserves the in-degree, which is $0$ on $V_{X}$ and $2$ on $E_{X}$, hence it preserves $V_{X}$ and $E_{X}$, and an edge is determined by its endpoints because $X$ is simple.
So restriction to $V_{X}$ is an injective homomorphism $\Aut(D)\to\Aut(X)$, and it is surjective because $\alpha\in\Aut(X)$ extends by $\{u,v\}\mapsto\{\alpha(u),\alpha(v)\}$.
\end{proof}

\begin{theorem}[realization]\label{thm:real}
For every countable group $G$ there is a locally finite digraph $D$ with $\Mod(D)\cong G$.
\end{theorem}

\begin{proof}
By~\cite[Theorem~4]{MR0335341} there is a connected $3$-regular simple graph $X$ with $\operatorname{Aut}(X)\cong G$. Let $D$ be the incidence digraph of $X$, with vertex set $V_X \sqcup E_X$ and edges $u\to e$ for $u\in e$. By Lemma~\ref{lemma:incidence-digraph}, $D$ is a locally finite digraph with $\Mod(D)=\Aut(D)\cong\Aut(X)\cong G$.
\end{proof}

\begin{example}[a locally finite digraph with uncountable mapping class group]
Let $X$ have vertices $v_n,a_n,b_n$ for $n\ge0$ and edges $v_na_n$, $a_nv_{n+1}$, $v_nb_n$, $b_nv_{n+1}$. It is a chain of $4$-cycles glued at the vertices $v_n$. It is simple and locally finite, with $\deg v_0=2$, $\deg v_n=4$ for $n\ge1$ and $\deg a_n=\deg b_n=2$. For each subset $S\subseteq\mathbb{N}$, let $\sigma_S$ exchange $a_n$ and $b_n$ for $n\in S$ and fix all other vertices. Then $\sigma_S\in\operatorname{Aut}(X)$, and $S\mapsto\sigma_S$ is injective, so $\operatorname{Aut}(X)$ contains a copy of $(\mathbb{Z}/2)^{\mathbb{N}}$ and is uncountable. By Lemma~\ref{lemma:incidence-digraph}, the incidence digraph $D$ of $X$ is a locally finite digraph with $\Mod(D)\cong \Aut(X)$, which is uncountable.
\end{example}

\section{Teichm\"uller spaces for finite digraphs}\label{section:teichmuller-space}
From now on, unless stated otherwise, $D$ denotes a finite connected GLMY-core digraph, $n=|V_{D}|$, and $N\ge n$ is an integer. If $D$ is a single vertex we also assume $N\ge2$, because $\T_{1}(\bullet)=\emptyset$: a digraph with one vertex has no edges, hence carries no metric of total length one.
The results of Sections~\ref{section:poset-model} and~\ref{section:spectral-sequence-for-teichmuller-space} assume in addition that $D$ has at least one edge, that is, $D\ne\bullet$; the case $D=\bullet$ is Example~\ref{example:point}.
\subsection{Definition and topology of $\mathcal{T}_{N}(D)$} 
 A {\it metric} on a digraph $D$ is an assignment of a strictly positive real number (length) to every directed edge:
$$\ell: E_{D} \to \mathbb R_{>0}.$$ Further, we also normalize it so the sum of all edge lengths is 1, i.e., $$\sum_{e \in E_{D}} \ell(e) = 1.$$
Thus, the space of all possible metrics on $D$ is exactly the open standard simplex $\Delta^{|E_{D}| - 1}$. A metric is strictly positive, whereas a length assignment $\ell\colon E_{D'}\to\mathbb{R}_{\ge0}$, as used below for $N$-admissible markings, may vanish, and only its support is required to be admissible.

The group $\operatorname{Aut}(D)$ (as well as $\operatorname{Aut}_{0}(D)$) acts naturally on $\Delta^{| E_{D}| - 1}$ by permuting the coordinates. For $\phi \in \Aut(D)$ and a metric $\ell$, the action is given by 
\begin{equation}\label{metricaction}
(\phi \cdot \ell)(e) = \ell(\phi^{-1}(e)).
\end{equation}  
 Both groups are finite, so both actions are properly discontinuous, and the quotients $\Delta^{| E_{D}| - 1}/ \Aut(D)$ and $\Delta^{| E_{D}| - 1}/ \Aut_0(D)$ are good orbifolds (quotients of a manifold by a finite group).

Let $D'$ be a digraph and $S\subseteq E_{D'}$ a non-empty set of edges. We say that $S$ is \emph{admissible} in $D'$ if the inclusion $\iota_{S}\colon D'[S]\hookrightarrow D'$ is a GLMY-homotopy equivalence. Note that a homotopy inverse $r_{S}\colon D'\to D'[S]$ of $\iota_{S}$ is unique up to homotopy. 

A \emph{marking} of $D$ is a pair $(D',f)$, where $D'$ is a digraph and $f\colon D\to D'$ is a GLMY-homotopy equivalence. If $S$ is admissible in $D'$, then $(D'[S],r_{S}\circ f)$ is again a marking of $D$; it is called the \emph{sub-marking} of $(D',f)$ on $S$, and we write $(D',f)|_{S}=(D'[S],r_{S}\circ f)$. Since $r_{S}$ is unique up to homotopy, sub-markings are well defined up to homotopy of the marking, and equalities of sub-markings mean equalities up to homotopy of the marking.

A \emph{marked metric digraph} of $D$ is a triple $(D',\ell,f)$, where $(D',f)$ is a marking of $D$ and $\ell$ is a metric on $D'$.

\begin{lemma}[nested admissible sets]\label{lemma:two-out-of-three}
Let $S\subseteq S'\subseteq E_{D'}$ with $S'$ admissible in $D'$.
Then $S$ is admissible in $D'$ if and only if $S$ is admissible in $D'[S']$.
Furthermore, $r_{S}^{D'}\simeq r_{S}^{D'[S']}\circ r_{S'}^{D'}$ (the superscript denotes the ambient digraph), Consequently, the sub-marking $(D',f)|_{S}$ is the same whether $S$ is regarded inside $D'$ or inside $D'[S']$. 
\end{lemma}
\begin{proof}
Put $H=D'[S']$. We have $\iota^{D'}_{S}=\iota^{D'}_{H}\circ\iota^{H}_{S}$. If $\iota^{H}_{S}$ is an equivalence, so is the composite. Conversely, $\iota^{H}_{S}\simeq r^{D'}_{H}\circ\iota^{D'}_{H}\circ\iota^{H}_{S}=r^{D'}_{H}\circ\iota^{D'}_{S}$ is a composite of equivalences. The last claim holds because $r^{H}_{S}\circ r^{D'}_{H}$ is a homotopy inverse of $\iota^{D'}_{S}$, and homotopy inverses are unique up to homotopy.
\end{proof}

A marking $(D',f)$ of $D$ is called \emph{$N$-admissible} if $|V_{D'}|\le N$ and $D'$ admits a volume-$1$ edge-length assignment $\ell\colon E_{D'}\to\mathbb{R}_{\ge0}$, $\sum_{e}\ell(e)=1$, whose support $\operatorname{supp}(\ell)=\{e\in E_{D'}\mid\ell(e)>0\}$ is admissible in $D'$. A triple $(D',\ell,f)$ with $(D',f)$ an $N$-admissible marking and $\ell$ such an edge-length assignment is called an \emph{$N$-admissible marked metric digraph}.

\begin{definition}\label{definition:teichmuller-space}
The \emph{$N$-Teichm\"uller space} $\T_{N}(D)$ is the set of equivalence classes of $N$-admissible marked metric digraphs $(D',\ell,f)$ under the equivalence relation $\sim$ generated by the following two operations.
\begin{itemize}
\item \emph{Isomorphism:} $(D_{1},\ell_{1},f_{1})\sim(D_{2},\ell_{2},f_{2})$ if there is a digraph isomorphism $\phi\colon D_{1}\to D_{2}$ that is an isometry, that is, $\ell_{2}(\phi(e))=\ell_{1}(e)$ for all $e$ (equivalently $\phi\cdot\ell_{1}=\ell_{2}$), and $\phi\circ f_{1}\simeq f_{2}$.
\item \emph{Face-gluing via inclusion:} if $S\subseteq E_{D'}$ is admissible and $\ell(e)=0$ for all $e\in E_{D'}\setminus S$, then
\[
(D',\ell,f)\sim(D'[S],\ell|_{S},r_{S}\circ f).
\]
\end{itemize}
\end{definition}

By Lemma~\ref{lemma:two-out-of-three}, $\operatorname{supp}(\ell)$ is admissible in $D'[S]$ in the face-gluing, so the right-hand side is again $N$-admissible.

A marked metric digraph $(D',\ell,f)$ is \emph{reduced} if $\ell(e)>0$ for every edge $e$ of $D'$.
Two reduced marked metric digraphs are \emph{isomorphic} if there is an isomorphism as in the first operation above.

\begin{remark}[normal form]\label{remark:normal-form}
Let $(D',\ell,f)$ be an $N$-admissible marked metric digraph, let $S=\operatorname{supp}(\ell)$, $H=D'[S]$ and $r=r_{S}$.
\begin{enumerate}
\item[(i)] $(D',\ell,f)\sim(H,\ell|_{H},r\circ f)$, and $(H,\ell|_{H},r\circ f)$ is reduced.
Its isomorphism class does not depend on the choice of $r$.
We call it the \emph{normal form} of $(D',\ell,f)$.
\item[(ii)] Two $N$-admissible marked metric digraphs are equivalent if and only if their normal forms are isomorphic.
Consequently $[(D',\ell,f)]\mapsto[(H,\ell|_{H},r\circ f)]$ is a bijection from $\T_{N}(D)$ onto the set of isomorphism classes of reduced marked metric digraphs $(H,\ell,g)$ with $|V_{H}|\le N$ and $g\colon D\to H$ a homotopy equivalence.
\end{enumerate}
\end{remark}
\subsubsection*{Topology of $\T_{N}(D)$.}

Let $(D',f)$ be a marking of $D$ with $|V_{D'}|\le N$. Let $\bar{\Delta}(D',f)\subseteq\mathbb{R}^{E_{D'}}$ be the standard closed simplex $\{x\mid x_{e}\ge0,\ \sum_{e}x_{e}=1\}$, where $\mathbb{R}^{E_{D'}}$ is the space of functions $E_{D'}\to\mathbb{R}$, with coordinates indexed by the elements of $E_{D'}$.

For $x\in\bar{\Delta}(D',f)$ write $\operatorname{supp}(x)=\{e\mid x_{e}>0\}$ and $H_{x}=D'[\operatorname{supp}(x)]$. Let $\Delta(D',f)$ be the open top face ($x_{e}>0$ for all $e$), that is, the space of metrics on $D'$, and let
\[
\Delta_{\mathrm{adm}}(D',f)=\bigl\{x\in\bar{\Delta}(D',f)\ \bigm|\ \operatorname{supp}(x)\text{ is admissible in }D'\bigr\}.
\]
It is the union of the open faces $\Delta(D'[S],r_{S}\circ f)$ over the admissible sets $S$, and it contains $\Delta(D',f)$. For $x\in\Delta_{\mathrm{adm}}(D',f)$ the triple $(D',x,f)$ is an $N$-admissible marked metric digraph, and we define
\[
J_{D',f}\colon\Delta_{\mathrm{adm}}(D',f)\to T_{N}(D),\qquad J_{D',f}(x)=[(D',x,f)].
\]
Let $j_{D',f}=J_{D',f}|_{\Delta(D',f)}$ be the restriction to the open simplex. The image $\mathcal{S}(D',f)=j_{D',f}(\Delta(D',f))$ is called the \emph{Teichm\"uller cell} of the marking $(D',f)$.

\begin{proposition}\label{proposition:cells}
Let $\ell,\ell'\in\Delta(D',f)$. Then $j_{D',f}(\ell)=j_{D',f}(\ell')$ if and only if $\ell'=\alpha\cdot\ell$ for some $\alpha\in\operatorname{Aut}_{0}(D')$. Hence $j_{D',f}$ induces a bijection $\bar{\jmath}_{D',f}\colon\Delta(D',f)/\operatorname{Aut}_{0}(D')\to \mathcal{S}(D',f)$.
\end{proposition}

\begin{proof}
Let $\alpha\in\operatorname{Aut}_{0}(D')$. Then $\alpha\circ f\simeq\operatorname{id}_{D'}\circ f=f$, so $\alpha\colon(D',\ell,f)\to(D',\alpha\cdot\ell,f)$ is an isomorphism, and $j_{D',f}(\ell)=j_{D',f}(\alpha\cdot\ell)$. Conversely, both triples are reduced, so by Remark~\ref{remark:normal-form}(ii) there is an automorphism $\alpha$ of $D'$ with $\alpha\cdot\ell=\ell'$ and $\alpha\circ f\simeq f$. Let $g$ be a homotopy inverse of $f$. Then $\alpha\simeq\alpha\circ f\circ g\simeq f\circ g\simeq\operatorname{id}_{D'}$, so $\alpha\in\operatorname{Aut}_{0}(D')$.
\end{proof}
Proposition~\ref{proposition:cells} thus identifies each cell $\mathcal{S}(D',f)$ with the quotient $\Delta(D',f)/\operatorname{Aut}_{0}(D')$, and this bijection is in fact a homeomorphism when $\mathcal{S}(D',f)$ carries the subspace topology of $\T_{N}(D)$.
The quotient is an orbifold of dimension $|E_{D'}|-1$, whose singular points, in the sense of orbifold isotropy, are the metrics fixed by some $\alpha\neq\operatorname{id}_{D'}$ in $\operatorname{Aut}_{0}(D')$. Its underlying space can be a manifold: for $D'=C_{3}$ it is an open $2$-simplex modulo a rotation of order three, which is an open disc.

\begin{definition}[weak topology]\label{definition:weak-topology}
Give each $\Delta_{\mathrm{adm}}(D',f)\subseteq\mathbb{R}^{E_{D'}}$ the Euclidean topology. The \emph{weak topology} on $\T_{N}(D)$ is the final topology for the family of maps $J_{D',f}$: a set $U\subseteq T_{N}(D)$ is open if and only if $J_{D',f}^{-1}(U)$ is open in $\Delta_{\mathrm{adm}}(D',f)$ for every marking $(D',f)$ with $|V_{D'}|\le N$.
\end{definition}

Let $\mathcal{M}_{N}$ be the set of isomorphism classes of markings $(D',f)$ with $|V_{D'}|\le N$. It is finite, since there are finitely many digraphs with at most $N$ vertices and finitely many maps $D\to D'$. Then $\T_{N}(D)$ is the quotient of $\bigsqcup_{(D',f)\in\mathcal{M}_{N}}\Delta_{\mathrm{adm}}(D',f)$ by $\sim$. Hence it is a finite union of Teichm\"uller cells, each of which is, as a set, an open simplex modulo a finite group of coordinate permutations (Proposition~\ref{proposition:cells}), and these cells are glued along admissible faces.

Let $Z$ be a space.
\begin{enumerate}
\item[(1)] A map $g\colon T_{N}(D)\to Z$ is continuous if and only if $g\circ J_{D',f}$ is continuous on $\Delta_{\mathrm{adm}}(D',f)$ for every $(D',f)\in\mathcal{M}_{N}$.
\item[(2)] A map $H\colon T_{N}(D)\times[0,1]\to Z$ is continuous if and only if $H\circ(J_{D',f}\times\operatorname{id})$ is continuous on $\Delta_{\mathrm{adm}}(D',f)\times[0,1]$ for every $(D',f)\in\mathcal{M}_{N}$.
Indeed, the product of a quotient map with the locally compact space $[0,1]$ is a quotient map.
In particular, a family of continuous maps $H_{D',f}\colon\Delta_{\mathrm{adm}}(D',f)\times[0,1]\to Z$ defines a homotopy on $\T_{N}(D)$ if and only if
$
J_{D',f}(x)=J_{D'',f'}(y)\ \Longrightarrow\ H_{D',f}(x,s)=H_{D'',f'}(y,s)\quad\text{for all }s\in[0,1].
$
\end{enumerate}

\begin{remark}[the family $\{T_{N}(D)\}_{N\ge n}$]\label{remark:family}
For $n\le N\le N'$, the map $\iota_{N,N'}\colon T_{N}(D)\to T_{N'}(D)$, $[(D',\ell,f)]\mapsto[(D',\ell,f)]$, is well defined and injective by Remark~\ref{remark:normal-form}(ii). It is a closed embedding and it commutes with the action of $\Mod(D)$ (Subsection~\ref{subsection:action-of-the-mapping-class-group}).  Thus $T_{n}(D)\subsetneq T_{n+1}(D)\subsetneq\cdots$ is an increasing sequence of closed subspaces, whose union is the set of isomorphism classes of reduced marked metric digraphs $(H,\ell,g)$ with $H$ finite. The inclusions are not homotopy equivalences in general: $T_{n}(D)$ and $T_{n+1}(D)$ are contractible (Theorems~\ref{thm:t-n-contractible} and~\ref{thm:t-n+1-contractible}), but $T_{6}(C_{3})$ is not (Theorem~\ref{theorem:homology-of-t6-c3}).
\end{remark}

\begin{remark}\label{remark:dependence-on-base-digraph}

Unlike the outer space of a graph, $\T_{N}(D)$ depends on the GLMY homotopy type of the base digraph $D$, and not only on its GLMY fundamental group $\pi_{1}(D)$. (In this remark only, $D$ is an arbitrary finite connected digraph, not necessarily a GLMY-core: the definitions of this section make sense in that generality.) Indeed, let $h\colon D\to\tilde{D}$ be a homotopy equivalence with homotopy inverse $\bar{h}$. Then $[(D',\ell,\tilde{f})]\mapsto[(D',\ell,\tilde{f}\circ h)]$ is a homeomorphism $\T_{N}(\tilde{D})\to \T_{N}(D)$, with inverse induced by $\bar{h}$. Precomposition with $h$ commutes with isomorphisms of markings and with $f\mapsto r_{S}\circ f$, and it does not change $D'$, $\ell$ or the admissible sets. So it is well defined, maps $J_{D',\tilde{f}}$ to $J_{D',\tilde{f}\circ h}$, and respects the weak topology. In particular, $\T_{N}(D)\cong T_{N}(\operatorname{core}(D))$, by $[(D',\ell,f)]\mapsto[(D',\ell,f\circ\iota)]$ for the inclusion $\iota\colon C\to D$ of a GLMY-core $C$ of $D$, and this homeomorphism does not depend on the choice of $\operatorname{core}(D)$ by Corollary~\ref{corollary:canonical-isomorphism-of-cores}.

\end{remark}

\subsection{Orbit space description and examples}
Let $\mathbb{K}_{N}$ be the complete digraph on $\{1,\dots,N\}$ (all $N(N-1)$ edges). The group $S_{N}$ permutes the edges of $\mathbb{K}_{N}$, hence it acts on the simplex $\bar{\Delta}(\mathbb{K}_{N})$ as in~\eqref{metricaction}. Suppose that $\operatorname{Aut}(D)=\operatorname{Aut}_{0}(D)$. Then for every digraph $G\simeq D$ any two homotopy equivalences $f,f'\colon D\to G$ are homotopic. Indeed, let $g$ be a homotopy inverse of $f$. Then $g\circ f'$ is a homotopy equivalence $D\to D$, hence an automorphism of $D$ because $D$ is a GLMY-core, hence $g\circ f'\simeq\operatorname{id}_{D}$. So $f'\simeq f\circ g\circ f'\simeq f$. So the marking plays no role, i.e.,  if $G_{1},G_{2}\simeq D$, then $(G_{1},x_{1},f_{1})$ and $(G_{2},x_{2},f_{2})$ are isomorphic if and only if there is a digraph isomorphism $\phi\colon G_{1}\to G_{2}$ with $\phi\cdot x_{1}=x_{2}$.
Put
$
X=\bigl\{x\in\bar{\Delta}(\mathbb{K}_{N})\ \bigm|\ \mathbb{K}_{N}[\operatorname{supp}(x)]\simeq D\bigr\}$ and $H_{x}=\mathbb{K}_{N}[\operatorname{supp}(x)]$, write $V_{x}$ for the vertex set of $H_{x}$. Then $X$ is $S_{N}$-invariant. Define $J\colon X\to T_{N}(D)$ by $J(x)=[(H_{x},x,f_{x})]$, where $f_{x}\colon D\to H_{x}$ is any homotopy equivalence.

\begin{proposition}\label{proposition:orbit-space}
Suppose that $\operatorname{Aut}(D)=\operatorname{Aut}_{0}(D)$. Assume
\begin{enumerate}
\item[$(\ast)$] if $S'\subseteq S\subseteq E_{\mathbb{K}_{N}}$ with $\mathbb{K}_{N}[S']\simeq D\simeq\mathbb{K}_{N}[S]$, then $S'$ is admissible in $\mathbb{K}_{N}[S]$.
\end{enumerate}
Then $J$ induces a homeomorphism $X/S_{N}\cong T_{N}(D)$.
\end{proposition}
\begin{proof}
By Remark~\ref{remark:normal-form}(ii), a point of $\T_{N}(D)$ is represented by a reduced marked metric digraph $(H,\ell,g)$ with $H\simeq D$ and $|V_{H}|\le N$. Choose an injection $\kappa\colon V_{H}\to\{1,\dots,N\}$ and define $x\in\bar{\Delta}(\mathbb{K}_{N})$ by $x_{(\kappa(u),\kappa(v))}=\ell(u,v)$ for $(u,v)\in E_{H}$ and $x_{e}=0$ for all other edges. Then $H_{x}=\kappa(H)\cong H\simeq D$, so $x\in X$ and $J(x)=[(H,\ell,g)]$. This proves that $J$ is surjective.

Next, the fibres of $J$ are the $S_{N}$-orbits. Each $\sigma\in S_{N}$ is an isomorphism $H_{x}\to H_{\sigma(x)}$ carrying $x$ to $\sigma(x)$, so $J(\sigma(x))=J(x)$.
Conversely, let $J(x)=J(y)$. Then there is an isomorphism $\phi\colon H_{x}\to H_{y}$ with $\phi\cdot x=y$. In particular $\phi\colon V_{x}\to V_{y}$ is a bijection; extend  it by any bijection $\{1,\dots,N\}\setminus V_{x}\to\{1,\dots,N\}\setminus V_{y}$ to a permutation $\sigma\in S_{N}$ (the extension is not unique, but any choice works). Then $\sigma(x)$ and $y$ agree on $\operatorname{supp}(y)=\phi(\operatorname{supp}(x))$ and both vanish elsewhere, so $\sigma(x)=y$. Hence $J$ induces a bijection $X/S_{N}\to T_{N}(D)$.

For $E\subseteq E_{\mathbb{K}_{N}}$ with $G_{E}:=\mathbb{K}_{N}[E]\simeq D$ choose a marking $f_{E}\colon D\to G_{E}$, and put $X_{E}=\{x\in X\mid\operatorname{supp}(x)\subseteq E\}$. These are finitely many closed subsets of $X$ and they cover $X$, since $x\in X_{\operatorname{supp}(x)}$. For $x\in\bar{\Delta}(\mathbb{K}_{N})$ with $\operatorname{supp}(x)\subseteq E$ we have $x\in X$ if and only if $\operatorname{supp}(x)$ is admissible in $G_{E}$, by $(\ast)$ in one direction and by $G_{E}\simeq D$ in the other. So $X_{E}=\Delta_{\mathrm{adm}}(G_{E},f_{E})$ as subspaces of $\mathbb{R}^{E_{\mathbb{K}_{N}}}$. By face-gluing and the uniqueness of markings, $J|_{X_{E}}=J_{G_{E},f_{E}}$, which is continuous. Hence $J$ is continuous by pasting lemma.

We will now show that $J$ is a quotient map. Let $W\subseteq T_{N}(D)$ with $J^{-1}(W)$ open in $X$.
For a marking $(G,f)$ with $|V_{G}|\le N$ choose an injection $\kappa_{G}\colon V_{G}\to\{1,\dots,N\}$ and let $\operatorname{ext}_{G}\colon\Delta_{\mathrm{adm}}(G,f)\to X$ be extension by zero along $\kappa_{G}$.
It is an $\ell^{1}$-isometric embedding, hence continuous.
By face-gluing $J_{G,f}=J\circ\operatorname{ext}_{G}$, so $J_{G,f}^{-1}(W)=\operatorname{ext}_{G}^{-1}(J^{-1}(W))$ is open for every marking $(G,f)$.
By Definition~\ref{definition:weak-topology}, $W$ is open.

Thus $J$ is a quotient map whose fibres are the $S_{N}$-orbits, so it induces a homeomorphism $X/S_{N}\cong T_{N}(D)$.
\end{proof}
\begin{example}\label{example:point}
Let $D=\bullet$ be the digraph with one vertex and no edges, and let $N\ge2$. Here $\operatorname{Aut}(D)=\operatorname{Aut}_{0}(D)=1$, and $(\ast)$ holds because every map between contractible digraphs is a homotopy equivalence. A marking $f\colon\bullet\to G$ is a choice of a vertex of the contractible digraph $G$. Hence $\T_{N}(\bullet)\cong X/S_{N}$ with $X=\{x\in\bar{\Delta}(\mathbb{K}_{N})\mid\mathbb{K}_{N}[\operatorname{supp}(x)]\text{ is contractible}\}$. The space $\T_{N}(\bullet)$ is contractible, since the $S_{N}$-equivariant homotopy $(x,t)\mapsto(1-t)x+tb$ to the uniform vector $b$ stays in $X$, because $\mathbb{K}_{N}$ is contractible.
\end{example}
\begin{example}\label{example:triangle}
Let $D=C_{3}$ be the directed triangle
, and let $N=4$. Here $\operatorname{Aut}(C_{3})=\operatorname{Aut}_{0}(C_{3})\cong\mathbb{Z}/3$, generated by the rotation. Since $\mathbb{K}_{4}$ is contractible, it is not a marking of $C_{3}$, so $X=\{x\in\bar{\Delta}(\mathbb{K}_{4})\mid\mathbb{K}_{4}[\operatorname{supp}(x)]\simeq C_{3}\}$ is a proper subset of $\bar{\Delta}(\mathbb{K}_{4})$. Condition $(\ast)$ holds for $N=4$: it is checked directly on the subgraphs of $\mathbb{K}_{4}$ that are homotopy equivalent to $C_{3}$. Hence $T_{4}(C_{3})\cong X/S_{4}$ by Proposition~\ref{proposition:orbit-space}.

Since markings of digraphs $G\simeq C_{3}$ are unique up to homotopy, the markings up to isomorphism correspond to the isomorphism classes of digraphs $G\simeq C_{3}$ with at most $4$ vertices; for each such $G$ we take $f\colon C_{3}\to G$ to be the inclusion of a core triangle.
These classes are the triangle $C_{3}$ and the following eleven digraphs:
\begin{center}
\begin{tikzpicture}[>=stealth,scale=0.6,every node/.style={font=\scriptsize}]
  \begin{scope}[xshift=0.00cm,yshift=-0.00cm]
    \node (y) at (0.6,1.4) {$y$}; \node (z) at (2.2,1.4) {$z$}; \node (x) at (1.4,0) {$x$};
    \draw[->] (x)--(y); \draw[->] (y)--(z); \draw[->] (z)--(x);
  \end{scope}
  \begin{scope}[xshift=3.55cm,yshift=-0.00cm]
    \node (y) at (0.6,1.4) {$y$}; \node (z) at (2.2,1.4) {$z$}; \node (x) at (1.4,0) {$x$}; \node (w) at (-0.3,0) {$w$};
    \draw[->] (x)--(y); \draw[->] (y)--(z); \draw[->] (z)--(x);
    \draw[->] (x)--(w);
  \end{scope}
  \begin{scope}[xshift=7.10cm,yshift=-0.00cm]
    \node (y) at (0.6,1.4) {$y$}; \node (z) at (2.2,1.4) {$z$}; \node (x) at (1.4,0) {$x$}; \node (w) at (-0.3,0) {$w$};
    \draw[->] (x)--(y); \draw[->] (y)--(z); \draw[->] (z)--(x);
    \draw[->] (w)--(x);
  \end{scope}
  \begin{scope}[xshift=10.64cm,yshift=-0.00cm]
    \node (y) at (0.6,1.4) {$y$}; \node (z) at (2.2,1.4) {$z$}; \node (x) at (1.4,0) {$x$}; \node (w) at (-0.3,0) {$w$};
    \draw[->] (x)--(y); \draw[->] (y)--(z); \draw[->] (z)--(x);
    \draw[->] (x)--(w); \draw[->] (w)--(y);
  \end{scope}
  \begin{scope}[xshift=14.19cm,yshift=-0.00cm]
    \node (y) at (0.6,1.4) {$y$}; \node (z) at (2.2,1.4) {$z$}; \node (x) at (1.4,0) {$x$}; \node (w) at (-0.3,0) {$w$};
    \draw[->] (x)--(y); \draw[->] (y)--(z); \draw[->] (z)--(x);
    \draw[->] (w)--(x); \draw[->] (w)--(y);
  \end{scope}
  \begin{scope}[xshift=17.74cm,yshift=-0.00cm]
    \node (y) at (0.6,1.4) {$y$}; \node (z) at (2.2,1.4) {$z$}; \node (x) at (1.4,0) {$x$}; \node (w) at (-0.3,0) {$w$};
    \draw[->] (x)--(y); \draw[->] (y)--(z); \draw[->] (z)--(x);
    \draw[->] (x)--(w); \draw[->] (y)--(w);
  \end{scope}
  \begin{scope}[xshift=0.00cm,yshift=-4.10cm]
    \node (y) at (0.6,1.4) {$y$}; \node (z) at (2.2,1.4) {$z$}; \node (x) at (1.4,0) {$x$}; \node (w) at (-0.3,0) {$w$};
    \draw[->] (x)--(y); \draw[->] (y)--(z); \draw[->] (z)--(x);
    \draw[->] (w) to[bend left=18] (x); \draw[->] (x) to[bend left=18] (w);
  \end{scope}
  \begin{scope}[xshift=3.55cm,yshift=-4.10cm]
    \node (y) at (0.6,1.4) {$y$}; \node (z) at (2.2,1.4) {$z$}; \node (x) at (1.4,0) {$x$}; \node (w) at (-0.3,0) {$w$};
    \draw[->] (x)--(y); \draw[->] (y)--(z); \draw[->] (z)--(x);
    \draw[->] (w) to[bend left=18] (x); \draw[->] (x) to[bend left=18] (w); \draw[->] (w)--(y);
  \end{scope}
  \begin{scope}[xshift=7.10cm,yshift=-4.10cm]
    \node (y) at (0.6,1.4) {$y$}; \node (z) at (2.2,1.4) {$z$}; \node (x) at (1.4,0) {$x$}; \node (w) at (1.4,-1.3) {$w$};
    \draw[->] (x)--(y); \draw[->] (y)--(z); \draw[->] (z)--(x);
    \draw[->] (w)--(x); \draw[->] (w) to[bend left=22] (y); \draw[->] (z) to[bend left=22] (w);
  \end{scope}
  \begin{scope}[xshift=10.64cm,yshift=-4.10cm]
    \node (y) at (0.6,1.4) {$y$}; \node (z) at (2.2,1.4) {$z$}; \node (x) at (1.4,0) {$x$}; \node (w) at (1.4,-1.3) {$w$};
    \draw[->] (x)--(y); \draw[->] (y)--(z); \draw[->] (z)--(x);
    \draw[->] (x)--(w); \draw[->] (w) to[bend right=22] (z);
  \end{scope}
  \begin{scope}[xshift=14.19cm,yshift=-4.10cm]
    \node (y) at (0.6,1.4) {$y$}; \node (z) at (2.2,1.4) {$z$}; \node (x) at (1.4,0) {$x$}; \node (w) at (1.4,-1.3) {$w$};
    \draw[->] (x)--(y); \draw[->] (y)--(z); \draw[->] (z)--(x);
    \draw[->] (x) to[bend left=18] (w); \draw[->] (w) to[bend left=18] (x); \draw[->] (z) to[bend left=22] (w);
  \end{scope}
  \begin{scope}[xshift=17.74cm,yshift=-4.10cm]
    \node (y) at (0.6,1.4) {$y$}; \node (z) at (2.2,1.4) {$z$}; \node (x) at (1.4,0) {$x$}; \node (w) at (1.4,-1.3) {$w$};
    \draw[->] (x)--(y); \draw[->] (y)--(z); \draw[->] (z)--(x);
    \draw[->] (x) to[bend left=18] (w); \draw[->] (w) to[bend left=18] (x); \draw[->] (w) to[bend left=22] (y); \draw[->] (z) to[bend left=22] (w);
  \end{scope}
\end{tikzpicture}
\end{center}

Hence, as a set, $T_{4}(C_{3})$ is the disjoint union of $12$ cells, one for each class. The cell of $(G,f)$ is $\Delta(G)/\operatorname{Aut}(G)$, where $\Delta(G)$ is the open simplex on $E_{G}$ and $\operatorname{Aut}(G)=\operatorname{Aut}_{0}(G)$ by Proposition~\ref{proposition:cells}, since every automorphism of $G$ preserves the marking. It has dimension $|E_{G}|-1$.
\end{example}
\subsection{Topological properties of $\mathcal{T}_{N}(D)$} 

\begin{proposition}\label{proposition:path-connected}
The space $\T_{N}(D)$ is path connected.
\end{proposition}

\begin{proof}
Let $(D',\ell,f)$ be an $N$-admissible marked metric digraph. By Remark~\ref{remark:normal-form}(i) we may assume $\ell(e)>0$ for all $e\in E_{D'}$.

If $D=\bullet$, then $D'$ is contractible with an edge $e$. The set $\{e\}$ is admissible, and the path $t\mapsto J_{D',f}((1-t)\ell+t\mathbf{1}_{e})$ ends at the class of the digraph with one edge and metric $1$, which does not depend on $(D',\ell,f)$..

Now let $D\ne\bullet$.
Let $C\subseteq D'$ be a GLMY-core of $D'$ with inclusion $\iota$ and retraction $r$, which is a homotopy inverse of $\iota$, and put $g=r\circ f\colon D\to C$. It is a homotopy equivalence between GLMY-cores, hence a digraph isomorphism by Theorem~\ref{theorem:existence-and-uniqueness-of-cores}(b). Let $\ell_{C}$ be a metric on $C$ and let $\tilde{\ell}_{C}$ be its extension by zero to $E_{D'}$. Then $(1-t)\ell+t\tilde{\ell}_{C}\in\Delta_{\mathrm{adm}}(D',f)$ for $t\in[0,1]$, because the support is $E_{D'}$ for $t<1$ and $E_{C}$, which is admissible, for $t=1$. So
\[
\gamma(t)=J_{D',f}\bigl((1-t)\ell+t\tilde{\ell}_{C}\bigr)
\]
is a path from $[(D',\ell,f)]$ to $[(D',\tilde{\ell}_{C},f)]$. By face-gluing, $[(D',\tilde{\ell}_{C},f)]=[(C,\ell_{C},r\circ f)]=[(C,\ell_{C},g)]$. Now choose $\ell_{C}=g\cdot\ell_{D}$ for a metric $\ell_{D}$ on $D$. Then $g\colon(D,\ell_{D},\operatorname{id}_{D})\to(C,\ell_{C},g)$ is an isomorphism, and hence $\gamma(1)=[(D,\ell_{D},\operatorname{id}_{D})]=j_{D,\operatorname{id}}(\ell_{D})$. Thus every point of $\T_{N}(D)$ is joined by a path to a point of $j_{D,\operatorname{id}}(\Delta(D,\operatorname{id}))$. This set is path connected, as the continuous image of the convex set $\Delta(D,\operatorname{id})$, so $\T_{N}(D)$ is path connected.
\end{proof}
\subsubsection*{A basis for the weak topology.}

Let $x\in T_N(D)$ have a reduced representative $(H,\ell_H,g)$, and let 
$$m(x)=\min_{e\in E_H}\ell_H(e)>0.$$
Let $(D',f)$ be a marking, $S\subseteq E_{D'}$ admissible, and $r_{S}$ a homotopy inverse of the inclusion $D'[S]\hookrightarrow D'$. A {\it face of $(D',f)$ carrying $(H,\ell_H,g)$} is a pair $(S,\phi)$, where $\phi: D'[S]\xrightarrow{\ \cong\ }H$ is an isomorphism with $\phi\circ(r_S\circ f)\simeq g$. Given such a pair, define $\ell_{\phi}\in\Delta_{\mathrm{adm}}(D',f)$ by
$$\ell_{\phi}(e)=\begin{cases}\ell_H(\phi(e)), & e\in S,\\
0, & e\in E_{D'}\setminus S.
\end{cases}$$
Then $\operatorname{supp}(\ell_{\phi})=S$ is admissible and $[(D',\ell_{\phi},f)]=x$.

Let $0<\epsilon<m(x)$. We say that $p=(D',\ell,f)$, with $\ell\in\Delta_{\mathrm{adm}}(D',f)$, {\it admits an $\epsilon$-face of $x$} if there is a face $(S,\phi)$ of $(D',f)$ carrying $(H,\ell_H,g)$ such that
$$\|\ell-\ell_{\phi}\|_\infty<\epsilon,$$
where $\|\cdot\|_\infty$ is the sup-norm on $\mathbb R^{E_{D'}}$; that is, $|\ell(e)-\ell_H(\phi(e))|<\epsilon$ for $e\in S$ and $\ell(e)<\epsilon$ for $e\notin S$.
\begin{lemma}\label{lemma:epsilon-face}
Suppose that $p=(D',\ell,f)$ admits an $\epsilon$-face of $x$ and that $q=(D'',\ell'',f'')\sim p$.
Then $q$ admits an $\epsilon$-face of $x$.
\end{lemma}

\begin{proof}
Let $(S,\phi)$ be the face for $p$, and put $T=\operatorname{supp}(\ell)$, $T''=\operatorname{supp}(\ell'')$; both are admissible.
Since $\epsilon<m(x)$, we have $\ell(e)>\ell_{H}(\phi(e))-\epsilon\ge m(x)-\epsilon>0$ for every $e\in S$, so $S\subseteq T$.
By Remark~\ref{remark:normal-form}(ii) there is an isomorphism $\psi\colon D'[T]\to D''[T'']$ with $\ell''\circ\psi=\ell|_{T}$ and $\psi\circ(r_{T}\circ f)\simeq r_{T''}\circ f''$.
Put $S''=\psi(S)$ and $\phi''=\phi\circ\psi^{-1}$.
By Lemma~\ref{lemma:two-out-of-three}, $S$ is admissible in $D'[T]$, hence $S''$ is admissible in $D''[T'']$, and so in $D''$, and $$r_{S''}\circ f''\simeq r_{S''}^{D''[T'']}\circ r_{T''}\circ f''\simeq\psi\circ r_{S}^{D'[T]}\circ r_{T}\circ f\simeq\psi\circ r_{S}\circ f.$$
Hence $\phi''\circ(r_{S''}\circ f'')\simeq\phi\circ(r_{S}\circ f)\simeq g$, so $(S'',\phi'')$ is a face of $(D'',f'')$ carrying $x$.
Furthermore, $\|\ell''-\ell''_{\phi''}\|_{\infty}=\|\ell-\ell_{\phi}\|_{\infty}<\epsilon$.
\end{proof}

For $0<\epsilon<m(x)$ we define $W(x,\epsilon)$ to be the set of all points of $T_N(D)$ having a representative that admits an $\epsilon$-face of $x$, i.e., 
$$W(x,\epsilon)=\bigl\{[(D',\ell,f)]\ \big|\ (D',\ell,f)\text{ admits an }\epsilon\text{-face of }x\bigr\},$$
where $(D',f)\in\mathcal{M}_{N}$. Equivalently, $W(x,\epsilon)$ consists of the points obtained from $x$, along some face $(S,\phi)$ of some marking $(D',f)$, by perturbing the lengths of the edges in $S$ by less than $\epsilon$ and giving the edges outside $S$ length less than $\epsilon$ in such a way that $\sum_{e\in E_{D'}}\ell(e)=1$.

\begin{proposition}[basis of the weak topology]\label{proposition:basis-of-weak-topology}
The collection $\{W(x,\epsilon)\mid x\in T_{N}(D),\ 0<\epsilon<m(x)\}$ is a basis of the weak topology of $\T_{N}(D)$.
\end{proposition}

\begin{proof}
Let $x=[(H,\ell_{H},g)]$. Then $x\in W(x,\epsilon)$, with the $\epsilon$-face $S=E_{H}$, $\phi=\operatorname{id}_{H}$.

By Lemma~\ref{lemma:epsilon-face}, the preimage $J_{D',f}^{-1}(W(x,\epsilon))$ is the set of $\ell\in\Delta_{\mathrm{adm}}(D',f)$ such that $(D',\ell,f)$ admits an $\epsilon$-face of $x$, that is,
\[
J_{D',f}^{-1}\bigl(W(x,\epsilon)\bigr)=\bigcup_{(S,\phi)}\bigl\{\ell\in\Delta_{\mathrm{adm}}(D',f)\bigm|\|\ell-\ell_{\phi}\|_{\infty}<\epsilon\bigr\},
\]
where $(S,\phi)$ runs over the finitely many faces of $(D',f)$ carrying $x$. These sets are open in $\Delta_{\mathrm{adm}}(D',f)$.

Let $x \in U$ be open, and let $\mathcal{F}$ be the finite set of all faces $\delta=((D',f),S,\phi)$ with $(D',f)\in\mathcal{M}_{N}$ carrying $x$. Each $\ell_{\phi_{\delta}}$ lies in $\Delta_{\mathrm{adm}}(D',f)$ and maps to $x\in U$, so there is $\epsilon_{\delta}>0$ with $\{\ell\in\Delta_{\mathrm{adm}}(D',f)\mid\|\ell-\ell_{\phi_{\delta}}\|_{\infty}<\epsilon_{\delta}\}\subseteq J_{D',f}^{-1}(U)$. For $\epsilon=\min(\{\epsilon_{\delta}\}_{\delta\in\mathcal{F}}\cup\{m(x)/2\})$ we get $W(x,\epsilon)\subseteq U$. Hence the sets $W(x,\epsilon)$ are open and every open neighbourhood of $x$ contains one of them, so they form a basis.
\end{proof}

\begin{corollary}\label{corollary:first-countable}
The sets $W(x,1/k)$, $k>1/m(x)$, form a countable neighbourhood basis at $x$, so $\T_{N}(D)$ is first countable.
\end{corollary}

\begin{proof}
$W(x,\epsilon')\subseteq W(x,\epsilon)$ for $\epsilon'<\epsilon$.
\end{proof}

\begin{proposition}\label{proposition:hausdorff}
The space $\T_{N}(D)$ is Hausdorff.
\end{proposition}

\begin{proof}
Let $x\ne y$ in $\T_{N}(D)$ with reduced representatives $(H_{1},\ell_{1},g_{1})$ and $(H_{2},\ell_{2},g_{2})$, and put $m=\min\{m(x),m(y)\}$. Let $I$ be the set of isomorphisms $\psi\colon H_{1}\to H_{2}$ with $\psi\circ g_{1}\simeq g_{2}$; it is finite.
Since $x\ne y$, Remark~\ref{remark:normal-form}(ii) shows that no $\psi\in I$ satisfies $\ell_{2}\circ\psi=\ell_{1}$. Hence
\[
\delta=\min_{\psi\in I}\max_{e\in E_{H_{1}}}|\ell_{2}(\psi(e))-\ell_{1}(e)|>0
\]
(with $\delta=\infty$ if $I=\emptyset$).
Choose $\epsilon$ with $0<\epsilon<m/2$ and $2\epsilon<\delta$. The sets $W(x,\epsilon)$ and $W(y,\epsilon)$ are open neighbourhoods of $x$ and $y$ (Proposition~\ref{proposition:basis-of-weak-topology}).
We show that they are disjoint.

Suppose $z\in W(x,\epsilon)\cap W(y,\epsilon)$ and let $p=(D',\ell,f)$ be a representative of $z$. By Lemma~\ref{lemma:epsilon-face}, $p$ admits an $\epsilon$-face $(S,\phi)$ of $x$ and an $\epsilon$-face $(S',\phi')$ of $y$.

For $e\in S$ we have $\ell(e)>\ell_{1}(\phi(e))-\epsilon\ge m-\epsilon>\epsilon$, while $\ell(e)<\epsilon$ for $e\notin S$. Hence $S=\{e\mid\ell(e)>\epsilon\}$, and the same argument gives $S'=\{e\mid\ell(e)>\epsilon\}$, so $S=S'$. We claim that $\psi:=\phi'\circ\phi^{-1}\colon H_{1}\to H_{2}$ lies in $I$. It is an isomorphism, and since $S=S'$ we use the same $r_{S}$ for both faces:
\[
\psi\circ g_{1}\simeq\psi\circ\phi\circ(r_{S}\circ f)=\phi'\circ(r_{S}\circ f)\simeq g_{2}.
\]
Every edge of $H_{1}$ has the form $\phi(e_{0})$ with $e_{0}\in S$, and
\[
|\ell_{2}(\psi(\phi(e_{0})))-\ell_{1}(\phi(e_{0}))|\le|\ell_{2}(\phi'(e_{0}))-\ell(e_{0})|+|\ell(e_{0})-\ell_{1}(\phi(e_{0}))|<2\epsilon<\delta,
\]
which contradicts the definition of $\delta$ for $\psi\in I$. Hence $W(x,\epsilon)\cap W(y,\epsilon)=\emptyset$, and $\T_{N}(D)$ is Hausdorff.
\end{proof}
\subsection{The action of $\Mod(D)$ on $\mathcal{T}_{N}(D)$}\label{subsection:action-of-the-mapping-class-group}

The mapping class group $\Mod(D)$ acts on $\mathcal{T}_{N}(D)$ by changing the marking.
For a homotopy equivalence $\alpha\colon D\to D$ let $\alpha^{-1}$ denote a homotopy inverse, which is unique up to homotopy.
For an $N$-admissible marked metric digraph $(D',\ell,f)$ put
\[
  \alpha\cdot(D',\ell,f)=(D',\ell,f\circ\alpha^{-1}).
\]
Note that $\alpha\cdot(D',\ell,f)$ is an $N$-admissible marked metric digraph and its class depends only on $[\alpha]$. The action also respects isomorphism and face-gluing via inclusion in Definition~\ref{definition:teichmuller-space}, and hence defines an action of $\Mod(D)$ on the set $\mathcal{T}_{N}(D)$.
We also have $\Delta_{\mathrm{adm}}(D',f)=\Delta_{\mathrm{adm}}(D',f\circ\alpha^{-1})$ and $[\alpha]\circ J_{D',f}=J_{D',f\circ\alpha^{-1}}$, and hence each $[\alpha]$ is a homeomorphism of $\mathcal{T}_{N}(D)$ for the weak topology.

\begin{proposition}\label{proposition:orbits-of-the-mapping-class-group}
The map $[(D',\ell,f)]\mapsto\bigl(D'[\operatorname{supp}(\ell)],\ell|_{\operatorname{supp}(\ell)}\bigr)$ induces a bijection from the set of $\Mod(D)$-orbits in $\mathcal{T}_{N}(D)$ onto the set of isometry classes of metric digraphs $(H,\ell)$ with $H\simeq D$, $|V_{H}|\le N$ and $\ell(e)>0$ for all edges $e$ of $H$ and total length one, $\sum_{e}\ell(e)=1$.
Here an isometry is a digraph isomorphism which preserves the lengths.
\end{proposition}
\begin{proof}
By Remark~\ref{remark:normal-form}(ii), the point $[(D',\ell,f)]$ has the normal form $(H,\ell|_{H},r\circ f)$ with $H=D'[\operatorname{supp}(\ell)]$, which is unique up to isomorphism. Thus, the isometry class of $(H,\ell|_{H})$ is well defined on $\mathcal{T}_{N}(D)$. It is constant on $\Mod(D)$-orbits, since the action does not change $H$ and $\ell$. It is surjective because every $(H,\ell)$ with $H\simeq D$ has a marking $g\colon D\to H$. 
Let $(H,\ell,g)$ and $(H',\ell',g')$ be reduced marked metric digraphs and let $\varphi\colon(H,\ell)\to(H',\ell')$ be an isometry. Let $\bar{g}'$ be a homotopy inverse of $g'$. Then $\beta=\bar{g}'\circ\varphi\circ g\colon D\to D$ is a homotopy equivalence, and $g'\circ\beta\simeq\varphi\circ g$. So $\varphi$ is an isomorphism $(H,\ell,g)\to(H',\ell',g'\circ\beta)$, that is, $[(H,\ell,g)]=[\beta^{-1}]\cdot[(H',\ell',g')]$. Thus the two points lie in the same orbit.
\end{proof}

\section{The spine: a compact deformation retract}\label{section:spine}

The spine of outer space is the $\operatorname{Out}(F_{n})$-equivariant deformation retract given by the poset of marked graphs ordered by forest collapses.


The space $\T_{N}(D)$ is a finite union of Teichm\"uller cells, glued along admissible faces. It is not even a simplicial complex, which makes it hard to understand or to compute its homology. In this section we construct a finite regular $\Delta$-complex $K_{N}(D)$, a deformation retract of $\T_{N}(D)$, the analogue of the spine of outer space.

\subsubsection*{Layers and the retraction}

Let $(D',f)$ be a marking of $D$ with $|V_{D'}|\le N$, and let $x\in\bar{\Delta}(D',f)$. Let $v_{1}>\dots>v_{m}>0$ be the positive values of $x$. The sets $S_{j}=\{e\in E_{D'}\mid x_{e}\ge v_{j}\}$, $1\le j\le m$, are called the \emph{superlevel sets} of $x$. Then $S_{1}\subsetneq\dots\subsetneq S_{m}=\operatorname{supp}(x)$.
For $\emptyset\ne S\subseteq E_{D'}$ put
\[
\lambda_{S}(x)=\max\Bigl\{0,\ \min_{e\in S}x_{e}-\max_{e\in E_{D'}\setminus S}x_{e}\Bigr\}\qquad(\max\emptyset:=0).
\]
Each $\lambda_{S}$ is continuous. It is easy to see that $\lambda_{S}(x)>0$ if and only if $S$ is a superlevel set $S_{j}$ of $x$, and then $\lambda_{S_{j}}(x)=v_{j}-v_{j+1}$ (with $v_{m+1}:=0$). We call $\lambda_{S_{j}}(x)$ the \emph{layer} of $x$ at $S_{j}$.
Hence the vector $x$ is the sum of its layers,
\[
x=\sum_{S}\lambda_{S}(x)\,\mathbf{1}_{S},\qquad\sum_{S}\lambda_{S}(x)\,|S|=1,
\]
where $\mathbf{1}_{S}$ is the indicator vector of $S$.

Layers are needed because $\Delta_{\mathrm{adm}}(D',f)$ is not a union of closed faces: a metric $x$ is a positive combination of the barycentres of its superlevel sets, and the retraction below deletes those layers whose set is not admissible and renormalizes. In outer space the missing faces form a closed set, since a subset of a forest is a forest; for digraphs this can fail.


\begin{definition}[the spine]\label{definition:spine}
Let $K(D',f)\subseteq\Delta_{\mathrm{adm}}(D',f)$ be the set of vectors all of whose superlevel sets are admissible, and let
\[
K_{N}(D)=\bigcup_{(D',f)\in\mathcal{M}_{N}}J_{D',f}\bigl(K(D',f)\bigr)\subseteq T_{N}(D).
\]
\end{definition}
For $x\in\Delta_{\mathrm{adm}}(D',f)$ put
\[
\Lambda(x)=\sum_{S\text{ admissible}}\lambda_{S}(x)\,|S|,\qquad
\pi(x)=\frac{1}{\Lambda(x)}\sum_{S\text{ admissible}}\lambda_{S}(x)\,\mathbf{1}_{S}.
\]
Since $\operatorname{supp}(x)$ is admissible and $\lambda_{\operatorname{supp}(x)}(x)=v_{m}>0$, we have $\Lambda(x)\ge v_{m}|\operatorname{supp}(x)|>0$.  The superlevel sets of $\pi(x)$ are exactly the admissible superlevel sets of $x$, and $\operatorname{supp}(\pi(x))=\operatorname{supp}(x)$. In particular $\pi(x)\in K(D',f)$, and $\pi(x)=x$ if $x\in K(D',f)$.
So $\pi\colon\Delta_{\mathrm{adm}}(D',f)\to K(D',f)$ is well defined and continuous. Geometrically, $\pi$ deletes the inadmissible layers of $x$ and renormalizes.
Define
\[
R_{s}(x)=(1-s)\,x+s\,\pi(x)\qquad(0\le s\le1).
\]
Then $R_{s}(x)=x$ for $x\in K(D',f)$, and $\operatorname{supp}(R_{s}(x))=\operatorname{supp}(x)$ for all $s$.

\begin{theorem}\label{theorem:spine-deformation-retraction}
The maps $R_{s}\colon\Delta_{\mathrm{adm}}(D',f)\to\Delta_{\mathrm{adm}}(D',f)$ are compatible with the equivalence relation, and induce a strong deformation retraction $R\colon T_{N}(D)\times[0,1]\to T_{N}(D)$ of $\T_{N}(D)$ onto $K_{N}(D)$.
\end{theorem}

\begin{proof}
We first note that $R_{s}$ is compatible with isomorphisms of markings and with passing to the support. An isomorphism of markings $\phi\colon(D',f)\to(D'',f')$ permutes the edges and preserves admissibility, and $\lambda_{\phi(S)}(\phi\cdot x)=\lambda_{S}(x)$. Hence $\Lambda(\phi\cdot x)=\Lambda(x)$, $\pi(\phi\cdot x)=\phi\cdot\pi(x)$ and $R_{s}(\phi\cdot x)=\phi\cdot R_{s}(x)$.
Let $x\in\Delta_{\mathrm{adm}}(D',f)$ and $H=D'[\operatorname{supp}(x)]$. Since $x$ vanishes outside $H$, we have $\lambda_{S}(x)=\lambda_{S}(x|_{H})$ for $S\subseteq E_{H}$, and $\lambda_{S}(x)=0$ for $S\not\subseteq E_{H}$, because $\min_{e\in S}x_{e}=0$. By Lemma~\ref{lemma:two-out-of-three}, a set $S\subseteq E_{H}$ is admissible in $D'$ if and only if it is admissible in $H$. Hence $\Lambda(x)=\Lambda(x|_{H})$, $\pi(x)|_{H}=\pi(x|_{H})$ and $R_{s}(x)|_{H}=R_{s}(x|_{H})$, so the normal form of $R_{s}(x)$ is $(H,R_{s}(x|_{H}),r_{E_{H}}\circ f)$.

Now let $(D',x,f)\sim(D'',y,f')$. By Remark~\ref{remark:normal-form}(ii) the normal forms are isomorphic, so by the above the normal forms of $R_{s}(x)$ and $R_{s}(y)$ are isomorphic, that is, $R_{s}(x)\sim R_{s}(y)$. So $R$ is well defined on $\T_{N}(D)\times[0,1]$, and it is continuous by the continuity criterion for homotopies on $\T_{N}(D)$ following Definition~\ref{definition:weak-topology}. Finally $R_{0}=\operatorname{id}$, $R_{1}(T_{N}(D))\subseteq K_{N}(D)$, and $R_{s}$ fixes $K_{N}(D)$ pointwise.
\end{proof}
For a non-empty admissible set $S\subseteq E_{D'}$ of a marking $(D',f)$ let $b_{S}=\frac{1}{|S|}\mathbf{1}_{S}$ be the barycentre of $S$.

\begin{definition}[marked chain]\label{definition:marked-chain}
A \emph{marked chain} is a pair $c=\bigl((D',f),(S_{1}\subsetneq\dots\subsetneq S_{k})\bigr)$, where $(D',f)$ is a marking with $|V_{D'}|\le N$ and $S_{1}\subsetneq\dots\subsetneq S_{k}$ is a chain of admissible subsets of $E_{D'}$ with $S_{k}=E_{D'}$.
Two marked chains $\bigl((D',f),(S_{i})\bigr)$ and $\bigl((D'',f'),(S'_{i})\bigr)$ are \emph{isomorphic} if there is an isomorphism of markings $\phi\colon(D',f)\to(D'',f')$ with $\phi(S_{i})=S'_{i}$ for all $i$.
Let $\mathcal{C}_{N}(D)$ be the (finite) set of isomorphism classes of marked chains.
For $c$ as above, define
\[
\sigma_{c}\colon\Delta^{k-1}\to T_{N}(D),\qquad\sigma_{c}(t)=J_{D',f}\Bigl(\sum_{i=1}^{k}t_{i}\,b_{S_{i}}\Bigr),
\]
which depends only on the isomorphism class of $c$.
\end{definition}

\begin{remark}\label{remark:chains-in-spine}
Let $(D',f)$ be a marking and $S_{1}\subsetneq\dots\subsetneq S_{k}$ a chain of admissible subsets of $E_{D'}$.
For $t\in\Delta^{k-1}$ the vector $x_{t}=\sum_{i}t_{i}b_{S_{i}}$ has admissible support, and its superlevel sets are the $S_{i}$ with $t_{i}>0$, so $x_{t}\in K(D',f)$.
Conversely, every $x\in K(D',f)$ equals $x_{t}$ for the chain of its superlevel sets and $t_{i}=\lambda_{S_{i}}(x)\,|S_{i}|$, and the chain and $t$ are determined by $x$ if all $t_{i}>0$.
\end{remark}

\begin{remark}[]\label{remark:spine-delta-complex}
$K_{N}(D)$ is a finite regular $\Delta$-complex (every characteristic map is injective) with characteristic maps $\sigma_{c}$, $c\in\mathcal{C}_{N}(D)$; equivalently, a finite union of simplices (chains of admissible edge sets, with vertices the barycentres $b_{S_{i}}$) glued along faces by affine isomorphisms.
This is standard to check.
By Remark~\ref{remark:chains-in-spine} the images of the $\sigma_{c}$ cover $K_{N}(D)$.
If $\sigma_{c}(t)=\sigma_{c'}(t')$, then by Remark~\ref{remark:normal-form}(ii) the normal forms are isomorphic by an isomorphism that carries superlevel sets to superlevel sets and preserves the numbers $\lambda_{S}|S|$; since the cardinalities $|S_{i}|$ are strictly increasing, this gives $c\cong c'$ and $t=t'$, for $t,t'$ in the closed simplex.
Every point of $K_{N}(D)$ has a normal form $(H,x,g)$ with $x\in K(H,g)$ of full support, so it lies in exactly one open simplex.
The face $t_{i}=0$ of $\sigma_{c}$ is $\sigma_{c_{i}}$, where $c_{i}$ deletes $S_{i}$; for $i=k$ use face-gluing and Lemma~\ref{lemma:two-out-of-three}.
Finally $K_{N}(D)$ is compact, as a finite union of continuous images of compact simplices, and Hausdorff (Proposition~\ref{proposition:hausdorff}), so the map from the disjoint union of the simplices onto $K_{N}(D)$ is a closed surjection, hence a quotient map.
\end{remark}
\section{The poset model of $T_N(D)$ and its contractibility for $N=n,\,n+1$}\label{section:poset-model}
Throughout this section we assume in addition that $D$ has at least one edge (so that $D$ has no isolated vertices, as required of the digraphs in $\mathcal{X}_{N}(D)$).

\subsection{Poset model for $\T_{N}(D)$}\label{subsection:poset-model}

Let $\mathcal{X}=\mathcal{X}_{N}(D)$ be the set of pairs $x=(D',[f])$, where $D'$ is a digraph with $V_{D'}\subseteq\{1,\dots,N\}$ and no isolated vertices, and $[f]$ is the homotopy class of a homotopy equivalence $f\colon D\to D'$. Homotopic $f\simeq f'$ give isomorphic markings via $\operatorname{id}_{D'}$, so $J_{x}:=J_{D',f}$ is independent of the representative.

For $x=(D',[f])$ and an admissible set $S\subseteq E_{D'}$ we have the marking $(D',f)|_{S}=(D'[S],r_{S}\circ f)$. Define 
$$(D'',[f''])\le(D',[f])  \text{ if } S:=E_{D''}\subseteq E_{D'} \text{ is admissible in } D'  \text { and  } f''\simeq r_{S}\circ f,$$ that is, $(D'',f'')=(D',f)|_{S}$ as markings.
Equivalently, $D''$ is a subdigraph of $D'$, the inclusion $D''\hookrightarrow D'$ is a homotopy equivalence, and its composite with $f''$ is homotopic to $f$. One checks easily, using Lemma~\ref{lemma:two-out-of-three} for transitivity, that $\le$ is a partial order, that $\mathcal{X}$ is finite, and that $S_{N}$ acts on $\mathcal{X}$ by $\sigma\cdot(D',[f])=(\sigma D',[\sigma\circ f])$, preserving $\le$.

An isomorphism of markings $\phi\colon(D',f)\to(D'',f')$ is a bijection $V_{D'}\to V_{D''}$ between subsets of $\{1,\dots,N\}$, hence extends to some $\sigma\in S_{N}$, and $\phi\circ f\simeq f'$ says exactly that $\sigma\cdot(D',[f])=(D'',[f'])$. Thus two markings are isomorphic if and only if they define elements of $\mathcal{X}$ in the same $S_{N}$-orbit, and $\mathcal{X}/S_{N}$ is in bijection with the set of isomorphism classes of markings.

Let $|\mathcal{X}|$ be the order complex of $\mathcal{X}$, whose $(k-1)$-simplices are the chains $x_{1}<\dots<x_{k}$. For such a chain write $x_{i}=(D_{i},[f_{i}])$ and $S_{i}=E_{D_{i}}\subseteq E_{D_{k}}$.
By the definition of $\le$, each $S_{i}$ is admissible in $D_{k}$, and 
\begin{equation}\label{equation:chain-of-sub-markings}
 [f_{i}]=[r_{S_{i}}\circ f_{k}].
\end{equation}
Hence $c=\bigl((D_{k},f_{k}),(S_{1}\subsetneq\dots\subsetneq S_{k})\bigr)$ is a marked chain (Definition~\ref{definition:marked-chain}). Conversely, every marked chain with vertex set in $\{1,\dots,N\}$ arises from a unique chain of $\mathcal{X}$, namely $x_{i}=(D',f)|_{S_{i}}$, by Lemma~\ref{lemma:two-out-of-three}. This identifies $\mathcal{C}_{N}(D)$ with the set of $S_{N}$-orbits of simplices of $|\mathcal{X}|$.

\begin{proposition}[poset model]\label{proposition:poset-model}
The map $\Psi\colon|\mathcal{X}|\to T_{N}(D)$, given on the simplex $\Delta^{k-1}$ of a chain $x_{1}<\dots<x_{k}$ by
\[
\Psi(t)=J_{x_{k}}\Bigl(\sum_{i=1}^{k}t_{i}b_{S_{i}}\Bigr),
\]
is well defined, continuous and $S_{N}$-invariant, has image $K_{N}(D)$, and induces a homeomorphism $\bar{\Psi}\colon|\mathcal{X}|/S_{N}\to K_{N}(D)$.
On the simplex of a chain $c$ it is the characteristic map $\sigma_{c}$.
\end{proposition}
\begin{proof}
For $t\in\Delta^{k-1}$ the vector $x_{t}=\sum_{i}t_{i}b_{S_{i}}$ lies in $K(D_{k},f_{k})$ by Remark~\ref{remark:chains-in-spine}, and its support is $S_{j}$ for the largest $j$ with $t_{j}>0$. On the face $t_{k}=0$, face-gluing and~\eqref{equation:chain-of-sub-markings} give $J_{x_{k}}(x_{t})=J_{x_{k-1}}(x_{t}|_{S_{k-1}})$, and hence the maps glue to a continuous map $\Psi$ on $|\mathcal{X}|$ with image in $K_{N}(D)$. It is $S_{N}$-invariant, since $\sigma$ is an isomorphism of markings carrying $x_{t}$ to the vector of the chain $\sigma x_{1}<\dots<\sigma x_{k}$.

Every $x\in K(D',f)$ is $\Psi(t)$ for the chain $x_{i}=(D',f)|_{S_{i}}$ of its superlevel sets, with $t_{i}=\lambda_{S_{i}}(x)\,|S_{i}|$. If $\Psi(t)=\Psi(t')$ with $t,t'$ in open simplices, then by Remark~\ref{remark:normal-form}(ii) there is an isomorphism of markings $\phi$ with $\phi\cdot x_{t}=x'_{t'}$; it carries superlevel sets to superlevel sets, so $t=t'$, and by~\eqref{equation:chain-of-sub-markings} any $\sigma\in S_{N}$ extending $\phi$ carries the chain $x_{1}<\dots<x_{k}$ to $x'_{1}<\dots<x'_{k}$. Finally $|\mathcal{X}|/S_{N}$ is compact and $K_{N}(D)$ is Hausdorff (Proposition~\ref{proposition:hausdorff}).
\end{proof}

\begin{corollary}\label{corollary:homology-of-teichmuller-space}
$\T_{N}(D)\simeq|\mathcal{X}_{N}(D)|/S_{N}$, and for every $m\ge0$
\begin{equation}\label{equation:coinvariant-homology-of-teichmuller-space}
H_{m}\bigl(T_{N}(D);\mathbb{Q}\bigr)\cong H_{m}\bigl(|\mathcal{X}_{N}(D)|;\mathbb{Q}\bigr)_{S_{N}},
\end{equation}
the isomorphism being induced by the quotient map
\[
q\colon|\mathcal{X}_{N}(D)|\to|\mathcal{X}_{N}(D)|/S_{N}.
\]
\end{corollary}

\begin{proof}
By Theorem~\ref{theorem:spine-deformation-retraction} and Proposition~\ref{proposition:poset-model}, $\T_{N}(D)$ deformation retracts onto $K_{N}(D)\cong|\mathcal{X}|/S_{N}$. By Remark~\ref{remark:spine-delta-complex}, $|\mathcal{X}|/S_{N}$ is a finite regular $\Delta$-complex with one simplex $[c]$ for each $S_{N}$-orbit of simplices $c$ of $|\mathcal{X}|$, and $i$-th face $[d_{i}c]$, where $d_{i}c$ deletes $x_{i}$; this is well defined because $S_{N}$ preserves the order of $\mathcal{X}$. Now $C_{k-1}(|\mathcal{X}|;\mathbb{Q})$ is the permutation module with basis the chains $x_{1}<\dots<x_{k}$ (no signs, since $S_{N}$ preserves the order), and $\partial=\sum_{i=1}^{k}(-1)^{i-1}d_{i}$ with $S_{N}$-equivariant face maps $d_{i}$. Hence $C_{k-1}(|\mathcal{X}|;\mathbb{Q})_{S_{N}}$ has basis the orbits $[c]$, with $\partial[c]=\sum_{i=1}^k(-1)^{i-1}[d_{i}c]$, so
\[
C_{*}\bigl(|\mathcal{X}|;\mathbb{Q}\bigr)_{S_{N}}=C^{\Delta}_{*}\bigl(|\mathcal{X}|/S_{N};\mathbb{Q}\bigr),
\]
and the quotient map $C_{*}(|\mathcal{X}|;\mathbb{Q})\to C_{*}(|\mathcal{X}|;\mathbb{Q})_{S_{N}}$ is induced by $q$. Simplicial homology of a $\Delta$-complex is singular homology.
Taking coinvariants is exact (Lemma~\ref{lemma:mvss-averaging}(b)), so \[
H_{m}\bigl(|\mathcal{X}|/S_{N};\mathbb{Q}\bigr)\cong H_{m}\bigl(C_{*}(|\mathcal{X}|;\mathbb{Q})_{S_{N}}\bigr)\cong H_{m}\bigl(|\mathcal{X}|;\mathbb{Q}\bigr)_{S_{N}}.
\]
\end{proof}
\begin{example}\label{example:poset-triangle}
Let $D=C_{3}$ and $N=3$. Here $\operatorname{Aut}(C_{3})=\operatorname{Aut}_{0}(C_{3})\cong\mathbb{Z}/3$, and rotations are isomorphisms of markings and permute the coordinates cyclically.  The only admissible set is $E_{D'}$ (removing an edge leaves a contractible path), so $\Delta_{\mathrm{adm}}(D',f)$ is the open $2$-simplex and
\[
T_{3}(C_{3})\cong\Delta(D',f)/(\mathbb{Z}/3)\cong\mathbb{R}^{2},
\]
an open disc (via $z\mapsto z^{3}$) with cone point $b_{E_{D'}}=(\tfrac{1}{3},\tfrac{1}{3},\tfrac{1}{3})$. Hence $K_{3}(C_{3})$ is the cone point, and $R_{s}$ is the straight-line contraction to it.

Here $\mathcal{X}_{3}(C_{3})=\{T_{+},T_{-}\}$ with $T_{+}=(1\to2\to3\to1)$ and $T_{-}=(1\to3\to2\to1)$. Their edge sets are disjoint, so there are no relations and $|\mathcal{X}_{3}|$ consists of two points.
Transpositions swap them and the alternating group $A_{3}$ fixes both, so there is one orbit, with stabiliser $A_{3}\cong\mathbb{Z}/3$.
Hence $|\mathcal{X}_{3}|/S_{3}=\mathrm{pt}=K_{3}(C_{3})$. On homology, $H_{0}(|\mathcal{X}_{3}|;\mathbb{Q})=\mathbb{Q}T_{+}\oplus\mathbb{Q}T_{-}$ with $S_{3}$ swapping the basis vectors, so its coinvariants are $\mathbb{Q}$, and $H_{m}=0$ for $m>0$.
This matches $H_{*}(T_{3}(C_{3});\mathbb{Q})=H_{*}(\mathrm{pt};\mathbb{Q})$, as in Corollary~\ref{corollary:homology-of-teichmuller-space}.\end{example}
\begin{remark}[Comparable maps of posets (Quillen)]\label{rmk:posett}
Let a finite group $S$ act on finite posets $P$ and $Q$ by order automorphisms, and let $\varphi,\psi\colon P\to Q$ be $S$-equivariant order-preserving maps with $\varphi(p)\le\psi(p)$ for all $p\in P$.
Then $|\varphi|$ and $|\psi|$ are homotopic through $S$-equivariant maps, hence induce homotopic maps $|P|/S\to|Q|/S$.
\end{remark}

\subsection{Marked cores and the cover}

For an injective map $\varphi\colon V_{D}\to\{1,\dots,N\}$ let $\varphi D$ be the isomorphic copy of $D$ on the vertex set $\varphi(V_{D})$, with an edge $\varphi(u)\to\varphi(v)$ for every edge $u\to v$ of $D$. Then $T_{\varphi}=(\varphi D,[\varphi])$ lies in $\mathcal{X}_{N}(D)$ and is called a \emph{marked core}. The set of all marked cores is denoted $\operatorname{MC}_{N}(D)$. 

Note that $T_{\varphi}=T_{\psi}$ if and only if $\psi=\varphi\circ\alpha$ for some $\alpha\in\operatorname{Aut}_{0}(D)$.  Since $\operatorname{Aut}_{0}(D)$ acts freely on the injective maps $V_D \to\{1,\dots,N\}$ by composition, and any two injective maps differ by a permutation of $\{1,\dots,N\}$,  the number of marked cores is $N!\big/\bigl((N-n)!\,|\operatorname{Aut}_{0}(D)|\bigr)$. Furthermore, the symmetric group $S_{N}$ acts transitively on $\operatorname{MC}_{N}(D)$ by $\sigma\cdot T_{\varphi}=T_{\sigma\circ\varphi}$.

\begin{lemma}\label{lemma:marked-cores}
 For every $x=(D',[f])\in\mathcal{X}_{N}(D)$ the map $f$ is injective on vertices, and $T_{f}\le x$.
\end{lemma}
\begin{proof}
 Let $h_{0}$ be a homotopy inverse of $f$. Since $D$ is a core, $h_{0}\circ f\simeq\operatorname{id}_{D}$ is an automorphism $\beta\in\operatorname{Aut}_{0}(D)$, so $h=\beta^{-1}\circ h_{0}$ satisfies $h\circ f=\operatorname{id}_{D}$. Hence $f$ is injective and $f\colon D\to fD$ is an isomorphism. The inclusion $i\colon fD\to D'$ satisfies $i\circ f=f$, so $i$ is a homotopy equivalence by Remark~\ref{remark:two-out-of-three}, that is, $T_{f}\le x$.
\end{proof}

For $x\in\mathcal{X}_{N}(D)$ let $\operatorname{Cores}(x)=\{T\in\operatorname{MC}_{N}(D):T\le x\}$. By Lemma~\ref{lemma:marked-cores}, this set is non-empty. Moreover $x\le y$ implies $\operatorname{Cores}(x)\subseteq\operatorname{Cores}(y)$, and $\operatorname{Cores}(\sigma\cdot x)=\sigma\cdot\operatorname{Cores}(x)$.
For a non-empty set $J\subseteq\operatorname{MC}_{N}(D)$ let
\[
  \mathcal{X}_{J}=\{x\in\mathcal{X}_{N}(D):J\subseteq\operatorname{Cores}(x)\},
  \qquad
  U_{J}=|\mathcal{X}_{J}|\subseteq|\mathcal{X}_{N}(D)|,
\]
and write $U_{T}=U_{\{T\}}$. Thus $U_{J}$ is the part of $|\mathcal{X}_{N}(D)|$ lying above all marked cores in $J$.

\begin{lemma}\label{lemma:cover-by-marked-cores}
\begin{enumerate}
\item[(a)] Every $U_{J}$ is a subcomplex of $|\mathcal{X}_{N}(D)|$, and
$$  |\mathcal{X}_{N}(D)|=\bigcup_{T\in\operatorname{MC}_{N}(D)}U_{T}, \;\;\;\;   \bigcap_{T\in J}U_{T}=U_{J},\;\;\;\;  \sigma\cdot U_{J}=U_{\sigma\cdot J}\qquad(\sigma\in S_{N}).$$
\item[(b)] Each $U_{T}$ is contractible.
\end{enumerate}
\end{lemma}

\begin{proof}
(a) Since $\operatorname{Cores}$ is monotone, $\mathcal{X}_{J}$ is closed upwards, and a chain $x_{0}<\dots<x_{q}$ is a simplex of $U_{J}$ if and only if $J\subseteq\operatorname{Cores}(x_{0})$. Because $\operatorname{Cores}(x_{0})\ne\emptyset$, every simplex lies in some $U_{T}$, and a simplex lies in all $U_{T}$ with $T\in J$ if and only if it lies in $U_{J}$. The last identity follows from $\operatorname{Cores}(\sigma\cdot x)=\sigma\cdot\operatorname{Cores}(x)$.

(b) $T$ is the smallest element of $\mathcal{X}_{T}$, so $U_{T}$ is a cone with apex $T$.
\end{proof}

Let $\Sigma_{N}(D)$ be the nerve of the cover $\{U_{T}\}_{T\in\operatorname{MC}_{N}(D)}$ of Lemma~\ref{lemma:cover-by-marked-cores}(a), that is, the simplicial complex whose simplices are the non-empty sets $J$ of marked cores with $U_{J}\ne\emptyset$ (equivalently, $J\subseteq\operatorname{Cores}(x)$ for some $x\in\mathcal{X}_{N}(D)$), and write $\Sigma_{N}(D)_{p}$ for its set of $p$-simplices.
Since $\sigma\cdot U_{J}=U_{\sigma\cdot J}$ by the same lemma, the group $S_{N}$ acts on $\Sigma_{N}(D)$ by simplicial automorphisms, and it acts transitively on the vertices $\operatorname{MC}_{N}(D)$, since any two injective maps $V_{D}\to\{1,\dots,N\}$ differ by a permutation.
\begin{remark}\label{remark:cores-inside-an-element}
Let $x=(D',[f])\in\mathcal{X}_{N}(D)$ and $T=(C,[g])\in\operatorname{Cores}(x)$, with inclusion $\iota\colon C\to D'$.
Since $\iota$ is a homotopy equivalence and $C\cong D$ is a core, $C$ is a core of $D'$ with a retraction $r\colon D'\to C$.
We use the following consequences.
\begin{enumerate}
\item[(a)] $C$ is the subdigraph of $D'$ induced on $V_C$.
\item[(b)] If $T'=(C',[g'])\in\operatorname{Cores}(x)$, then $r|_{C'}\colon C'\to C$ is an isomorphism.
\item[(c)] If $T'=(C',[g'])\in\operatorname{Cores}(x)$ and $V_{C'}=V_{C}$, then $T'=T$.
\item[(d)] $|V_{D'}|\ge n$, and $|V_{D'}|=n$ if and only if $x\in\operatorname{MC}_{N}(D)$.
Indeed $f$ is injective on vertices by Lemma~\ref{lemma:marked-cores}, and if $|V_{D'}|=n$, then $T_{f}\in\operatorname{Cores}(x)$ has the vertex set $V_{D'}$, so $T_{f}=x$ by (a).
\item[(e)] If $T\in\operatorname{MC}_{N}(D)$ and $y\le T$, then $y=T$.
In particular $\operatorname{Cores}(T)=\{T\}$, and two distinct marked cores are incomparable.
\end{enumerate}
\end{remark}

\subsection{Decomposing $U_{J}$ into cones via blow-ups}
In this subsection, our goal is to understand the homotopy type of $U_J$, by breaking it up into pieces that are cones.

Let $W\subseteq\{1,\dots,N\}$. A \emph{labelling} of $W$ is a surjective map $\varphi\colon W\to V_D$. The \emph{blow-up} $D[\varphi]$ is the digraph on $W$ with an edge $u\to v$ for all $u\ne v$ such that $\varphi(u)=\varphi(v)$ or $\varphi(u)\to\varphi(v)$ is an edge of $D$.

 A subset $S\subseteq W$ is a \emph{transversal} of $\varphi$ if $\varphi|_{S}\colon S\to V_D$ is bijective. For a transversal $S$ let $\psi_{S}=(\varphi|_{S})^{-1}$. We write $\operatorname{Tr}(\varphi)$ for the set of marked cores $T_{\psi_{S}}$, where $S$ runs over the transversals of $\varphi$.
 
  For a transversal $S$ of $\varphi$ let $\kappa_{S}\colon D\to D[\varphi]$ be the map that sends $c\in V_D$ to the vertex of $S$ in $\varphi^{-1}(c)$, it is a homotopy equivalence and $[\kappa_{S}]$ does not depend on $S$. Indeed, $\varphi\circ \kappa_{S}=\operatorname{id}_{D}$ and $\kappa_{S}\circ \varphi$ is one-step homotopic to $\operatorname{id}_{D[\varphi]}$. If $S'$ is another transversal, then $\kappa_{S}=\kappa_{S}\circ \varphi\circ \kappa_{S'}\simeq\kappa_{S'}$.
Moreover $\operatorname{Blow}(\varphi):=\bigl(D[\varphi],[\kappa_{S}]\bigr) \in\mathcal{X}_{N}(D)$, because $D[\varphi]$ has no isolated vertex, and $\operatorname{Cores}\bigl(\operatorname{Blow}(\varphi)\bigr)=\operatorname{Tr}(\varphi)$.

\begin{lemma}\label{lemma:order-with-a-common-core}
Let $x=(D',[f])$ and $y=(D'',[f''])$ be elements of $\mathcal{X}_{N}(D)$ which have a marked core in common.
Then $x\le y$ if and only if $E_{D'}\subseteq E_{D''}$.
In particular $x=y$ if and only if $D'=D''$.
\end{lemma}

\begin{proof}
One direction is obvious. For other direction, let $j\colon D'\to D''$ be the inclusion, and let $T=(C,[g])$ be a common marked core, with inclusions $\iota'\colon C\to D'$ and $\iota''=j \circ \iota'\colon C\to D''$. These are homotopy equivalences,  with $\iota'\circ g\simeq f$ and $\iota''\circ g\simeq f''$, so $j$ is a homotopy equivalence by Remark~\ref{remark:two-out-of-three}, and $j\circ f\simeq j\circ\iota'\circ g=\iota''\circ g\simeq f''$.
\end{proof}
\begin{lemma}\label{lemma:every-element-lies-below-a-blow-up}
For every $x\in\mathcal{X}_{N}(D)$ there is a labelling $\varphi$ of $\{1,\dots,N\}$ with $x\le\operatorname{Blow}(\varphi)$.
\end{lemma}

\begin{proof}
Let $x=(D',[f])$, let $T_{\psi}=(C,[\psi])\in\operatorname{Cores}(x)$, which exists by Lemma~\ref{lemma:marked-cores}, and let $r\colon D'\to C$ be a retraction (Remark~\ref{remark:cores-inside-an-element}).
The map $\psi^{-1}\circ r\colon V_{D'}\to V_{D}$ is a digraph map, and it is surjective because $r|_{C}=\operatorname{id}_{C}$.
Extend it arbitrarily to a labelling $\varphi$ of $\{1,\dots,N\}$.
If $u\to v$ is an edge of $D'$, then $\varphi(u)=\varphi(v)$ or $\varphi(u)\to\varphi(v)$ is an edge of $D$, so $E_{D'}\subseteq E_{D[\varphi]}$.
Moreover $\varphi\circ \psi=\psi^{-1}\circ r \circ \psi=\operatorname{id}_{D}$, so $S=\psi(V_{D})$ is a transversal with $\psi=\psi_{S}$, and $T_{\psi}\in\operatorname{Tr}(\varphi)=\operatorname{Cores}\bigl(\operatorname{Blow}(\varphi)\bigr)$.
Thus $x$ and $\operatorname{Blow}(\varphi)$ have the common marked core $T_{\psi}$, and $x\le\operatorname{Blow}(\varphi)$ by Lemma~\ref{lemma:order-with-a-common-core}.
\end{proof}
\begin{corollary}\label{corollary:cone-cover-by-blow-ups}
Let $J$ be a non-empty set of marked cores.
Then $\mathcal{X}_{J}\ne\emptyset$ if and only if $J\subseteq\operatorname{Tr}(\varphi)$ for some labelling $\varphi$ of $\{1,\dots,N\}$.
In this case $\mathcal{X}_{J}$ is the union of the sets $\mathcal{X}_{J}^{\varphi}:=\{x\in\mathcal{X}_{J}:x\le\operatorname{Blow}(\varphi)\}$ over the labellings $\varphi$ with $J\subseteq\operatorname{Tr}(\varphi)$, and each of them has the greatest element $\operatorname{Blow}(\varphi)$ and hence $$U_{J}^{\varphi}=\bigl|\mathcal{X}_{J}^{\varphi}\bigr|$$ is a cone. Moreover every simplex of $U_{J}$ lies in some $U_{J}^{\varphi}$, so $U_{J}$ is the union of these cones as a simplicial complex.
\end{corollary}

\begin{proof}
If $x\in\mathcal{X}_{J}$, then $x\le\operatorname{Blow}(\varphi)$ for some $\varphi$ by Lemma~\ref{lemma:every-element-lies-below-a-blow-up}, and $J\subseteq\operatorname{Cores}(x)\subseteq\operatorname{Cores}\bigl(\operatorname{Blow}(\varphi)\bigr)=\operatorname{Tr}(\varphi)$.
Conversely, if $J\subseteq\operatorname{Tr}(\varphi)=\operatorname{Cores}\bigl(\operatorname{Blow}(\varphi)\bigr)$, then $\operatorname{Blow}(\varphi)\in\mathcal{X}_{J}$, and it is the greatest element of $\{x\in\mathcal{X}_{J}:x\le\operatorname{Blow}(\varphi)\}$. Every chain $x_{0}<\dots<x_{q}$ in $\mathcal{X}_{J}$ lies in some $\mathcal{X}_{J}^{\varphi}$: choose $\varphi$ with $x_{q}\le\operatorname{Blow}(\varphi)$ by Lemma~\ref{lemma:every-element-lies-below-a-blow-up}; then $x_{i}\le\operatorname{Blow}(\varphi)$ for all $i$, and $J\subseteq\operatorname{Cores}(x_{0})\subseteq\operatorname{Cores}\bigl(\operatorname{Blow}(\varphi)\bigr)$.
\end{proof}
By Corollary~\ref{corollary:cone-cover-by-blow-ups}, $J$ is a simplex of $\Sigma_{N}(D)$ if and only if $\mathfrak{L}(J)\ne\emptyset$, and then $\mathcal{X}_{J}=\bigcup_{\varphi\in\mathfrak{L}(J)}\mathcal{X}_{J}^{\varphi}$.

Here $\mathfrak{L}(J)$ is the set of labellings $\varphi$ of $\{1,\dots,N\}$ with $J\subseteq\operatorname{Tr}(\varphi)$, and $\mathcal{X}_{J}^{\varphi}$ is as in Corollary~\ref{corollary:cone-cover-by-blow-ups}.

\begin{lemma}\label{lemma:cones-below-blow-ups}
Let $J$ be a simplex of $\Sigma_{N}(D)$ and $\varphi\in\mathfrak{L}(J)$.
\begin{enumerate}
\item[(a)] An element $x=(D',[f])$ of $\mathcal{X}_{J}$ lies in $\mathcal{X}_{J}^{\varphi}$ if and only if $E_{D'}\subseteq E_{D[\varphi]}$.
\item[(b)] For $\alpha\in\operatorname{Aut}_{0}(D)$ and $\sigma\in S_{N}$ we have $\alpha\circ\varphi\in\mathfrak{L}(J)$ and $\varphi\circ\sigma^{-1}\in\mathfrak{L}(\sigma J)$, with $\mathcal{X}_{J}^{\alpha\circ\varphi}=\mathcal{X}_{J}^{\varphi}$ and $\sigma\cdot\mathcal{X}_{J}^{\varphi}=\mathcal{X}_{\sigma J}^{\varphi\circ\sigma^{-1}}$.
\end{enumerate}
\end{lemma}

\begin{proof}
(a) An element of $\mathcal{X}_{J}$ and $\operatorname{Blow}(\varphi)$ have a marked core of $J$ in common, so this is Lemma~\ref{lemma:order-with-a-common-core}.

(b) The labellings $\alpha\circ\varphi$ and $\varphi$ have the same blow-up and transversals, with $\psi_{S},\kappa_{S}$ replaced by $\psi_{S}\circ\alpha^{-1}$, $\kappa_{S}\circ\alpha^{-1}\simeq\kappa_{S}$, so $\operatorname{Tr}$ and $\operatorname{Blow}$ agree.
Likewise $\sigma$ carries all data of $\varphi$ to those of $\varphi\circ\sigma^{-1}$, so $\sigma\operatorname{Tr}(\varphi)=\operatorname{Tr}(\varphi\circ\sigma^{-1})$ and $\sigma\operatorname{Blow}(\varphi)=\operatorname{Blow}(\varphi\circ\sigma^{-1})$.
\end{proof}
For a finite non-empty set $Q\subseteq\mathfrak{L}(J)$ put \[
  \mathcal{X}_{J}^{Q}=\bigcap_{\varphi\in Q}\mathcal{X}_{J}^{\varphi},
  \qquad U_{J}^{Q}=\bigl|\mathcal{X}_{J}^{Q}\bigr|.
\]
By  Lemma~\ref{lemma:cones-below-blow-ups}(a), $\mathcal{X}_{J}^{Q}$ consists of those $x=(D',[f])\in\mathcal{X}_{J}$ with $E_{D'}\subseteq\bigcap_{\varphi\in Q}E_{D[\varphi]}$.
Let $\bigcap_{\varphi\in Q}D[\varphi]$ be the digraph whose edges are the edges common to all $D[\varphi]$ with $\varphi\in Q$, and whose vertices are the endpoints of these edges, so that it has no isolated vertices.

The cones $U_{J}^{\varphi}=|\mathcal{X}_{J}^{\varphi}|$ cover $U_{J}$ by Corollary~\ref{corollary:cone-cover-by-blow-ups}, and by Lemma~\ref{lemma:cones-below-blow-ups}(b) they depend only on $[\varphi]\in\mathfrak{L}(J)/\operatorname{Aut}_{0}(D)$.
Let $\mathcal{N}(J)$ be the nerve of this cover: its vertex set is $\mathfrak{L}(J)/\operatorname{Aut}_{0}(D)$, and $Q$ is a simplex if and only if $\mathcal{X}_{J}^{Q}\ne\emptyset$.
By Lemma~\ref{lemma:cones-below-blow-ups}(b), $\operatorname{stab}_{S_{N}}(J)$ acts on $\mathcal{N}(J)$ by $\sigma\cdot[\varphi]=[\varphi\circ\sigma^{-1}]$.

\begin{proposition}\label{proposition:cone-criterion}
Let $J$ be a simplex of $\Sigma_{N}(D)$.
\begin{enumerate}
\item[(a)] If $\mathfrak{L}(J)/\operatorname{Aut}_{0}(D)$ has one element, or if $\mathcal{X}_{J}$ has a minimum, then $U_{J}$ is a cone, hence contractible. 
\item[(b)] Let $Q\subseteq\mathfrak{L}(J)$ be finite and non-empty, $G=\bigcap_{\varphi\in Q}D[\varphi]$, and $T=(C,[g])\in J$.
Then $C\subseteq G$, and if the inclusion $\iota\colon C\to G$ is a homotopy equivalence, then $x_{Q}=(G,[\iota\circ g])$ is the greatest element of $\mathcal{X}_{J}^{Q}$.
\item[(c)] If $\mathcal{X}_{J}^{Q}$ has a greatest element for every simplex $Q$ of $\mathcal{N}(J)$, for instance by~(b), then $U_{J}\simeq|\mathcal{N}(J)|$, and $H_{*}(U_{J};\mathbb{Q})\cong H_{*}(\mathcal{N}(J);\mathbb{Q})$ commutes with the action of $\operatorname{stab}_{S_{N}}(J)$.
\end{enumerate}
\end{proposition}

\begin{proof}
(a) In the first case $\mathcal{X}_{J}=\mathcal{X}_{J}^{\varphi}$ by Corollary~\ref{corollary:cone-cover-by-blow-ups}, so $\operatorname{Blow}(\varphi)$ is the greatest element.

(b) Every $T'=(C',[g'])\in J$ lies in $\operatorname{Tr}(\varphi)=\operatorname{Cores}\bigl(\operatorname{Blow}(\varphi)\bigr)$ for all $\varphi\in Q$, so $C'\subseteq D[\varphi]$ for all $\varphi\in Q$, that is, $C'\subseteq G$; let $\iota'\colon C'\to G$ be the inclusion, so that $\iota'=\iota$ for $T'=T$.
Fix $\varphi\in Q$ and let $j\colon G\to D[\varphi]$ be the inclusion.
Since $T,T'\le\operatorname{Blow}(\varphi)$, the maps $j\circ\iota$ and $j\circ\iota'$ are homotopy equivalences and $j\circ\iota\circ g\simeq j\circ\iota'\circ g'$. By Remark~\ref{remark:two-out-of-three}, $j$ and then $\iota'$ are homotopy equivalences, and composing with a homotopy inverse of $j$ gives $\iota\circ g\simeq\iota'\circ g'$.
So $T'\le x_{Q}$ for all $T'\in J$, that is, $x_{Q}\in\mathcal{X}_{J}$, and $x_{Q}\in\mathcal{X}_{J}^{Q}$ by Lemma~\ref{lemma:cones-below-blow-ups}(a).
Every $y\in\mathcal{X}_{J}^{Q}$ has $E(y)\subseteq E_G$, so $y\le x_{Q}$ by Lemma~\ref{lemma:order-with-a-common-core}.

(c) All non-empty intersections $U_{J}^{Q}$ are cones, so $U_{J}\simeq|\mathcal{N}(J)|$ by the nerve theorem.
The group $\operatorname{stab}_{S_{N}}(J)$ permutes the cover by Lemma~\ref{lemma:cones-below-blow-ups}(b), and in the Mayer--Vietoris resolution (Proposition~\ref{proposition:mvss-resolution}) only the row $q=0$ survives, which is the chain complex of $\mathcal{N}(J)$ with its action.
\end{proof}

\begin{lemma}\label{lemma:union-of-cores}
Let $J$ be a simplex of $\Sigma_{N}(D)$, and let $G$ be the digraph whose edge set is $\bigcup_{(C,[g])\in J}E_C$ and which has no isolated vertices.
Suppose that for some $(C,[g])\in J$ the inclusion $\iota\colon C\to G$ is a homotopy equivalence.
Then $(G,[\iota\circ g])$ is the minimum of $\mathcal{X}_{J}$, and $U_{J}$ is contractible.
\end{lemma}

\begin{proof}
Fix $\varphi\in\mathfrak{L}(J)$, and let $j\colon G\to D[\varphi]$ be the inclusion; it exists because every $(C',[g'])\in J$ lies in $\operatorname{Tr}(\varphi)=\operatorname{Cores}\bigl(\operatorname{Blow}(\varphi)\bigr)$, so $C'\subseteq D[\varphi]$.
Let $\iota'\colon C'\to G$ be the inclusion. Exactly as in the proof of Proposition~\ref{proposition:cone-criterion}(b) (with $G\subseteq D[\varphi]$ and the same maps $j$, $\iota$, $\iota'$), the map $\iota'$ is a homotopy equivalence and $\iota\circ g\simeq\iota'\circ g'$. 
So $(G,[\iota\circ g])\in\mathcal{X}_{N}(D)$ has $(C',[g'])\in\operatorname{Cores}(G,[\iota\circ g])$ for all $(C',[g'])\in J$, that is, it lies in $\mathcal{X}_{J}$.
If $y=(D',[f])\in\mathcal{X}_{J}$, then $C'\subseteq D'$ for all $(C',[g'])\in J$, so $E_G\subseteq E_{D'}$, and $(G,[\iota\circ g])\le y$ by Lemma~\ref{lemma:order-with-a-common-core}.
\end{proof}

\subsection{Results on contractibility}
In this subsection, we prove that the spaces $\T_{n}(D)$ and $\T_{n+1}(D)$ are contractible where $n=|V_D|$.

\begin{remark}[the $\Delta$-complex of $\T_{N}(D)$]\label{remark:delta-complex-of-teichmuller-space}
By Corollary~\ref{corollary:homology-of-teichmuller-space}, $\T_{N}(D)$ is homotopy equivalent to the finite regular $\Delta$-complex $|\mathcal{X}_{N}(D)|/S_{N}$, which has one simplex for each $S_{N}$-orbit of chains $x_{1}<\dots<x_{k}$. 
The following holds.
\begin{enumerate}
\item[(a)] The vertices are the orbits $[x]$ of $x\in\mathcal{X}_{N}(D)$, and the marked cores are the minimal elements of $\mathcal{X}_{N}(D)$ and form one vertex $v_{0}$.
\item[(b)] The edges are the orbits $\operatorname{edge}(x,y)$ of pairs $x<y$, running from $[x]$ to $[y]\ne[x]$, and $\operatorname{edge}(x,y)=\operatorname{edge}(x',y')$ if and only if $(x',y')=\sigma\cdot(x,y)$ for some $\sigma\in S_{N}$.
\item[(c)]  No edge ends at $v_{0}$, and the edges from $v_{0}$ to $[y]\ne v_{0}$ are the \emph{cone edges} $\operatorname{edge}(T,y)$, where $T\in\operatorname{Cores}(y)$. There is at least one such edge.
\item[(d)] For a chain $x<y<z$, $\operatorname{edge}(x,y)\cdot\operatorname{edge}(y,z)\simeq\operatorname{edge}(x,z)$ relative to endpoints.
\end{enumerate}
Indeed, the marked cores form one orbit, they are minimal by Remark~\ref{remark:cores-inside-an-element}(e), and every $x$ lies above one by Lemma~\ref{lemma:marked-cores}; hence they are the minimal elements, and no edge ends at $v_{0}$. If $x<y$, then $x$ and $y$ have a common marked core, so the digraph of $x$ is a proper subdigraph of that of $y$ by Lemma~\ref{lemma:order-with-a-common-core}, and $[x]\ne[y]$.
An edge from $v_{0}$ to $[y]$ is the orbit of a pair $(T,y')$ where $T$ a marked core. By translating, we can take $y'=y$, so $T\in\operatorname{Cores}(y)\ne\emptyset$. Finally, (d) holds because $\operatorname{edge}(x,y)$, $\operatorname{edge}(y,z)$ and $\operatorname{edge}(x,z)$ are the faces of a $2$-simplex, in which two paths between the first and the last vertex are homotopic relative to their endpoints.
\end{remark}
\begin{proposition}\label{proposition:simply-connected}
For every $N\ge n$ the space $T_{N}(D)$ is simply connected.
\end{proposition}
\begin{proof}
We first show that any two edges from $v_{0}$ to the same vertex $[y]$ are homotopic relative to their endpoints.
By Remark~\ref{remark:delta-complex-of-teichmuller-space}(c), they are $\operatorname{edge}(T,y)$ and $\operatorname{edge}(T',y)$ with $T,T'\in\operatorname{Cores}(y)$.
By Lemma~\ref{lemma:every-element-lies-below-a-blow-up}, $y\le w:=\operatorname{Blow}(\varphi)$ for some labelling $\varphi$, and $T,T'\in\operatorname{Cores}(w)=\operatorname{Tr}(\varphi)$, so $T=T_{\psi_{S}}$ and $T'=T_{\psi_{S'}}$ for transversals $S,S'$ of $\varphi$.
Let $\sigma \in S_{N}$ be the product of the transpositions $(s\ s')$, where $s\in S$ and $s'\in S'$ lie in the same fibre of $\varphi$ and $s\ne s'$.
Then $\varphi\circ \sigma=\varphi$ and $\sigma\circ\psi_{S}=\psi_{S'}$, so $\sigma\cdot w= \operatorname{Blow}(\varphi\circ \sigma^{-1}) =w$ by Lemma~\ref{lemma:cones-below-blow-ups}(b) and $\sigma\cdot T=T'$, whence $\operatorname{edge}(T,w)=\operatorname{edge}(T',w)$ by Remark~\ref{remark:delta-complex-of-teichmuller-space}(b). If $y=w$ we are done.
Otherwise Remark~\ref{remark:delta-complex-of-teichmuller-space}(d), applied to $T<y<w$ and $T'<y<w$, gives
\[
  \operatorname{edge}(T,y)\cdot\operatorname{edge}(y,w)\simeq\operatorname{edge}(T,w)=\operatorname{edge}(T',w)\simeq\operatorname{edge}(T',y)\cdot\operatorname{edge}(y,w),
\]
and we cancel $\operatorname{edge}(y,w)$. Here the two $2$-simplices of the chains $T<y<w$ and $T'<y<w$ end with the same edge $\operatorname{edge}(y,w)$, which cancels in the fundamental groupoid.

Now choose for every vertex $v\ne v_{0}$ a cone edge $e_{v}$ from $v_{0}$ to $v$, and let $e_{v_{0}}$ be constant. We claim that $e_{a}\cdot e\simeq e_{b}$ relative to endpoints for every edge $e=\operatorname{edge}(x,y)$ from $a=[x]$ to $b=[y]$. If $x$ is a marked core, then $e_{a}$ is constant, and $e$ and $e_{b}$ are two edges from $v_{0}$ to $b$, so they are homotopic relative to their endpoints, as shown above.

Otherwise take $T\in\operatorname{Cores}(x)$, so $T<x<y$. Since any two edges from $v_{0}$ to the same vertex are homotopic relative to their endpoints, $e_{a}\simeq\operatorname{edge}(T,x)$ and $e_{b}\simeq\operatorname{edge}(T,y)$, and $\operatorname{edge}(T,x)\cdot e\simeq\operatorname{edge}(T,y)$ by Remark~\ref{remark:delta-complex-of-teichmuller-space}(d). Hence every edge path from $v_{0}$ to $v$ is homotopic to $e_{v}$, so every edge loop at $v_{0}$ is null-homotopic. The $\Delta$-complex is connected and every loop in it is homotopic to an edge loop, so $T_{N}(D)$ is simply connected.
\end{proof}
\subsubsection*{The case $N=n$}
\begin{theorem}\label{thm:t-n-contractible}
    $\T_{n}(D)$ is contractible.
\end{theorem}
\begin{proof}
By Remark~\ref{remark:cores-inside-an-element}(d) every element of $\mathcal{X}_{n}(D)$ is a marked core and by Remark~\ref{remark:delta-complex-of-teichmuller-space} the $\Delta$-complex $|\mathcal{X}_{n}(D)|/S_{n}$ has the single vertex $v_{0}$ with no edges. Hence $\T_{n}(D)$ is contractible. 
\end{proof}

\subsubsection*{The case $N=n+1$}
 For $T=(C,[g])\in\operatorname{MC}_{n+1}(D)$ let $w_{T}$ be the vertex in $\{1,\dots,n+1\}\setminus V_{C}$, and for a digraph $D'$ and a vertex $w$ let $D'-w$ be the subdigraph induced on $V_{D'}\setminus\{w\}$. Let $x=(D',[f])\in\mathcal{X}_{n+1}(D)$ be not a marked core. Then $V_{D'}=\{1,\dots,n+1\}$ by Remark~\ref{remark:cores-inside-an-element}(d), and $C=D'-w_{T}$ for every $T=(C,[g])\in\operatorname{Cores}(x)$ by Remark~\ref{remark:cores-inside-an-element}(a). By Remark~\ref{remark:cores-inside-an-element}(c) the map $T\mapsto w_{T}$ is injective on $\operatorname{Cores}(x)$.

\begin{remark}[at most two marked cores]\label{remark:at-most-two-cores}
Let $x=(D',[f])\in\mathcal{X}_{n+1}(D)$ be not a marked core, and let $T_{1}=(C_{1},[g_{1}])$ and $T_{2}=(C_{2},[g_{2}])$ be distinct elements of $\operatorname{Cores}(x)$.
Put $w_{i}=w_{T_{i}}$, let $\tau=(w_{1}\ w_{2})\in S_{n+1}$ be the transposition that swaps $w_{1}$ and $w_{2}$ (it need not preserve $D'$), and let $r_{1}\colon D'\to C_{1}$ be a retraction as in Remark~\ref{remark:cores-inside-an-element}(a).
\begin{enumerate}
\item[(a)] $r_{1}$ agrees with $\tau$ on $V_{C_{2}}$; in particular $r_{1}(w_{1})=w_{2}$.
Indeed, $r_{1}|_{C_{2}}$ is an isomorphism $C_{2}\to C_{1}$ by Remark~\ref{remark:cores-inside-an-element}(b), and $r_{1}$ fixes $V_{C_{1}}$.
So $r_{1}$ fixes every vertex other than $w_{1},w_{2}$, and it sends $w_{1}$ to the one vertex left in $V_{C_{1}}$, which is $w_{2}$.
\item[(b)] $\tau|_{V_{C_{2}}}=r_{1}|_{C_{2}}$ is an isomorphism $C_{2}\to C_{1}$, and $T_{2}=\tau\cdot T_{1}$ (see also Corollary~\ref{corollary:canonical-isomorphism-of-cores}).
\item[(c)] $\operatorname{Cores}(x)=\{T_{1},T_{2}\}$, so $x$ has at most two marked cores.
Indeed, a third core $T_{3}$ would satisfy $w_{T_{3}}=r_{1}(w_{1})=w_{2}$ by (a) applied to $T_{1},T_{3}$, contradicting the injectivity of $T\mapsto w_{T}$.
\end{enumerate}
\end{remark}
Let $J=\{T_{1},T_{2}\}$ be a set of two distinct marked cores lying below a common element $x_{0}\in\mathcal{X}_{n+1}(D)$, so that $\operatorname{Cores}(x_{0})=J$ by Remark~\ref{remark:at-most-two-cores}(c), and write $T_{i}=(C_{i},[g_{i}])$, $w_{i}=w_{T_{i}}$ and $\tau=(w_{1}\ w_{2})$.
Let $B$ be the digraph on $\{1,\dots,n+1\}$ whose edges are the edges of $C_{1}$, the edges of $C_{2}$, and the two edges $w_{1}\to w_{2}$ and $w_{2}\to w_{1}$, and let $\iota\colon C_{1}\to B$ be the inclusion.
The \emph{double} of $J$ is
\[
\D(J)=\bigl(B,[\iota\circ g_{1}]\bigr).
\]
Let $r\colon B\to C_{1}$ send $w_{1}$ to $w_{2}$ and fix every other vertex.
It is a retraction of digraphs, since it agrees on $V_{C_{2}}$ with the isomorphism $\tau|_{V_{C_{2}}}\colon C_{2}\to C_{1}$ of Remark~\ref{remark:at-most-two-cores}(b).
Moreover $r$ is a fold in the sense of Lemma~\ref{lemma:folds}, because $w_{1}\to w_{2}$ is an edge of $B$, so $\iota$ is a homotopy equivalence by Lemma~\ref{lemma:folds}, and hence so is $\iota\circ g_{1}$. Therefore $\D(J)\in\mathcal{X}_{n+1}(D)$.
It is easy to see that $\D(J)$ is the maximum of $\mathcal{X}_{J}$.
Indeed, let $x=(D',[f])\in\mathcal{X}_{J}$.
Then $C_{1}$ and $C_{2}$ are induced subdigraphs of $D'$, so $D'$ is a subdigraph of $B$, and the inclusion $j\colon D'\to B$ is a homotopy equivalence by two out of three, since $\iota=j\circ\iota_{1}$ for the inclusion $\iota_{1}\colon C_{1}\to D'$.
Moreover $j\circ f\simeq\iota\circ g_{1}$ because $T_{1}\le x$, so $x\le\D(J)$.
Also $T_{1},T_{2}\le x_{0}\le\D(J)$, so $\operatorname{Cores}(\D(J))=J$ by Remark~\ref{remark:at-most-two-cores}(c).
Since $\operatorname{Cores}(\sigma\cdot x)=\sigma\cdot\operatorname{Cores}(x)$, we have $\sigma\cdot\D(J)=\D(\sigma\cdot J)$ for every $\sigma\in S_{n+1}$.
Finally $\tau\cdot J=J$ by Remark~\ref{remark:at-most-two-cores}(b), so $\tau\cdot\D(J)=\D(J)$.

Define two maps $\operatorname{L}$ and $\rho$ from $\mathcal{X}_{n+1}(D)$ to itself by
\begin{align*}
\operatorname{L}(x)&=\begin{cases}T&\text{if }\operatorname{Cores}(x)=\{T\},\\ x&\text{if }|\operatorname{Cores}(x)|=2,\end{cases}
&
\rho(x)&=\begin{cases}T&\text{if }\operatorname{Cores}(x)=\{T\},\\ \D(\operatorname{Cores}(x))&\text{if }|\operatorname{Cores}(x)|=2.\end{cases}
\end{align*}
Both maps are $S_{n+1}$-equivariant. It is easy to see they are order preserving and $\operatorname{L}(x)\le x$ and $\operatorname{L}(x)\le\rho(x)$ for every $x$. By Remark~\ref{rmk:posett}, the maps $\rho$, $\operatorname{L}$ and $\operatorname{id}$ induce homotopic maps of $|\mathcal{X}_{n+1}(D)|/S_{n+1}$. 

Let $\operatorname{CD}_{n+1}(D)$ be the image of $\rho$, with the induced order.
It consists of the marked cores and the doubles $\D(\operatorname{Cores}(x))$ with $|\operatorname{Cores}(x)|=2$, and it is $S_{n+1}$-invariant.
Since $\operatorname{Cores}(T)=\{T\}$ and $\operatorname{Cores}(\D(J))=J$, the map $\rho$ is the identity on $\operatorname{CD}_{n+1}(D)$, so it is a retraction onto its image, and by Remark~\ref{rmk:posett} and the previous paragraph it is a deformation retraction.
Thus the inclusion $\iota\colon\operatorname{CD}_{n+1}(D)\to\mathcal{X}_{n+1}(D)$ induces a homotopy equivalence
\[
|\operatorname{CD}_{n+1}(D)|/S_{n+1}\longrightarrow|\mathcal{X}_{n+1}(D)|/S_{n+1},
\]
with homotopy inverse induced by $\rho$.
 \begin{theorem}\label{thm:t-n+1-contractible}
    $T_{n+1}(D)$ is contractible.
\end{theorem}
\begin{proof}
It is enough to show that $|\operatorname{CD}_{n+1}(D)|/S_{n+1}$ is contractible. Since $\operatorname{CD}_{n+1}(D)$ has no chain with three elements, the order complex of $\operatorname{CD}_{n+1}(D)$ is a graph. Since every edge joins a marked core to a double, the group $S_{n+1}$ acts on this graph without inversions. The quotient is then the graph whose vertices and edges are the orbits of vertices and edges. The marked cores form a single orbit ($S_{n+1}$ acts transitively on $\operatorname{MC}_{n+1}(D)$), so every edge of the quotient ends at the same vertex.
The other vertices are the orbits of doubles. The double $\D(J)$ has exactly two edges, joining it to $T_{1}$ and to $T_{2}=\tau\cdot T_{1}$ (Remark~\ref{remark:at-most-two-cores}(b)).
Since $\tau$ fixes $\D(J)$, it interchanges these two edges, so they form one orbit, and every vertex of the quotient coming from a double has degree one.
Hence the quotient is a star, which is contractible, and so is $|\mathcal{X}_{n+1}(D)|/S_{n+1}$.

\end{proof}
\section{The Mayer--Vietoris spectral sequence for coinvariant homology}\label{subsection:mayer-vietoris-spectral-sequence-for-coinvariant-homology}

Suppose a space is the union of several pieces. The Mayer--Vietoris spectral sequence computes the homology of the union from the homology of the pieces and of their intersections. Now suppose that a finite group permutes the pieces. Then pieces in the same orbit should be counted only once, and the right object to compute is the \emph{coinvariant homology} of the union. In the classical literature the spectral sequence is treated for a cover of a space without a group action (see for instance \cite[Chapter~5]{MR1269324} and \cite[Chapter~VII, Section~4]{MR0672956}), or for a group acting without a cover (see \cite[Chapter~VII, Section~7]{MR0672956}). We need both at once, so in this section we state the result in the form in which we use it. The results of this section may be known to experts, but we were not able to find a precise reference for them in the form needed here, so we include proofs of some of them. Throughout, all vector spaces are over the field $\mathbb{Q}$ of rational numbers, and $G$ denotes a finite group.

In this section $Y$ is a finite simplicial complex, $(Y_i)_{i\in I}$ is a finite family of subcomplexes with $Y=\bigcup_iY_i$, and $G$ is a finite group acting simplicially on $Y$ and also on the index set $I$ in such a way that $\sigma Y_i=Y_{\sigma i}$. For $\emptyset\ne J\subseteq I$ put $Y_J=\bigcap_{i\in J}Y_i$. The \emph{nerve} of the cover is the simplicial complex
\[
  \mathcal N=\{J\subseteq I:\ J\neq\emptyset,\ Y_J\neq\emptyset\};
\]
it records which pieces meet. For $p\ge0$ let
\[
  \mathcal{N}_{p}\;=\;\bigl\{\,J\subseteq I\;:\;|J|=p+1,\ Y_{J}\neq\emptyset\,\bigr\}
\]
be the set of $p$-simplices of the nerve. The group $G$ acts on $\mathcal N$ (as well as $\mathcal{N}_p$), and $\sigma Y_J=Y_{\sigma J}$.


\subsubsection*{Coinvariants}

Let $M$ be a $\mathbb{Q}[G]$-module, that is, a vector space with a linear action of $G$. The \emph{coinvariants} of $M$ are the quotient vector space
\[
  M_{G}\;=\;M\Big/\operatorname{span}_{\mathbb{Q}}\bigl\{\,g\cdot m-m\;:\;g\in G,\ m\in M\,\bigr\}.
\]
They are the largest quotient of $M$ on which $G$ acts trivially. If $f\colon M\to M'$ is a homomorphism of $\mathbb{Q}[G]$-modules, then $f$ induces a linear map $f_{G}\colon M_{G}\to M'_{G}$. The invariants of $M$ are $M^{G}=\{m\in M: g\cdot m=m\text{ for all }g\in G\}$.

The following lemma is standard:
\begin{lemma}[averaging]\label{lemma:mvss-averaging}
Let $M$ be a $\mathbb{Q}[G]$-module, and let $e\colon M\to M$ be the averaging map
\[
  e\;=\;\frac{1}{|G|}\sum_{g\in G}g.
\]
\begin{enumerate}
\item[(a)] The map $e$ is an idempotent, its image is $M^{G}$, and its kernel is
$\operatorname{span}_{\mathbb{Q}}\{g\cdot m-m: g\in G,\ m\in M\}$.
Consequently $M=M^{G}\oplus\ker(e)$, and the composition
$M^{G}\hookrightarrow M\twoheadrightarrow M_{G}$ is an isomorphism.
\item[(b)] The functor $M\mapsto M_{G}$ is exact.
Consequently, if $C_{\bullet}$ is a chain complex of $\mathbb{Q}[G]$-modules whose
differentials are $G$-equivariant, then
$H_{n}\bigl((C_{\bullet})_{G}\bigr)\cong H_{n}(C_{\bullet})_{G}$ for all $n$.
\end{enumerate}
\end{lemma}
The next lemma computes coinvariants of a module which is a direct sum of subspaces permuted by the group. It is the algebraic reason why, in the spectral sequence below, only one representative of each orbit of pieces occurs.

\begin{lemma}[coinvariants of permuted subspaces]\label{lemma:mvss-permuted-subspaces}
Let $M$ be a $\mathbb{Q}[G]$-module, let $S$ be a finite $G$-set, and let $(L_{s})_{s\in S}$ be subspaces of $M$ with
\[
  M=\bigoplus_{s\in S}L_{s}
  \qquad\text{and}\qquad
  g\cdot L_{s}=L_{g\cdot s}\quad\text{for all }g\in G,\ s\in S.
\]
Let $s_{1},\dots,s_{k}$ be representatives of the $G$-orbits in $S$. The subspace $L_{s_{m}}$ is stable under the stabiliser
$\operatorname{stab}_{G}(s_{m})$, and the inclusions $L_{s_{m}}\subseteq M$ induce an isomorphism
\[
  \bigoplus_{m=1}^{k}\bigl(L_{s_{m}}\bigr)_{\operatorname{stab}_{G}(s_{m})}
  \;\xrightarrow{\ \cong\ }\;M_{G}. 
\]
\end{lemma}

For $q\ge0$ let $C_{q}(Y;\mathbb{Q})$ be the vector space of oriented simplicial $q$-chains: it is generated by the symbols $[v_{0},\dots,v_{q}]$, where $\{v_{0},\dots,v_{q}\}$ runs through the $q$-simplices of $Y$ and every ordering of the vertices is allowed, subject to the relations 
\[
  [v_{\pi(0)},\dots,v_{\pi(q)}]\;=\;\operatorname{sign}(\pi)\,[v_{0},\dots,v_{q}],
\]
for every permutation $\pi$ of $\{0,\dots,q\}$.
The boundary is
\[
  \partial[v_{0},\dots,v_{q}]\;=\;\sum_{k=0}^{q}(-1)^{k}\,
  [v_{0},\dots,\widehat{v_{k}},\dots,v_{q}].
\]
The group $G$ acts on $C_{q}(Y;\mathbb{Q})$ by
\[
  g\cdot[v_{0},\dots,v_{q}]\;=\;[g(v_{0}),\dots,g(v_{q})],
\]
and $\partial$ is $G$-equivariant. 
The homology $H_{q}(Y;\mathbb{Q})$ is a $\mathbb{Q}[G]$-module, and by Lemma~\ref{lemma:mvss-averaging}(b)
\[
  H_{q}\bigl(C_{\bullet}(Y;\mathbb{Q})_{G}\bigr)\;\cong\;H_{q}(Y;\mathbb{Q})_{G}.
\]
This space is the \emph{coinvariant homology} of $Y$. 
 We use the convention $C_{q}(\emptyset;\mathbb{Q})=0$.

\subsubsection*{Orientations}
Let $J=\{j_{0},\dots,j_{p}\}\in\mathcal N$ have $p+1$ elements. Its \emph{orientation line} $O(J)$ is the one-dimensional vector space spanned by symbols $[j_0,\dots,j_p]$, where $(j_{0},\dots,j_{p})$ runs through the orderings of $J$, subject to the relations
\[
  [j_{\pi(0)},\dots,j_{\pi(p)}]\;=\;\operatorname{sign}(\pi)\,[j_{0},\dots,j_{p}]
\]
for every permutation $\pi$ of $\{0,\dots,p\}$. An element $g\in G$ gives a linear isomorphism
\[
  g\colon O(J)\to O(g\cdot J),
  \qquad
  [j_{0},\dots,j_{p}]\mapsto[g\cdot j_{0},\dots,g\cdot j_{p}].
\]
If $g$ lies in the stabiliser $\operatorname{stab}_{G}(J)=\{g\in G:g\cdot J=J\}$, then $g$ acts on the line $O(J)$ by multiplication with
\[
  \operatorname{sign}_{J}(g)\;=\;\text{the sign of the permutation of the set $J$ induced by $g$}.
\]
We use $O(J)$ instead of a fixed ordering of $I$ because $G$ does not preserve any ordering of $I$; the symbols $[j_{0},\dots,j_{p}]$ keep track of the resulting signs automatically.
\subsubsection*{The Mayer--Vietoris double complex}

For integers $p\ge0$ and $q\ge0$ define
\[
  D_{p,q}   \;=\;\bigoplus_{\substack{J\subseteq I\\|J|=p+1}}   O(J)\otimes C_{q}\bigl(Y_{J};\mathbb{Q}\bigr),
\]
where only the sets $J$ with $Y_{J}\neq\emptyset$ contribute. The \emph{vertical differential} $\partial\colon D_{p,q}\to D_{p,q-1}$ is $\mathrm{id}\otimes\partial$ on every summand. The \emph{horizontal differential} $\delta\colon D_{p,q}\to D_{p-1,q}$ ($p\ge1$) is given by
\[
  \delta\bigl([j_{0},\dots,j_{p}]\otimes c\bigr)   \;=\;\sum_{k=0}^{p}(-1)^{k}\,   [j_{0},\dots,\widehat{j_{k}},\dots,j_{p}]\otimes c,
\]
where in the $k$-th term the chain $c\in C_{q}(Y_{J};\mathbb{Q})$ is regarded as an element of $C_{q}(Y_{J\setminus\{j_{k}\}};\mathbb{Q})$ via the inclusion $Y_{J}\subseteq Y_{J\setminus\{j_{k}\}}$. The \emph{augmentation} $\eta\colon D_{0,q}=\bigoplus_{i\in I}C_{q}(Y_{i};\mathbb{Q})\to C_{q}(Y;\mathbb{Q})$ is the sum of the maps induced by the inclusions $Y_{i}\subseteq Y$ i.e., $\eta([i]\otimes c)=c$ for $i\in I$ and $c\in C_{q}(Y_{i};\mathbb{Q})$.
A direct computation shows
\[
  \delta\circ\delta=0,\qquad \partial\circ\partial=0,\qquad
  \delta\circ\partial=\partial\circ\delta,\qquad
  \eta\circ\delta=0,\qquad \eta\circ\partial=\partial\circ\eta,
\]
and all these maps are $G$-equivariant, where $g\in G$ acts on a summand by $g\cdot(\omega\otimes c)=(g\cdot\omega)\otimes(g\cdot c)$, which lies in the summand with index $g\cdot J$.

The next lemma says that every row of the double complex, augmented by $\eta$, is exact. This is the algebraic form of the \emph{Mayer--Vietoris principle}: it is what makes the cover a resolution of $C_{\bullet}(Y;\mathbb{Q})$. For a cover of a CW-complex by subcomplexes indexed by a totally ordered set, and without a group action, this exactness is proved in \cite[Chapter~VII, Section~4]{MR0672956}, The only changes needed here are that we use the lines $O(J)$ instead of ordered simplices, so that $G$ can act, and that we work with simplices of $Y$ instead of cells.
\begin{lemma}[the rows are exact]\label{lemma:mvss-rows-exact}
For every $q\ge0$ the sequence
\[
\cdots \xrightarrow{\ \delta\ } D_{2,q} \xrightarrow{\ \delta\ } D_{1,q} \xrightarrow{\ \delta\ } D_{0,q} \xrightarrow{\ \eta\ } C_{q}(Y;\mathbb{Q}) \longrightarrow 0
\]
is exact.
\end{lemma}
\begin{proof}
Fix an orientation of every $q$-simplex $\tau$ of $Y$. These oriented simplices form a basis of $C_{q}(Y;\mathbb{Q})$ and, for each subset $J$, those of them which lie in $Y_{J}$ form a basis of $C_{q}(Y_{J};\mathbb{Q})$. For a $q$-simplex $\tau$ put $I(\tau)=\{i\in I:\tau\in Y_{i}\}$. This set is non-empty and $\tau\in Y_{J}$ if and only if $J\subseteq I(\tau)$.
Hence the sequence in the lemma is the direct sum, over all $q$-simplices $\tau$, of the sequences
\[
  \cdots\to\bigoplus_{\substack{J\subseteq I(\tau)\\|J|=3}}O(J)
  \to\bigoplus_{\substack{J\subseteq I(\tau)\\|J|=2}}O(J)
  \to\bigoplus_{i\in I(\tau)}\mathbb{Q}\to\mathbb{Q}\to0,
\]
which are the augmented oriented chain complexes of the full simplex with vertex set $I(\tau)$. Choose a vertex $i_{0}\in I(\tau)$. Adding $i_{0}$ as a new first vertex gives a linear map $s$ which raises the degree by one and satisfies $\delta\circ s+s\circ\delta=\mathrm{id}$ on the augmented complex. Such a map is a contracting homotopy 
\cite[Definition 1.4.3]{MR1269324},
 and a complex with a contracting homotopy is exact. Hence every summand is exact, and so is their direct sum.
\end{proof}
Let $\operatorname{Total}_{n}=\bigoplus_{p+q=n}D_{p,q}$, with differential $d\colon\operatorname{Total}_{n}\to\operatorname{Total}_{n-1}$ given on $D_{p,q}$ by
\[
  d\;=\;\delta+(-1)^{p}\,\partial\colon\;D_{p,q}\longrightarrow D_{p-1,q}\oplus D_{p,q-1},
\]
where $\delta=0$ on $D_{0,q}$ and $\partial=0$ on $D_{p,0}$. The sign gives $d\circ d=(-1)^{p-1}\partial\delta+(-1)^{p}\delta\partial=0$. The group $G$ acts on $\operatorname{Total}_{\bullet}$ by chain maps, and $\eta$, extended by zero on $D_{p,q}$ for $p>0$, is a $G$-equivariant chain map $\eta\colon\operatorname{Total}_{\bullet}\to C_{\bullet}(Y;\mathbb{Q})$.

\begin{proposition}[Mayer--Vietoris resolution]\label{proposition:mvss-resolution}
The augmentation
\[
  \eta\colon\operatorname{Total}_{\bullet}\longrightarrow C_{\bullet}(Y;\mathbb{Q})
\]
is a quasi-isomorphism. Consequently, for every $n$ the induced map
\[
  H_{n}\bigl((\operatorname{Total}_{\bullet})_{G}\bigr)\longrightarrow H_{n}(Y;\mathbb{Q})_{G}
\]
is an isomorphism.
\end{proposition}
\begin{proof}
Add the column of index $-1$ to the double complex: put $D_{-1,q}=C_{q}(Y;\mathbb{Q})$, and let the horizontal map $D_{0,q}\to D_{-1,q}$ be the
augmentation $\eta$.
Let $\overline{\operatorname{Total}}_{\bullet}$ be the total complex of the enlarged double
complex, with the same formula for $d$.
All rows of the enlarged double complex are exact by
Lemma~\ref{lemma:mvss-rows-exact}, and it vanishes for $p<-1$ and for $q<0$.
By the acyclic assembly lemma \cite[Lemma~2.7.3]{MR1269324}, the complex
$\overline{\operatorname{Total}}_{\bullet}$ is exact.

The column $p=-1$ is a subcomplex of $\overline{\operatorname{Total}}_{\bullet}$ isomorphic to
$C_{\bullet}(Y;\mathbb{Q})$, with degrees shifted by one and with differential $-\partial$, and
the quotient is $\operatorname{Total}_{\bullet}$.
In the long exact homology sequence of
\[
  0\longrightarrow\bigl(C_{\bullet+1}(Y;\mathbb{Q}),-\partial\bigr) \longrightarrow\overline{\operatorname{Total}}_{\bullet}
  \longrightarrow\operatorname{Total}_{\bullet}\longrightarrow0
\]
the connecting homomorphism sends the class of a cycle $z=(z_{p})_{p\ge0}$ to the class
of $\eta(z_{0})$, so it is the map induced by $\eta$.
Since $\overline{\operatorname{Total}}_{\bullet}$ is exact, this map is an isomorphism.
Finally, the functor of coinvariants is exact by Lemma~\ref{lemma:mvss-averaging}(b), so
\[
  H_{n}\bigl((\operatorname{Total}_{\bullet})_{G}\bigr)\;\cong\;H_{n}(\operatorname{Total}_{\bullet})_{G}
  \;\cong\;H_{n}\bigl(C_{\bullet}(Y;\mathbb{Q})\bigr)_{G}\;=\;H_{n}(Y;\mathbb{Q})_{G}.
\]
\end{proof}

\begin{theorem}[Mayer--Vietoris spectral sequence for coinvariant homology]\label{theorem:mvss-main}
Let $G$, $Y$, $I$ and $(Y_{i})_{i\in I}$ be as above.
There is a spectral sequence of rational vector spaces
$\bigl(E^{r}_{p,q},\,d^{r}\colon E^{r}_{p,q}\to E^{r}_{p-r,\,q+r-1}\bigr)_{r\ge1}$,
with $E^{r}_{p,q}=0$ unless $p\ge0$ and $q\ge0$, such that the following hold.
\begin{enumerate}
\item[(a)] The first page is
\begin{align*}
  E^{1}_{p,q}
  &\;=\;\Bigl(\bigoplus_{|J|=p+1}O(J)\otimes H_{q}(Y_{J};\mathbb{Q})\Bigr)_{G}\\
  &\;\cong\;\bigoplus_{[J]\in \mathcal N_{p}/G}
  \bigl(O(J)\otimes H_{q}(Y_{J};\mathbb{Q})\bigr)_{\operatorname{stab}_{G}(J)},
\end{align*}
where $J$ runs over one representative of each $G$-orbit of $p$-simplices of the nerve. The summand belonging to $J$ is the quotient of $H_{q}(Y_{J};\mathbb{Q})$ by the
subspace spanned by all elements
\[
  g_{*}h-\operatorname{sign}_{J}(g)\,h,
  \qquad g\in\operatorname{stab}_{G}(J),\ h\in H_{q}(Y_{J};\mathbb{Q}).
\]

\item[(b)] The differential $d^{1}$ is induced by $\delta$:
\[
  d^{1}\Bigl(\overline{[j_{0},\dots,j_{p}]\otimes h}\Bigr)
  \;=\;\sum_{k=0}^{p}(-1)^{k}\;
  \overline{[j_{0},\dots,\widehat{j_{k}},\dots,j_{p}]\otimes
  \bigl(Y_{J}\hookrightarrow Y_{J\setminus\{j_{k}\}}\bigr)_{*}h},
\]
where $\overline{x}$ denotes the class of $x$ in the coinvariants.
\item[(c)] The spectral sequence converges to $H_{*}(Y;\mathbb{Q})_{G}$: for every $n$ there is
a filtration
$0=F_{-1}\subseteq F_{0}\subseteq\cdots\subseteq F_{n}=H_{n}(Y;\mathbb{Q})_{G}$
with $F_{p}/F_{p-1}\cong E^{\infty}_{p,\,n-p}$.
\end{enumerate}
Moreover $E^{1}_{p,q}=0$ if $p\ge|I|$ or $q>\dim Y$, so $E^{r}_{p,q}=E^{\infty}_{p,q}$ for all
large $r$.
\end{theorem}

\begin{proof}
Filter $(\operatorname{Total}_{\bullet})_{G}$ by columns: the $p$-th step is the subcomplex
\[
  \bigoplus_{p'\le p}(D_{p',\bullet})_{G}.
\]
It is a subcomplex because $d$ maps column $p$ to the columns $p$ and $p-1$, and the
filtration is finite in each total degree.
Hence the associated spectral sequence converges to the homology of
$(\operatorname{Total}_{\bullet})_{G}$ \cite[Theorem 5.5.1]{MR1269324}, which is $H_{*}(Y;\mathbb{Q})_{G}$ by
Proposition~\ref{proposition:mvss-resolution}.
This proves (c).

On the zeroth page $(D_{p,q})_{G}$ the differential is induced by $(-1)^{p}\partial$.
By Lemma~\ref{lemma:mvss-averaging}(b) and because $O(J)$ is a line,
\[
  E^{1}_{p,q}=H_{q}\bigl((D_{p,\bullet})_{G}\bigr)\cong H_{q}(D_{p,\bullet})_{G}
  =\Bigl(\bigoplus_{|J|=p+1}O(J)\otimes H_{q}(Y_{J};\mathbb{Q})\Bigr)_{G}.
\]
The subspaces $L_{J}=O(J)\otimes H_{q}(Y_{J};\mathbb{Q})$ satisfy $g\cdot L_{J}=L_{g\cdot J}$,
so Lemma~\ref{lemma:mvss-permuted-subspaces} gives the second description in~(a).
An element $g\in\operatorname{stab}_{G}(J)$ acts on $O(J)$ by $\operatorname{sign}_{J}(g)$, which gives
the description of the summand.
Finally $d^{1}$ is induced by $\delta$, which is~(b).
The last sentence of the theorem follows from~(a), since $O(J)$ is defined only for $|J|\le|I|$ and $H_{q}(Y_{J};\mathbb{Q})=0$ for $q>\dim Y$.
\end{proof}

\begin{corollary}[connected pieces]\label{corollary:mvss-special-cases}
In the setting above, the following hold. If $Y_{J}$ is connected for every $J$ in the nerve, then
\[
  E^{2}_{p,0}\;\cong\;H_{p}( \mathcal N;\mathbb{Q})_{G}\qquad\text{for all }p.
\]
\end{corollary}

\begin{proof}
 A non-empty connected complex $Z$ has a canonical isomorphism
$H_{0}(Z;\mathbb{Q})\cong\mathbb{Q}$ sending the class of every vertex to $1$; it is compatible
with inclusions and with the action of $G$.
Hence $E^{1}_{p,0}=\bigl(\bigoplus_{|J|=p+1}O(J)\bigr)_{G}=C_{p}( \mathcal N;\mathbb{Q})_{G}$,
and by Theorem~\ref{theorem:mvss-main}(b) the differential $d^{1}$ is the simplicial boundary.
By Lemma~\ref{lemma:mvss-averaging}(b),
$E^{2}_{p,0}=H_{p}\bigl(C_{\bullet}( \mathcal N;\mathbb{Q})_{G}\bigr)\cong H_{p}( \mathcal N;\mathbb{Q})_{G}$.
\end{proof}

\section{A spectral sequence for the homology of $\T_{N}(D)$}\label{section:spectral-sequence-for-teichmuller-space}
Throughout this section $D$ is a finite connected GLMY-core with at least one edge, and $N\ge n=|V_{D}|$. The setting of section~\ref{subsection:mayer-vietoris-spectral-sequence-for-coinvariant-homology} applies with
\[
  Y=|\mathcal{X}_{N}(D)|,\qquad G=S_{N},\qquad I=\operatorname{MC}_{N}(D),
  \qquad Y_{T}=U_{T}.
\]

\begin{theorem}[spectral sequence for $\T_{N}(D)$]\label{theorem:spectral-sequence-of-teichmuller-space}
 There is a spectral sequence of rational vector spaces $\bigl(E^{r}_{p,q},d^{r}\bigr)_{r\ge1}$, with $E^{r}_{p,q}=0$ unless $p,q\ge0$, which converges to $H_{*}\bigl(T_{N}(D);\mathbb{Q}\bigr)$. That is, for every $m\ge0$ there is a filtration
 \[
  0=F_{-1}\subseteq F_{0}\subseteq\cdots\subseteq F_{m}=H_{m}\bigl(T_{N}(D);\mathbb{Q}\bigr)
  \quad\text{with}\quad F_{p}/F_{p-1}\cong E^{\infty}_{p,m-p}.
 \]
 Moreover:
 \begin{enumerate}
  \item[(a)] The first page is
  \[
   E^{1}_{p,q}\;\cong\bigoplus_{[J]\in\Sigma_{N}(D)_{p}/S_{N}}\bigl(O(J)\otimes H_{q}(U_{J};\mathbb{Q})\bigr)_{\operatorname{stab}_{S_{N}}(J)}.
  \]
  The summand of $J$ is the quotient of $H_{q}(U_{J};\mathbb{Q})$ by the span of all $\sigma_{*}h-\operatorname{sign}_{J}(\sigma)\,h$, where $\sigma\in\operatorname{stab}_{S_{N}}(J)$ and $h\in H_{q}(U_{J};\mathbb{Q})$. The differential $d^{1}$ is given by Theorem~\ref{theorem:mvss-main}(b).
  \item[(b)] $E^{1}_{0,0}\cong\mathbb{Q}$ and $E^{1}_{0,q}=0$ for $q\ge1$.
 \end{enumerate}
\end{theorem}
\begin{proof}
The spectral sequence, its first page and $d^{1}$ are given by Theorem~\ref{theorem:mvss-main}, and it converges to
\[
  H_{*}\bigl(|\mathcal{X}_{N}(D)|;\mathbb{Q}\bigr)_{S_{N}}
  \cong H_{*}\bigl(T_{N}(D);\mathbb{Q}\bigr)
\]
by~\eqref{equation:coinvariant-homology-of-teichmuller-space}.
For~(b), the group $S_{N}$ acts transitively on the marked cores, so there is a single orbit of $0$-simplices, with representative $T$ say.
The set $\{T\}$ has one element, so $\operatorname{sign}_{\{T\}}$ is trivial, and $U_{T}$ is
contractible (Lemma~\ref{lemma:cover-by-marked-cores}(b)).
Hence $H_{q}(U_{T};\mathbb{Q})=0$ for $q\ge1$, while for $q=0$ the group $\operatorname{stab}_{S_{N}}(T)$ acts
trivially on $H_{0}(U_{T};\mathbb{Q})=\mathbb{Q}$, so the coinvariants are $\mathbb{Q}$.
\end{proof}

\begin{corollary}[two rows]\label{corollary:two-rows-for-teichmuller-space}
Suppose that for every simplex $J$ of $\Sigma_{N}(D)$ with $|J|\ge2$ the space $U_{J}$ is connected and $H_{q}(U_{J};\mathbb{Q})=0$ for $q\ge2$.
Then $E^{2}_{p,0}\cong H_{p}(\Sigma_{N}(D);\mathbb{Q})_{S_{N}}$, the entries $E^{2}_{p,q}$ with $q\ge2$ vanish, and there is a long exact sequence
\begin{multline*}
  \cdots\to E^{2}_{m+1,0}\xrightarrow{\ d^{2}\ }E^{2}_{m-1,1}
  \to H_{m}\bigl(T_{N}(D);\mathbb{Q}\bigr)\to E^{2}_{m,0}\\
  \xrightarrow{\ d^{2}\ }E^{2}_{m-2,1}
  \to H_{m-1}\bigl(T_{N}(D);\mathbb{Q}\bigr)\to\cdots.
\end{multline*}
\end{corollary}

\begin{proof}
The space $U_{T}$ is contractible for every marked core $T$, so all pieces are connected, and Corollary~\ref{corollary:mvss-special-cases} gives $E^{2}_{p,0}\cong H_{p}(\Sigma_{N}(D);\mathbb{Q})_{S_{N}}$. The rows $q\ge2$ of the first page vanish. Indeed, for $p=0$ because $U_{T}$ is contractible, and for $p\ge1$ by hypothesis. A differential $d^{r}$ with $r\ge3$ goes from a row $q\le1$ to the row $q+r-1\ge2$, or comes from such a row, so it is zero; hence $E^{3}=E^{\infty}$.
In total degree $m$ only the entries $E^{\infty}_{m-1,1}$ and $E^{\infty}_{m,0}$ remain, with
\begin{align*}
  E^{\infty}_{m-1,1}&=\operatorname{coker}\bigl(d^{2}\colon E^{2}_{m+1,0}\to E^{2}_{m-1,1}\bigr),\\
  E^{\infty}_{m,0}&=\ker\bigl(d^{2}\colon E^{2}_{m,0}\to E^{2}_{m-2,1}\bigr).
\end{align*}
The filtration gives short exact sequences $0\to E^{\infty}_{m-1,1}\to H_{m}(T_{N}(D);\mathbb{Q})\to E^{\infty}_{m,0}\to0$, and splicing them gives the long exact sequence.
\end{proof}
\subsection{The homology of $\mathcal{T}_{6}(C_{3})$}\label{subsection:homology-of-t6-c3}

In this subsection $D=C_{3}$ and $N=6$, where $V_{C_{3}}=\mathbb{Z}/3$ and the edges are $i\to i+1$.
Two different nerves occur here: the nerve $\Sigma_{6}(C_{3})$, with the marked triangles as vertices, carries the orientation sign $\operatorname{sign}_{J}$, and for a fixed simplex $J$ the nerve $\mathcal{N}(J)$, with the classes of labellings compatible with $J$ as vertices, carries an action on its homology.

\begin{theorem}\label{theorem:homology-of-t6-c3}
 $H_{m}\bigl(\mathcal{T}_{6}(C_{3});\mathbb{Q}\bigr)\cong H_{m}\bigl(S^{2};\mathbb{Q}\bigr)$ for all $m$, that is, $\mathbb{Q}$ for $m=0,2$ and $0$ otherwise. In particular $\mathcal{T}_{6}(C_{3})$ is neither acyclic nor contractible and has rational homotopy type of $2$-sphere.
\end{theorem}

Every automorphism of $C_{3}$ is a rotation, hence one-step homotopic to $\operatorname{id}$, so $\operatorname{Aut}_{0}(C_{3})=\operatorname{Aut}(C_{3})\cong\mathbb{Z}/3$ acts on labellings by adding constants.
By Lemma~\ref{lemma:marked-cores} the marked cores are the $40$ directed triangles $T=(x_{0},x_{1},x_{2})=(x_{1},x_{2},x_{0})$ with edges $x_{0}\to x_{1}\to x_{2}\to x_{0}$ on three of the vertices $1,\dots,6$.
If $f,f'\colon C_{3}\to G$ are homotopy equivalences and $h$ is a homotopy inverse of $f$, then $h\circ f'$ is an automorphism of $C_{3}$, so $f'\simeq f\circ h\circ f'\simeq f$. Hence an element of $\mathcal{X}_{6}(C_{3})$ is determined by its digraph, and $T\le G$ if and only if $T\subseteq G$ and the inclusion $T\to G$ is a homotopy equivalence.

A labelling is a surjection $\varphi\colon\{1,\dots,6\}\to\mathbb{Z}/3$, and $C_{3}[\varphi]$ has an edge $u\to v$ for $u\ne v$ with $\varphi(v)-\varphi(u)\in\{0,1\}$. A directed triangle $(x_{0},x_{1},x_{2})$ lies in $\operatorname{Tr}(\varphi)$ if and only if $\varphi(x_{i+1})=\varphi(x_{i})+1$ for all $i$, so $\varphi\in\mathfrak{L}(J)$ means that this holds for all triangles of $J$.
For a set $J$ of directed triangles, $J$ is a simplex of $\Sigma_{6}(C_{3})$ if and only if $\mathfrak{L}(J)\ne\emptyset$, by Corollary~\ref{corollary:cone-cover-by-blow-ups}.

\begin{lemma}\label{lemma:labellings-compatible-with-a-simplex}
Let $J$ be a simplex of $\Sigma_{6}(C_{3})$, let $K$ be the set of vertices of the triangles of $J$, and let $F=\{1,\dots,6\}\setminus K$.
Let $\Theta(J)$ be the graph on $\{1,\dots,6\}$ in which two vertices are adjacent if they lie on a common triangle of $J$.
The connected components of $\Theta(J)$ meeting $K$ are the \emph{blocks} of $J$, the other components are the singletons $\{v\}$ with $v\in F$, and $c(J)$ is the number of connected components of $\Theta(J)$, that is, the number of blocks plus $|F|$.
\begin{enumerate}
\item[(a)] Every block contains the three vertices of a triangle of $J$, and a block with exactly three vertices carries exactly one triangle of $J$.
Hence $J$ has one block if $|K|\le5$, and if $|K|=6$ then $J$ has one block unless $J$ is a \emph{disjoint pair}, that is, $J$ consists of two triangles with disjoint vertex sets.
\item[(b)] For $\varphi,\varphi'\in\mathfrak{L}(J)$ the difference $\varphi'-\varphi$ is constant on each connected component of $\Theta(J)$, and adding to $\varphi$ any function constant on the components gives again an element of $\mathfrak{L}(J)$.
Hence $\bigl|\mathfrak{L}(J)/\operatorname{Aut}_{0}(C_{3})\bigr|=3^{c(J)-1}$, which is $3^{|F|}$ if $J$ has one block.
In particular, for a block $K_{0}$ the restriction $\varphi|_{K_{0}}$ is a labelling of $K_{0}$ which, up to adding a constant, does not depend on $\varphi\in\mathfrak{L}(J)$; we denote it by $\operatorname{Label}_{K_{0}}(J)$, and the triangles of $J$ in $K_{0}$ are transversal to it.
\item[(c)] Let $K_{1},\dots,K_{r}\subseteq\{1,\dots,6\}$ be disjoint, let $\ell_{i}$ be a labelling of $K_{i}$, and let $J$ be a set of triangles.
Then $J$ is a simplex whose blocks are $K_{1},\dots,K_{r}$, with $\operatorname{Label}_{K_{i}}(J)=\ell_{i}$ up to constants, if and only if $J=J_{1}\sqcup\dots\sqcup J_{r}$, where $J_{i}$ is a set of triangles transversal to $\ell_{i}$ with vertex set $K_{i}$ and a single block.
\item[(d)] Any two triangles $T=(x_{0},x_{1},x_{2})$ and $T'=(y_{0},y_{1},y_{2})$ with disjoint vertex sets form a simplex $J=\{T,T'\}$ with $c(J)=2$, and $\mathfrak{L}(J)/\operatorname{Aut}_{0}(C_{3})$ consists of the classes of the three labellings $\varphi_{s}\colon\{1,\dots,6\}\to\mathbb{Z}/3$, $s\in\mathbb{Z}/3$, with $\varphi_{s}(x_{i})=i$ and $\varphi_{s}(y_{j})=j+s$.
There are exactly $40$ disjoint pairs, and $S_{6}$ acts transitively on them.
\end{enumerate}
\end{lemma}
 \begin{proof}
Indices of triangles are taken modulo $3$, and $\varphi\in\mathfrak{L}(J)$ means $\varphi(x_{i+1})-\varphi(x_{i})=1$ for every triangle $(x_{0},x_{1},x_{2})$ of $J$.

(a) The three vertices of a triangle of $J$ are pairwise adjacent in $\Theta(J)$, so every triangle of $J$ lies in a block, every block lies in $K$, and every block contains the vertices of a triangle of $J$.
For $(x_{0},x_{1},x_{2})\in J$ and $\varphi\in\mathfrak{L}(J)$ the reversed triangle $(x_{0},x_{2},x_{1})$ is not transversal to $\varphi$, since $\varphi(x_{2})-\varphi(x_{0})=2\ne1$. So a block with three vertices carries exactly one triangle of $J$. Two blocks need at least six vertices, so $|K|\le5$ gives one block, and If $|K|=6$ and $J$ has two blocks, then each has exactly three vertices and carries exactly one triangle of $J$, so $J$ is a disjoint pair.

(b) Let $\varphi,\varphi'\in\mathfrak{L}(J)$ and let $(x_{0},x_{1},x_{2})$ be a triangle of $J$. Then $\varphi(x_{i+1})-\varphi(x_{i})=1=\varphi'(x_{i+1})-\varphi'(x_{i})$, so $\varphi'-\varphi$ takes the same value at $x_{0},x_{1},x_{2}$. Hence $\varphi'-\varphi$ is constant on each connected component of $\Theta(J)$. Conversely, let $\varphi\in\mathfrak{L}(J)$ and let $g\colon\{1,\dots,6\}\to\mathbb{Z}/3$ be constant on each connected component of $\Theta(J)$. Then $\varphi+g$ satisfies $(\varphi+g)(x_{i+1})-(\varphi+g)(x_{i})=1$ on every triangle of $J$, because $g$ is constant on its vertices. it is surjective because $\varphi$ takes all three values on a triangle of $J$, on which $g$ is constant. So $\varphi+g\in\mathfrak{L}(J)$. 
Therefore, for a fixed $\varphi\in\mathfrak{L}(J)$, the map $g\mapsto\varphi+g$ is a bijection from the $3^{c(J)}$ functions constant on the components of $\Theta(J)$ onto $\mathfrak{L}(J)$. The group $\operatorname{Aut}_{0}(C_{3})\cong\mathbb{Z}/3$ acts on $\mathfrak{L}(J)$ by adding constant functions, and this action is free. Hence $\bigl|\mathfrak{L}(J)/\operatorname{Aut}_{0}(C_{3})\bigr|=3^{c(J)}/3=3^{c(J)-1}$, which is $3^{|F|}$ if $J$ has one block, since then $c(J)=1+|F|$. For a block $K_{0}$, $\varphi|_{K_{0}}$ is unique up to a constant by the first step, surjective since $K_{0}$ contains a triangle of $J$, and the triangles of $J$ in $K_{0}$ are transversal to it.

(c) Since the $K_{i}$ are disjoint, $\Theta(J)$ has no edges between different $K_{i}$.
If $J$ is as claimed, then $J_{i}$ is the set of triangles of $J$ in $K_{i}$, it has vertex set $K_{i}$ and the single block $K_{i}$, and it is transversal to $\operatorname{Label}_{K_{i}}(J)=\ell_{i}$ by (b).
Conversely, if $J=J_{1}\sqcup\dots\sqcup J_{r}$ is as in the statement, then the blocks of $J$ are the $K_{i}$, and any $\varphi$ restricting to $\ell_{i}$ on each $K_{i}$ lies in $\mathfrak{L}(J)$, so $J$ is a simplex with $\operatorname{Label}_{K_{i}}(J)=\ell_{i}$ up to constants by (b).

(d) A map $\varphi$ makes $T$ and $T'$ transversal if and only if $\varphi(x_{i})=\varphi(x_{0})+i$ and $\varphi(y_{j})=\varphi(y_{0})+j$, so $J$ is a simplex, $c(J)=2$, and modulo constants these maps are the $\varphi_{s}$.
A disjoint pair is a splitting of $\{1,\dots,6\}$ into two triples ($10$ choices) with an orientation of each ($4$ choices), and a permutation sending $(x_{0},x_{1},x_{2},y_{0},y_{1},y_{2})$ to the vertices of another pair, in order, maps one pair to the other.
\end{proof}

\begin{proposition}\label{proposition:pieces-of-non-pairs}
If $J$ is a simplex of $\Sigma_{6}(C_{3})$ which is not a disjoint pair, then $U_{J}$ is contractible.
\end{proposition}

\begin{proof}
Let $K$, $F$ be as in Lemma~\ref{lemma:labellings-compatible-with-a-simplex}.
By part~(a) of the lemma, $J$ has one block.

If $|K|=3$, then $J=\{T\}$ by part~(a) of the lemma, and $\mathcal{X}_{J}$ has the minimum $T$ by Lemma~\ref{lemma:union-of-cores}, applied with $G=T$.

If $|K|=6$, then $F=\emptyset$, so $\mathfrak{L}(J)/\operatorname{Aut}_{0}(C_{3})$ has one element by part~(b) of the lemma, and Proposition~\ref{proposition:cone-criterion}(a) applies.

If $|K|=4$, let $\varphi\in\mathfrak{L}(J)$.
Adding a constant to $\varphi$, we may assume that $\varphi^{-1}(0)\cap K=\{a\}$, $\varphi^{-1}(1)\cap K=\{b\}$, $\varphi^{-1}(2)\cap K=\{c,d\}$.
The only triangles in $K$ transversal to $\varphi$ are $(a,b,c)$ and $(a,b,d)$, and $K$ has four vertices, so $J=\{T,T'\}$ with $T=(a,b,c)$, $T'=(a,b,d)$.
Let $G=T\cup T'$, with the edges $a\to b$, $b\to c$, $c\to a$, $b\to d$, $d\to a$, let $\iota\colon T\to G$ be the inclusion, let $g\colon G\to T$ be the identity on $T$ with $g(d)=c$, and let $f_{1}\colon G\to G$ be $a\mapsto b$, $b\mapsto c$, $c\mapsto a$, $d\mapsto a$.
These are digraph maps with $v\to f_{1}(v)$ and $g(v)\to f_{1}(v)$ for all $v$, so $\operatorname{id}_{G}\simeq f_{1}\simeq\iota \circ g$ and $g \circ \iota=\operatorname{id}_{T}$.
Hence $T\to G$ is a homotopy equivalence, and $U_{J}$ is contractible by Lemma~\ref{lemma:union-of-cores}.

If $|K|=5$, let $w$ be the vertex outside $K$, let $\varphi\in\mathfrak{L}(J)$, let $K_{i}=\varphi^{-1}(i)\cap K$, and let $B=C_{3}[\varphi|_{K}]$ be the blow-up of the labelling $\varphi|_{K}$ of $K$.
Then $B$ contains every triangle of $J$, and $T\to B$ is a homotopy equivalence for $T\in J$, since $T\in\operatorname{Tr}(\varphi|_{K})=\operatorname{Cores}\bigl(\operatorname{Blow}(\varphi|_{K})\bigr)$.
By part~(b) of the lemma, $\mathfrak{L}(J)/\operatorname{Aut}_{0}(C_{3})=\{\varphi_{0},\varphi_{1},\varphi_{2}\}$, where $\varphi_{i}$ extends $\varphi|_{K}$ by $\varphi_{i}(w)=i$.
The digraph $C_{3}[\varphi_{i}]$ is $B$ together with the edges $w\to x$ for $x\in K_{i}\cup K_{i+1}$ and $x\to w$ for $x\in K_{i-1}\cup K_{i}$.
Let $T\in J$ and let $Q\subseteq\{\varphi_{0},\varphi_{1},\varphi_{2}\}$ be non-empty.
We show that the inclusion of $T$ into $\bigcap_{\varphi\in Q}C_{3}[\varphi]$ is a homotopy equivalence.
\begin{itemize}
\item $|Q|=1$, say $Q=\{\varphi_{i}\}$.
Then $\bigcap_{\varphi\in Q}C_{3}[\varphi]=C_{3}[\varphi_{i}]$, and $T\to C_{3}[\varphi_{i}]$ is a homotopy equivalence since $T\in\operatorname{Tr}(\varphi_{i})=\operatorname{Cores}\bigl(\operatorname{Blow}(\varphi_{i})\bigr)$.
\item $|Q|=2$, say $Q=\{\varphi_{i},\varphi_{i+1}\}$ after renumbering.
The edges at $w$ common to $C_{3}[\varphi_{i}]$ and $C_{3}[\varphi_{i+1}]$ are $x\to w$ for $x\in K_{i}$ and $w\to y$ for $y\in K_{i+1}$, so $H=C_{3}[\varphi_{i}]\cap C_{3}[\varphi_{i+1}]$ is $B$ together with these edges.
Fix $z\in K_{i}$ and let $r\colon H\to B$ be the identity on $K$ with $r(w)=z$.
The edges $x\to w$ go to $x\to z$ (or are collapsed) and the edges $w\to y$ go to $z\to y$, so $r$ is a digraph map, and it is a fold because $z\to w$ is an edge of $H$.
By Lemma~\ref{lemma:folds}, $B\to H$ is a homotopy equivalence, hence so is the composite $T\to B\to H$.
\item $|Q|=3$.
The sets $K_{i-1}\cup K_{i}$ for $i\in\mathbb{Z}/3$ have empty intersection, and so do the sets $K_{i}\cup K_{i+1}$, so no edge at $w$ is common to all three digraphs.
Hence $\bigcap_{i}C_{3}[\varphi_{i}]=B$, and $T\to B$ is a homotopy equivalence.
\end{itemize}
So $\mathcal{X}_{J}^{Q}$ has a greatest element for every non-empty $Q$ by Proposition~\ref{proposition:cone-criterion}(b).
Hence $\mathcal{N}(J)$ is a $2$-simplex, and $U_{J}$ is contractible by Proposition~\ref{proposition:cone-criterion}(c).
\end{proof}

\begin{proposition}\label{proposition:piece-of-a-disjoint-pair}
Let $J=\{T,T'\}$ be a disjoint pair, with $\varphi_{s}\colon\{1,\dots,6\}\to\mathbb{Z}/3$ as in Lemma~\ref{lemma:labellings-compatible-with-a-simplex}(d).
\begin{enumerate}
\item[(a)] The cones $U_{J}^{\varphi_{0}},U_{J}^{\varphi_{1}},U_{J}^{\varphi_{2}}$ cover $U_{J}$, any two of them intersect in a contractible set, and $\mathcal{X}_{J}^{\{\varphi_{0},\varphi_{1},\varphi_{2}\}}=\emptyset$.
\item[(b)] $\mathcal{N}(J)$ is the boundary of a triangle and $U_{J}\simeq S^{1}$.
\item[(c)] $\sigma_{*}h=\operatorname{sign}_{J}(\sigma)\,h$ for all $\sigma\in\operatorname{stab}_{S_{6}}(J)$ and $h\in H_{1}(U_{J};\mathbb{Q})$.
\end{enumerate}
\end{proposition}

\begin{proof}
Write $T=(x_{0},x_{1},x_{2})$ and $T'=(y_{0},y_{1},y_{2})$.
The edges of $C_{3}[\varphi_{s}]$ inside $V_{T}$ and inside $V_{T'}$ are those of $T$ and $T'$, and the other edges are $x_{i}\to y_{j}$ for $j\in\{i-s,i-s+1\}$ and $y_{j}\to x_{i}$ for $i\in\{j+s,j+s+1\}$.

(a) The cones cover $U_{J}$ by Corollary~\ref{corollary:cone-cover-by-blow-ups} and Lemma~\ref{lemma:labellings-compatible-with-a-simplex}(d).
Any two distinct elements of $\mathbb{Z}/3$ are $s$, $s+1$ for some $s$, and $H=C_{3}[\varphi_{s}]\cap C_{3}[\varphi_{s+1}]$ consists of $T$, $T'$, and the edges $x_{i}\to y_{i-s}$ and $y_{j}\to x_{j+s+1}$.
Let $r\colon H\to T$ be the identity on $T$ with $r(y_{j})=x_{j+s}$.
The edges $x_{i}\to y_{i-s}$ are collapsed, and $y_{j}\to x_{j+s+1}$ and $y_{j}\to y_{j+1}$ go to the edge $x_{j+s}\to x_{j+s+1}$, so $r$ is a digraph map, and a fold because $x_{j+s}\to y_{j}$ is an edge of $H$.
By Lemma~\ref{lemma:folds}, $T\to H$ is a homotopy equivalence, so $\mathcal{X}_{J}^{\{\varphi_{s},\varphi_{s+1}\}}$ has a greatest element by Proposition~\ref{proposition:cone-criterion}(b), and $U_{J}^{\varphi_{s}}\cap U_{J}^{\varphi_{s+1}}=U_{J}^{\{\varphi_{s},\varphi_{s+1}\}}$ is a cone.
Finally $\bigcap_{s}\{i-s,i-s+1\}=\emptyset=\bigcap_{s}\{j+s,j+s+1\}$, so every element of $\mathcal{X}_{J}^{\{\varphi_{0},\varphi_{1},\varphi_{2}\}}$ has its edges in $T\sqcup T'$ and contains $T\cup T'$, so it is $T\sqcup T'$, which is disconnected and hence not homotopy equivalent to $C_{3}$.

(b) By (a), $\mathcal{N}(J)$ has the three vertices $\varphi_{0},\varphi_{1},\varphi_{2}$, all three edges, and no $2$-simplex, and for every simplex $Q$ of it the corresponding intersection poset $\mathcal{X}_{J}^{Q}$ has a greatest element.
So $U_{J}\simeq|\mathcal{N}(J)|\simeq S^{1}$ by Proposition~\ref{proposition:cone-criterion}(c).


(c) Let $\rho,\rho',\tau\in S_{6}$ be given by $\rho(x_{i})=x_{i+1}$, $\rho'(y_{j})=y_{j+1}$, $\tau(x_{i})=y_{i}$, $\tau(y_{i})=x_{i}$, each fixing the remaining vertices.
They generate $\operatorname{stab}_{S_{6}}(J)$: a $\sigma$ with $\sigma T=T$ and $\sigma T'=T'$ restricts to a rotation of each of the two directed triangles, so it lies in $\langle\rho,\rho'\rangle$, and if $\sigma$ exchanges $T$ and $T'$, then $\sigma\circ \tau$ fixes both.
By Lemma~\ref{lemma:cones-below-blow-ups}(b), $\operatorname{stab}_{S_{6}}(J)$ acts on $\mathcal{N}(J)$ by $\sigma\cdot[\varphi]=[\varphi\circ\sigma^{-1}]$.
Computing on $\varphi_{s}$ and adding constants gives $\rho\cdot[\varphi_{s}]=[\varphi_{s+1}]$, $\rho'\cdot[\varphi_{s}]=[\varphi_{s-1}]$, $\tau\cdot[\varphi_{s}]=[\varphi_{-s}]$.
So $\rho,\rho'$ act on the three vertices of the circle $\mathcal{N}(J)$ by $3$-cycles and $\tau$ by a transposition.
A permutation of the vertices acts on $H_{1}(\mathcal{N}(J);\mathbb{Q})\cong\mathbb{Q}$, which is spanned by the boundary of the oriented $2$-simplex, by its sign.
By Proposition~\ref{proposition:cone-criterion}(c), $\rho,\rho'$ act trivially and $\tau$ by $-1$ on $H_{1}(U_{J};\mathbb{Q})$.
These are the values of $\operatorname{sign}_{J}$, since $\rho,\rho'$ fix $T$ and $T'$ and $\tau$ exchanges them, and both are homomorphisms to $\{\pm1\}$.
\end{proof}

The \emph{block system} of a simplex $J$ is the set of pairs $\bigl(K_{0},\operatorname{Label}_{K_{0}}(J)\bigr)$, where $K_{0}$ runs through the blocks of $J$ and the labelling is taken up to adding a constant.
The group $S_{6}$ acts on block systems by $\sigma(K_{0},\ell)=(\sigma K_{0},\ell\circ\sigma^{-1})$, and the block system of $\sigma J$ is $\sigma$ applied to that of $J$.
Since there are at most two disjoint sets of size at least $3$ in $\{1,\dots,6\}$, a block system is of exactly one of the following kinds:
(A) one block $(K,\ell)$ with $|K|\in\{3,4,5,6\}$, and $c(J)=7-|K|$;
(B) two blocks with $|K_{1}|=|K_{2}|=3$, that is, $J$ is a disjoint pair, and $c(J)=2$.

Let $\ell$ be a labelling of $K$ with $|K|\ge4$, considered up to adding a constant.
Its \emph{fibres} are the three non-empty sets $V_{i}=\ell^{-1}(i)$, up to a cyclic permutation of the indices, and $\operatorname{Transversals}(\ell)\cong V_{0}\times V_{1}\times V_{2}$ is the set of directed triangles in $K$ transversal to $\ell$.
Let $\operatorname{NonConnecting}(\ell)$ be the subcomplex of the full simplex $\Delta\bigl(\operatorname{Transversals}(\ell)\bigr)$ of the non-empty sets $J$ for which $K$ is not a block of $J$, and let $\operatorname{Connecting}_{*}(K,\ell)$ be the quotient of the chain complex of $\Delta\bigl(\operatorname{Transversals}(\ell)\bigr)$ by that of $\operatorname{NonConnecting}(\ell)$.
By Lemma~\ref{lemma:labellings-compatible-with-a-simplex}(c), it has the basis $[J]$ with $J\subseteq\operatorname{Transversals}(\ell)$ and $K$ a block of $J$, that is, with block system $\{(K,\ell)\}$.
A permutation of $K$ mapping each fibre to itself acts on all of this.
Since $\Delta(\operatorname{Transversals}(\ell))$ is contractible and $\operatorname{NonConnecting}(\ell)\ne\emptyset$, we have, compatibly with this action,
\begin{equation}\label{equation:connecting-homology-and-non-connecting-complex}
  H_{k}\bigl(\operatorname{Connecting}_{*}(K,\ell);\mathbb{Q}\bigr)\cong\widetilde{H}_{k-1}\bigl(\operatorname{NonConnecting}(\ell);\mathbb{Q}\bigr).
\end{equation}

Let $X(\ell)\subseteq\operatorname{NonConnecting}(\ell)$ be the subcomplex of the sets not covering $K$, so $X(\ell)=\bigcup_{v\in K}\Delta(T_{v})$, where $T_{v}$ is the set of triangles in $\operatorname{Transversals}(\ell)$ avoiding $v$.
Let $S$ be the set of $i$ with $|V_{i}|\ge2$ and $K'=\bigcup_{i\in S}V_{i}$; then $T_{v}=\emptyset$ for $v\notin K'$.
For non-empty $W\subseteq K'$ the intersection $\bigcap_{v\in W}\Delta(T_{v})=\Delta\bigl(\prod_{i}(V_{i}\setminus W)\bigr)$ is non-empty if and only if $W$ contains no $V_{i}$ with $i\in S$, and then it is a simplex. Its dimension is $\sum_{i\in S}(|V_{i}|-1)-1=|K|-4$, since a singleton fibre contributes $0$ to the sum over all three fibres.

So the nerve is the join $\ast_{i\in S}\partial\Delta(V_{i})$, where $\partial\Delta(V_{i})$ is the sphere of proper non-empty subsets of $V_{i}$.
By the nerve theorem in its equivariant form, as in Proposition~\ref{proposition:cone-criterion}(c), $\widetilde{H}_{*}(X(\ell);\mathbb{Q})$ is that of this join, with fibre-preserving permutations acting through their action on vertices.
It is one-dimensional, in degree $|K|-4$, a tensor product of the reduced homologies of the spheres, so a transposition of two elements of a fibre acts on it by $-1$, and a product of such transpositions in different fibres by the product of the signs.

\begin{lemma}\label{lemma:connecting-sets-have-a-sign-symmetry}
Let $\ell$ be a labelling of $K$ with $|K|\ge4$ and fibres $V_{0},V_{1},V_{2}$.
\begin{enumerate}
\item[(a)] If some fibre has exactly one element, then the transposition $g$ of two elements of a fibre acts as $-1$ on $H_{*}\bigl(\operatorname{Connecting}_{*}(K,\ell);\mathbb{Q}\bigr)$.
\item[(b)] If all three fibres have two elements, then the permutation $\delta$ exchanging the two elements of each fibre acts as $-1$ on $H_{*}\bigl(\operatorname{Connecting}_{*}(K,\ell);\mathbb{Q}\bigr)$.
\end{enumerate}
\end{lemma}

\begin{proof}
(a) Every transversal triangle contains the vertex of the singleton fibre, so any two share a vertex, and a set covering $K$ has $K$ as a block.
Hence
\[
  \operatorname{NonConnecting}(\ell)=X(\ell),
\]
and the claim follows from the above and~\eqref{equation:connecting-homology-and-non-connecting-complex}.

(b) Write $V_{i}=\{v_{i}^{0},v_{i}^{1}\}$.
Then $\operatorname{Transversals}(\ell)=\{0,1\}^{3}$ is the vertex set of a cube, $\delta$ is the antipodal map $x\mapsto\bar{x}$, and the sets $T_{v}$ are the six facets.
Two triangles share a vertex if and only if they are not antipodal, so a set covering $K$ has $K$ as a block unless it is an antipodal pair $\{x,\bar{x}\}$, since a triangle other than $x,\bar{x}$ shares a vertex with both.
Hence $\operatorname{NonConnecting}(\ell)=X(\ell)\cup e_{1}\cup e_{2}\cup e_{3}\cup e_{4}$, where $e_{1},\dots,e_{4}$ are the antipodal edges, which meet $X(\ell)$ in their endpoints.
The relative chain complex of $\bigl(\operatorname{NonConnecting}(\ell),X(\ell)\bigr)$ has the basis $[e_{1}],\dots,[e_{4}]$ in degree $1$, and $\delta[x,\bar{x}]=-[x,\bar{x}]$.
Since $\widetilde{H}_{*}(X(\ell);\mathbb{Q})$ is one-dimensional in degree $2$, with $\delta$ acting by $(-1)^{3}=-1$, the long exact sequence of the pair shows that the reduced homology of $\operatorname{NonConnecting}(\ell)$ is $\mathbb{Q}^{4}$ in degree $1$ and $\widetilde{H}_{2}(X(\ell))$ in degree $2$, with $\delta$ acting by $-1$ on both.
Now apply~\eqref{equation:connecting-homology-and-non-connecting-complex}.
\end{proof}

\begin{proposition}\label{proposition:coinvariants-of-the-nerve-c3-n6}
$H_{0}\bigl(\Sigma_{6}(C_{3});\mathbb{Q}\bigr)_{S_{6}}\cong\mathbb{Q}$ and $H_{p}\bigl(\Sigma_{6}(C_{3});\mathbb{Q}\bigr)_{S_{6}}=0$ for $p\ge1$.
\end{proposition}

\begin{proof}
Let $C_{*}$ be the oriented chain complex of $\Sigma_{6}(C_{3})$ over $\mathbb{Q}$, with $S_{6}$ acting by $\sigma[T_{0},\dots,T_{p}]=[\sigma T_{0},\dots,\sigma T_{p}]$.
Coinvariants are exact (Lemma~\ref{lemma:mvss-averaging}(b)), so $H_{p}\bigl(\Sigma_{6}(C_{3});\mathbb{Q}\bigr)_{S_{6}}=H_{p}\bigl((C_{*})_{S_{6}}\bigr)$.

If $J'\subseteq J$, every connected component of $\Theta(J')$ lies in a connected component of $\Theta(J)$, so $c(J')\ge c(J)$.
Hence the span $C^{\ge k}_{*}$ of the simplices with $c\ge k$ is an $S_{6}$-invariant subcomplex, and $C^{\ge5}_{*}=0$.
If $c(J')=c(J)$, then $J'$ and $J$ have the same blocks, and the labellings agree, as both are restrictions of any $\varphi\in\mathfrak{L}(J)\subseteq\mathfrak{L}(J')$; so they have the same block system.
Therefore, as complexes,
\[
  C^{\ge k}_{*}\big/C^{\ge k+1}_{*}=\bigoplus_{\beta:\ c(\beta)=k}\operatorname{Piece}(\beta),
\]
where $\operatorname{Piece}(\beta)$ is spanned by the $[J]$ with block system $\beta$, and $\sigma\operatorname{Piece}(\beta)=\operatorname{Piece}(\sigma\beta)$.
By Lemma~\ref{lemma:labellings-compatible-with-a-simplex}(c), $\operatorname{Piece}(\beta)=\operatorname{Connecting}_{*}(K,\ell)$ for $\beta=\{(K,\ell)\}$ of kind~(A) and $|K|\ge4$, while $\operatorname{Piece}(\beta)=\mathbb{Q}[T]$ in degree $0$ if $|K|=3$ and $\beta$ is the single triangle $T$ (here $\operatorname{Connecting}_{*}$ is not defined, since it needs $|K|\ge4$), and for kind~(B) it is $\mathbb{Q}[T,T']$ in degree $1$.

We show: (1) $\bigl(C^{\ge k}_{*}/C^{\ge k+1}_{*}\bigr)_{S_{6}}$ is acyclic for $k=1,2,3$, and (2) $\bigl(C^{\ge4}_{*}\bigr)_{S_{6}}$ is $\mathbb{Q}$ in degree $0$ and zero otherwise.
By~(1) and the exact sequences $0\to(C^{\ge k+1}_{*})_{S_{6}}\to(C^{\ge k}_{*})_{S_{6}}\to(C^{\ge k}_{*}/C^{\ge k+1}_{*})_{S_{6}}\to0$, the inclusion $(C^{\ge4}_{*})_{S_{6}}\to(C_{*})_{S_{6}}$ is a quasi-isomorphism, so (2) gives the proposition.

(2) We have $c(J)\ge4$ only for kind~(A) with $|K|=3$, that is, for a single triangle.
So $C^{\ge4}_{*}$ is spanned by the $40$ triangles in degree $0$, and $S_{6}$ is transitive on them.

(1) By Lemma~\ref{lemma:mvss-permuted-subspaces} and exactness of coinvariants, the homology of $\bigl(C^{\ge k}_{*}/C^{\ge k+1}_{*}\bigr)_{S_{6}}$ is the sum, over representatives $\beta$ of the orbits of block systems with $c=k$, of the coinvariants of $H_{*}(\operatorname{Piece}(\beta))$ under $\operatorname{stab}(\beta)$.
These vanish if $\operatorname{stab}(\beta)$ contains some $g$ acting as $-1$ on $H_{*}(\operatorname{Piece}(\beta))$, since $h=\tfrac12(h-gh)$.
For kind~(B), $g=(x_{0}\,y_{0})(x_{1}\,y_{1})(x_{2}\,y_{2})$ with $T=(x_{0},x_{1},x_{2})$, $T'=(y_{0},y_{1},y_{2})$ exchanges the two blocks with their labellings, and $g[T,T']=[T',T]=-[T,T']$.
For kind~(A) with $|K|\in\{4,5,6\}$ (that is, $k\le3$), suppose first that some fibre of $\ell$ is a singleton.
Since $|K|\ge4$ another fibre has at least two elements, and the transposition $g$ of two of them lies in $\operatorname{stab}(\beta)$ and acts as $-1$ by Lemma~\ref{lemma:connecting-sets-have-a-sign-symmetry}(a).
Otherwise all fibres have at least two elements, so $|K|=6$ and all have two, and $g=\delta$ acts as $-1$ by Lemma~\ref{lemma:connecting-sets-have-a-sign-symmetry}(b).
\end{proof}

\begin{proof}[Proof of Theorem~\ref{theorem:homology-of-t6-c3}]
By Propositions~\ref{proposition:pieces-of-non-pairs} and~\ref{proposition:piece-of-a-disjoint-pair}, every $U_{J}$ with $|J|\ge2$ is contractible or homotopy equivalent to $S^{1}$, so Corollary~\ref{corollary:two-rows-for-teichmuller-space} applies, and $E^{2}_{p,0}\cong H_{p}\bigl(\Sigma_{6}(C_{3});\mathbb{Q}\bigr)_{S_{6}}$ is $\mathbb{Q}$ for $p=0$ and $0$ for $p\ge1$ by Proposition~\ref{proposition:coinvariants-of-the-nerve-c3-n6}.

For the row $q=1$ we have $E^{1}_{0,1}=0$ by Theorem~\ref{theorem:spectral-sequence-of-teichmuller-space}(b), and $E^{1}_{p,1}=0$ for $p\ge2$, since a simplex with $|J|\ge3$ is not a disjoint pair and $U_{J}$ is contractible.
Among the $1$-simplices only the disjoint pairs have $H_{1}(U_{J};\mathbb{Q})\ne0$, and they form one $S_{6}$-orbit (Lemma~\ref{lemma:labellings-compatible-with-a-simplex}(d)).
By Theorem~\ref{theorem:spectral-sequence-of-teichmuller-space}(a) the summand of $E^{1}_{1,1}$ is $H_{1}(U_{J};\mathbb{Q})$ modulo the elements $\sigma_{*}h-\operatorname{sign}_{J}(\sigma)h$, which vanish by Proposition~\ref{proposition:piece-of-a-disjoint-pair}(c).
So $E^{2}_{p,1}=0$ for $p\ne1$, and $E^{2}_{1,1}=E^{1}_{1,1}$, with the isomorphism $H_{1}(U_{J};\mathbb{Q})\to E^{1}_{1,1}$, $h\mapsto\overline{[T,T']\otimes h}$, so $E^{2}_{1,1}\cong\mathbb{Q}$. The differentials $d^{1}$ into and out of $E^{1}_{1,1}$ vanish because $E^{1}_{0,1}=E^{1}_{2,1}=0$.
The only possible higher differential into $E^{2}_{1,1}$ is $d^{2}\colon E^{2}_{3,0}\to E^{2}_{1,1}$, which vanishes because $E^{2}_{3,0}=0$, and $d^{2}$ out of $E^{2}_{1,1}$ lands in $E^{2}_{-1,2}=0$. Hence only $E^{2}_{0,0}$ and $E^{2}_{1,1}$ survive to $E^{\infty}$, and both are $\mathbb{Q}$.

In the long exact sequence of Corollary~\ref{corollary:two-rows-for-teichmuller-space} the terms $E^{2}_{m+1,0}$ and $E^{2}_{m,0}$ vanish for $m\ge1$, so $H_{m}\bigl(\mathcal{T}_{6}(C_{3});\mathbb{Q}\bigr)\cong E^{2}_{m-1,1}$, which is $\mathbb{Q}$ for $m=2$ and $0$ for the other $m\ge1$.
Finally $H_{0}\bigl(\mathcal{T}_{6}(C_{3});\mathbb{Q}\bigr)\cong\mathbb{Q}$ because $\mathcal{T}_{6}(C_{3})$ is path connected (Proposition~\ref{proposition:path-connected}).
This proves the theorem. Since $H_{2}\neq0$, the space $\mathcal{T}_{6}(C_{3})$ is not acyclic, hence not contractible.  Since $\mathcal{T}_{6}(C_{3})$ is simply connected by Proposition~\ref{proposition:simply-connected} and $H_{2}(\mathcal{T}_{6}(C_{3});\mathbb{Q})\cong\mathbb{Q}$, the Hurewicz theorem gives a map $f\colon S^{2}\to\mathcal{T}_{6}(C_{3})$ whose image in $H_{2}(\mathcal{T}_{6}(C_{3});\mathbb{Q})$ is non-zero. Since $H_{m}(\mathcal{T}_{6}(C_{3});\mathbb{Q})\cong H_{m}(S^{2};\mathbb{Q})$ for every $m$, the map $f$ induces an isomorphism on rational homology. By the rational homology Whitehead theorem, $f$ is a rational homotopy equivalence, so $\mathcal{T}_{6}(C_{3})$ has the rational homotopy type of $S^{2}$.
\end{proof}
\medskip

\section*{Declarations}


\noindent\textbf{AI Declaration.}  The authors developed the main ideas and mathematical framework presented in this manuscript and independently verified all results. LLM-based tools were used on the authors' own draft during the preparation of this manuscript to improve the language and clarity of the exposition and to assist with proof checking. The authors have carefully reviewed the manuscript and assume full responsibility for its content.

\end{document}